\documentclass[11pt,reqno]{amsart}
\usepackage[a4paper,textwidth=6.1in,textheight=9in,centering]{geometry}
\usepackage{amssymb,microtype,needspace}
\usepackage[hidelinks]{hyperref}
\hypersetup{pdftitle={Compact attraction and sharp decay for damped planar MHD with horizontal magnetic diffusion},pdfauthor={Zefu Feng and Yanling Tang}}
\newtheorem{theorem}{Theorem}[section]
\newtheorem{corollary}[theorem]{Corollary}
\newtheorem{lemma}{Lemma}[section]
\numberwithin{equation}{section}
\newcommand{\R}{\mathbb R}
\allowdisplaybreaks[1]
\begin{document}
\title[Compact attraction and decay for damped planar MHD]{Compact attraction and sharp decay for damped planar MHD with horizontal magnetic diffusion}
\author{Zefu Feng}
\author{Yanling Tang}
\address{School of Mathematical Sciences, Chongqing Normal University, Chongqing, China}
\email[Zefu Feng]{zefufeng@mails.ccnu.edu.cn}
\email[Yanling Tang]{yanlingtang17@163.com}
\begin{abstract}
We study the large-time behaviour of solutions to the damped planar MHD equations with horizontal viscosity \(\eta\), horizontal magnetic diffusion and vertical viscosity \(0\le\varepsilon\le1\). Let \(\alpha>0\) be the velocity damping coefficient and \(k\ge1\). We assume that the initial fields belong to \(H^k\), that \((\alpha-\eta\partial_1^2)^{-1/2}f\in L^2(\R;H^k)\), and that the corresponding norms at \(k=1\) are small. Every bounded complete \(H^1\) solution has zero magnetic field. Each solution with small data converges in \(H^k\) to the complete solution with the same force. Even in the unforced case, no compact set attracts a full ball about the origin. For bounded families of initial data we compute the limiting \(L^2\) Hausdorff distance between the states reached after time \(T\) and the sections of the bounded complete trajectories over the translation hull of \(f\). Uniformly in \(\varepsilon\), this distance tends to the limit, as \(r\downarrow0\), of the supremum of the initial magnetic \(L^2\) norms on \(|\xi_1|\le r\). Its vanishing characterizes compact attraction in \(H^\sigma\), \(0\le\sigma<k\). In \(H^k\), two families with identical translation-invariant Fourier products up to any prescribed degree may have different attraction properties. For initial magnetic potentials in \(L^p\) or \(L^r_{x_1}L^2_{x_2}\), \(1\le p,r<2\), we obtain sharp decay estimates and characterize lower bounds valid for all large times. At the critical rates the normalized distance oscillates for a residual set of potentials. We also obtain sharp bounds for the mean vertical dissipation and for the Hausdorff distance between the attracting sets as \(\varepsilon\downarrow0\).
\end{abstract}
\maketitle
{\small\noindent\textit{2020 Mathematics Subject Classification.}
Primary 76W05. Secondary 35B40, 35B41, 35Q35.\par
\par}
\section{Introduction and main results}
On \(\R^2\) we consider the system
\begin{equation}\label{sys}
\begin{aligned}
 u_t+u\cdot\nabla u+\alpha u+\nabla\pi
   &=\eta\partial_1^2u+\varepsilon\partial_2^2u+b\cdot\nabla b+f,\\
 b_t+u\cdot\nabla b&=\kappa\partial_1^2b+b\cdot\nabla u,\\
 \nabla\cdot u=\nabla\cdot b&=0,\qquad (u,b)|_{t=0}=(u_{\rm in},b_{\rm in}).
\end{aligned}
\end{equation}
Here \(u\), \(b\) and \(\pi\) denote the velocity, the magnetic field and the total pressure, respectively. The velocity damping coefficient \(\alpha\), the horizontal viscosity \(\eta\) and the horizontal magnetic diffusivity \(\kappa\) are fixed and positive. We allow the vertical viscosity \(\varepsilon\) to vary in \([0,1]\). The external force \(f\) acts only in the momentum equation. The induction equation contains neither damping nor vertical diffusion. In particular, the magnetic energy balance contains the stretching term \(\int_{\R^2}(b\cdot\nabla u)\cdot b\,dx\), which has no definite sign.

On \(\R^2\) the horizontal heat semigroup satisfies
\[
 \lim_{T\to\infty}\|e^{\kappa T\partial_1^2}b_{\rm in}\|_2=0
 \quad (b_{\rm in}\in L^2),\qquad
 \sup_{\|b_{\rm in}\|_2\le1}\|e^{\kappa T\partial_1^2}b_{\rm in}\|_2=1
 \quad (T>0).
\]
The multiplier \(e^{-\kappa T\xi_1^2}\) is close to one throughout a strip about \(\xi_1=0\), irrespective of the vertical frequency. In \eqref{sys} the nonlinear terms couple frequencies inside the strip to those outside it. We ask which bounded families of initial data are uniformly attracted by a compact set and how fast the distance to this set decays.

For planar MHD without forcing or damping, Cao and Wu~\cite{CW} proved global regularity for arbitrary solenoidal \(H^2\) data when the viscosity acts vertically and the magnetic diffusion horizontally. When both act horizontally, Cao, Regmi and Wu~\cite{CRW} derived regularity criteria. For the same directions and unit diffusion coefficients, Li and Ye~\cite[Theorem~1.1, Remark~1.1 and Appendix~A]{LY} proved global existence and uniqueness for arbitrary solenoidal \(H^1\) data and propagation of higher Sobolev regularity on each finite time interval.

A constant background magnetic field introduces a directional derivative into the linearized equations. For the ideal planar MHD equations with velocity damping, Wu, Wu and Xu~\cite{WWX} obtained global solutions and decay estimates for small, sufficiently localized perturbations of a constant horizontal field. With only horizontal viscosity and horizontal magnetic diffusion on \(\R^2\), Wu, Yan, Zhu and Zhu~\cite{WYZZ} proved nonlinear \(H^2\) stability of a nonzero constant vertical field. In three dimensions, Lin, Wu and Zhu~\cite{LWZ} proved stability and decay near a background field with viscosity in the \(x_1\)-direction and magnetic diffusion in the \((x_1,x_2)\)-plane. In \eqref{sys} the background field is zero. Under \eqref{eq:small-halfline}, the damping yields \(\int_0^\infty\|u(t)\|_{H^1}^2\,dt<\infty\) uniformly in \(\varepsilon\), while the magnetic dissipation controls only the horizontal derivative of \(b\).

On \(\mathbb T\times\R\), Paicu and Zhu~\cite[Theorems~1.1 and~1.2]{PZ} proved global regularity for small data and exponential \(L^2\) decay of the nonzero horizontal modes. Zhang, Gao and Yang~\cite{ZGY} obtained exponential \(H^1\) decay of the oscillatory part for fractional horizontal dissipation. In both cases the nonzero horizontal modes satisfy a Poincar\'e inequality. On \(\R^2\), even for the fully viscous and resistive MHD equations, Agapito and Schonbek~\cite{AS} proved that the energy of each finite-energy weak solution tends to zero and that the convergence is nonuniform on \(L^2\) balls.

For \eqref{sys} with \(f=0\), each solution with \(H^k\) data small in \(H^1\) tends to zero in \(H^k\) by \eqref{fixed-tail-decay} in Section~\ref{sec:mean}. Yet no compact set attracts a full \(H^k\) ball about zero, however small, even in \(L^2\). The family \eqref{wide-fields} has initial magnetic energy bounded away from zero in strips \(|\xi_1|\le L^{-1}\) as \(L\to\infty\).

Theorem~\ref{attraction}\textup{(i), (ii)} quantifies this failure of uniform attraction for the forced problem. Let \(\mathcal B\) be a bounded family of solenoidal \(H^k\) data, \(k\ge1\), and assume \eqref{datasmall} with the force square integrable in time in the norm \eqref{force-norm}. As \(T\to\infty\), the \(L^2\) Hausdorff distance between the states reached from \(\mathcal B\) and the set \eqref{identified} of states on bounded complete trajectories tends to
\(\lim_{T\to\infty}\sup_{\mathcal B}\|e^{\kappa T\partial_1^2}b_{\rm in}\|_2\),
uniformly for \(0\le\varepsilon\le1\). The vanishing of this limit characterizes compact attraction in \(H^\sigma\) for \(0\le\sigma<k\).

The lower bound \eqref{compact-lower} follows by restricting the induction equation to \(|\xi_1|\le r\) and letting \(r\downarrow0\) at fixed time. When the limit vanishes, \eqref{magnetic-strip-bound} suffices to prove decay. To obtain the sharp upper bound in \eqref{exact-distance} for a positive limit, we first prove in Lemma~\ref{lem:complete-magnetic} that every bounded complete \(H^1\) solution has zero magnetic field. Local compactness of space-time translates then yields \eqref{local-decay}. The resulting uniform decay of \(\|b(t)\|_4\) controls the stretching term on each fixed-length interval translated with the force.

At order \(k\), magnetic oscillations of vertical frequency \(N\) and \(L^2\) norm comparable to \(N^{-k}\) can retain a positive amount of \(H^k\) energy. For every integer \(d\ge2\), Theorem~\ref{attraction}\textup{(v)} gives two families with identical translation-invariant Fourier products \eqref{joint-products} of all orders up to \(d\). For \(f=0\), the solutions from one family converge uniformly to zero in \(H^k\), whereas the other family admits no compact attracting set in \(H^k\). For the data \eqref{phase-data}, a vertical velocity of order \(N^{-1}\) changes the phase of the magnetic oscillations by an amount of order one. Section~\ref{sec:phase} shows that compact attraction for these data is equivalent to the vanishing of the horizontal mean of the limiting amplitude. The first nonzero term in the expansion \eqref{mean-series} of this mean can have arbitrarily high degree in the initial velocity.

For general bounded families we linearize the equations on each dyadic annulus about a solution determined by the lower frequencies of the data. Lemma~\ref{lem:reconstruction} gives a summable bound for the squared errors in \(H^k\). Incompressibility and the \(H^{-1/4}\) estimate of Lemma~\ref{lem:negative} control the vertical components of the differences, including at \(k=1\). In Section~\ref{sec:localization} we derive the localized energy inequality \eqref{spatial-energy} from \eqref{localized-difference}. Combined with \eqref{gap-coercivity}, this inequality yields the uniform estimate \eqref{localized-tracking} for data supported in \(I\times\R\) with \(I\) an interval of uniformly bounded length.

Theorem~\ref{rates} quantifies the decay below order \(k\) when the initial magnetic potential is bounded in \(L^p(\R^2)\) or \(L^r_{x_1}L^2_{x_2}\), \(1\le p,r<2\). Such a bound rules out the concentration in \eqref{wide-fields}. It still allows loss of compact attraction at order \(k\), as the lower bound \eqref{sharplower} with \(\beta=0\) shows. The logarithmic bound \eqref{weighted-data} with \(\beta>0\) gives the optimal uniform rate \([\log(e+T)]^{-\beta}\) at this order. For the lower bounds we superpose magnetic fields in disjoint vertical layers. With zero initial velocity and force, reflection symmetry and incompressibility control transport across each layer up to the corresponding horizontal diffusion time. For prescribed velocity data and forcing we separate the layers by vertical translations and apply local compactness on each of these time intervals.

Theorem~\ref{attraction}\textup{(vii)} characterizes the Fourier weights for which every force in a sufficiently small weighted ball gives compact attraction in \(X^k\) for families satisfying \eqref{strip} and \eqref{initial-tail}. The sufficiency of \eqref{force-threshold} follows from the coupled energy estimates. For necessity we construct a force in Section~\ref{sec:force} for which the orbit from rest in the invariant subspace \(b=0\) fails to be relatively compact. Velocity solutions in this subspace also yield sharp lower bounds in \eqref{means} and \eqref{log-viscosity}. For \(k-\sigma<2\) the Hausdorff lower bound follows by comparing the maxima in \eqref{projected-gap} on the frequency band \(|\xi_1|\le1\), \(|\xi_2|\asymp\varepsilon^{-1/2}\).

\medskip\noindent\emph{Notation.}
For \(s\in\R\) let \(X^s=H^s_{\rm div}(\R^2)\times H^s_{\rm div}(\R^2)\), with the Hilbert product norm. The subscript denotes solenoidal vector fields. We use the unitary Fourier transform, \(\Lambda=(1-\Delta)^{1/2}\), \(\langle\xi\rangle=(1+|\xi|^2)^{1/2}\) and \(\|v\|_{H^s}=\|\langle\xi\rangle^s\widehat v\|_2\). For \(\beta\ge0\), \(L_\beta\) denotes the multiplier with symbol \([\log(e+\langle\xi\rangle)]^\beta\), so that \(L_0=I\). Applying the Leray projection to the velocity equation, we may take \(f\) solenoidal. The \(H^k\) energy and dissipation are
\begin{equation}\label{diss}
\begin{aligned}
 E_k(t)&=\|(u(t),b(t))\|_{X^k}^2,\\
 D_k(t)&=\alpha\|u\|_{H^k}^2+\eta\|\partial_1u\|_{H^k}^2+
          \varepsilon\|\partial_2u\|_{H^k}^2+\kappa\|\partial_1b\|_{H^k}^2 .
\end{aligned}
\end{equation}
Terms containing \(\sqrt{\varepsilon}\,\partial_2u\) are understood to vanish at \(\varepsilon=0\). For a solenoidal velocity, \(\|\nabla\partial_2u\|_2=\|\partial_2\operatorname{curl}u\|_2\). Thus \(\varepsilon\|\partial_2u\|_{H^1}^2\) is the sum of the vertical dissipation rates of kinetic energy and enstrophy. We write \(A\asymp B\) if \(cB\le A\le CB\) for positive constants independent of the limiting parameters.

The operator \(\Lambda_1=(I-\eta\alpha^{-1}\partial_1^2)^{1/2}\) accounts for the horizontal viscosity and the damping in the force estimate. By Plancherel's identity,
\begin{equation}\label{force-norm}
 \|\Lambda_1^{-1}f\|_{H^k}^2
 =\int_{\R^2}\frac{\alpha\langle\xi\rangle^{2k}}{\alpha+\eta\xi_1^2}
                           |\widehat f(\xi)|^2\,d\xi .
\end{equation}
For \(k\ge1\), \eqref{force-norm} controls \(\|f\|_{H^{k-1}}\). On each cone \(|\xi_1|\ge c|\xi|\), \(c>0\), the weight in \eqref{force-norm} is comparable to \(\langle\xi\rangle^{2k-2}\), and on \(|\xi_1|\le1\) it is comparable to \(\langle\xi\rangle^{2k}\).

\begin{theorem}[Uniform dissipation estimates]\label{positive}
Fix a real \(k\ge1\). Let \((u_{\rm in},b_{\rm in})\in X^k\) and \(\Lambda_1^{-1}f\in L^2(0,\infty;H^k)\). There exists \(\delta>0\), depending only on \(\alpha,\eta,\kappa\), such that if
\begin{equation}\label{eq:small-halfline}
 \|(u_{\rm in},b_{\rm in})\|_{X^1}^2+
        \alpha^{-1}\|\Lambda_1^{-1} f\|_{L^2(0,\infty;H^1)}^2\le\delta^2 ,
\end{equation}
then for each \(0\le\varepsilon\le1\), \eqref{sys} admits a unique global distributional solution in the class
\[
\begin{gathered}
 (u,b)\in C_w([0,\infty);X^k)\cap C([0,\infty);X^0),\\
 \partial_1u,\ \partial_1 b,\ \sqrt{\varepsilon}\,\partial_2u
       \in L^2_{\rm loc}([0,\infty);H^k).
\end{gathered}
\]
Here \(C_w\) denotes weak continuity. The solution satisfies \(z=(u,b)\in C([0,\infty);X^k)\) and, with \(C\) depending only on \(\alpha,\eta,\kappa,k\),
\begin{equation}\label{global}
 \sup_{t\ge0} E_k(t)+\int_0^\infty D_k(t)\,dt
 \le C\big(\|(u_{\rm in},b_{\rm in})\|_{X^k}^2+
                   \alpha^{-1}\|\Lambda_1^{-1} f\|_{L^2(0,\infty;H^k)}^2\big).
\end{equation}

\smallskip\noindent\textup{Mean vertical dissipation.}
Let \(\beta\ge0\) and \(\rho>0\). Denote by \(\mathcal C_{k,\beta}(\rho)\) the class of data and forces satisfying \eqref{eq:small-halfline} and
\[
 \|L_\beta z_{\rm in}\|_{X^k}^2+\alpha^{-1}\|L_\beta\Lambda_1^{-1} f\|_{L^2(0,\infty;H^k)}^2\le\rho^2,
 \qquad z_{\rm in}=(u_{\rm in},b_{\rm in}).
\]
For \(z^\varepsilon=(u^\varepsilon,b^\varepsilon)\) and \(T>0\) define
\[
 \mathcal D_\varepsilon(T)=\sup_{s\ge0}\frac{\varepsilon}{T}
  \int_s^{s+T}\|\partial_2u^\varepsilon(t)\|_{H^1}^2\,dt .
\]
Uniformly for \(T>0\) and \(0<\varepsilon\le1\) as \(\varepsilon\min\{T,1\}\downarrow0\),
\begin{equation}\label{means}
 \begin{aligned}
 &\sup_{(z_{\rm in},f)\in\mathcal C_{k,\beta}(\rho)} T\mathcal D_\varepsilon(T)\\
 &\quad\asymp
 \begin{cases}
 (\varepsilon\min\{T,1\})^{k-1}
 \left[\log\!\left(e+\dfrac{1}{\varepsilon\min\{T,1\}}\right)\right]^{-2\beta},
     &1\le k<2,\\[4pt]
 \varepsilon\min\{T,1\},&k\ge2 .
 \end{cases}
 \end{aligned}
\end{equation}
For \(1\le k<2\), the quotient of \(T\mathcal D_\varepsilon(T)\) by the first expression on the right of \eqref{means} tends to zero for each fixed \((z_{\rm in},f)\in\mathcal C_{k,\beta}(\rho)\). For every positive \(m(\varepsilon)\to0\) there is a force \(f\) with \((0,f)\in\mathcal C_{k,\beta}(\rho)\) such that
\begin{equation}\label{slow-means}
 \limsup_{\varepsilon\downarrow0}\inf_{T\ge1}
 \frac{T[\log(e+\varepsilon^{-1})]^{2\beta}\mathcal D_\varepsilon(T)}
 {m(\varepsilon)\varepsilon^{k-1}}=\infty .
\end{equation}
For \(k\ge2\) and fixed \((z_{\rm in},f)\in\mathcal C_{k,\beta}(\rho)\), uniformly for \(T>0\) as \(\varepsilon\downarrow0\),
\begin{equation}\label{first-order-means}
 T\mathcal D_\varepsilon(T)=\varepsilon\sup_{s\ge0}
 \int_s^{s+T}\|\partial_2u^0(t)\|_{H^1}^2\,dt+o\big(\varepsilon\min\{T,1\}\big) .
\end{equation}

\smallskip\noindent\textup{Finite-time convergence.}
For every fixed \(0<S<\infty\) and \(0\le\sigma\le k\), as \(\varepsilon\downarrow0\),
\begin{equation}\label{local}
 \sup_{(z_{\rm in},f)\in\mathcal C_{k,\beta}(\rho)}\ \sup_{0\le t\le S}
 \|z^\varepsilon(t)-z^0(t)\|_{X^\sigma}
 \asymp \begin{cases}
 \varepsilon^{(k-\sigma)/2}[\log(e+\varepsilon^{-1})]^{-\beta},&k-\sigma<2,\\
 \varepsilon,&k-\sigma\ge2 .
 \end{cases}
\end{equation}
For \(k-\sigma<2\) and each fixed \((z_{\rm in},f)\in\mathcal C_{k,\beta}(\rho)\),
\[
 \sup_{0\le t\le S}\|z^\varepsilon(t)-z^0(t)\|_{X^\sigma}
 =o\big(\varepsilon^{(k-\sigma)/2}[\log(e+\varepsilon^{-1})]^{-\beta}\big).
\]
In particular, \(z^\varepsilon\to z^0\) in \(C([0,S];X^k)\) even for \(\beta=0\).
\end{theorem}

For \(T\ge1\) and \(\beta=0\), \eqref{means} gives \(\mathcal D_\varepsilon(T)\le C/T\) uniformly in \(0\le\varepsilon\le1\). Hence the joint limit as \(\varepsilon\downarrow0\) and \(T\to\infty\) is zero. For \(k\ge2\) and fixed initial data and force, \eqref{first-order-means} yields
\[
 \lim_{\substack{\varepsilon\downarrow0\\T\to\infty}}
 \frac{T}{\varepsilon}\mathcal D_\varepsilon(T)
 =\int_0^\infty\|\partial_2u^0(t)\|_{H^1}^2\,dt .
\]
Indeed, the supremum in \eqref{first-order-means} lies between the integrals of \(\|\partial_2u^0(t)\|_{H^1}^2\) over \([0,T]\) and \([0,\infty)\).

\medskip\noindent\emph{Uniform attraction.}
In unbounded planar domains satisfying a Poincar\'e inequality, Rosa~\cite{Rosa} used the energy equality to prove asymptotic compactness of the Navier--Stokes semigroup in \(L^2\). Moise, Rosa and Wang~\cite{MRW} extended the energy equation method to uniform asymptotic compactness and applied it to non-autonomous flow in an infinite channel past an obstacle. On the whole plane, Ilyin, Patni and Zelik~\cite{IPZ} established the existence of a compact global attractor for the damped Navier--Stokes equations with full viscosity and time-independent forcing. In \eqref{sys} the damping acts only on the velocity. The bound on \(\partial_1 b\) in \eqref{global} leaves the magnetic energy near \(\xi_1=0\) uncontrolled by the dissipation.

For the non-autonomous two-dimensional Navier--Stokes equations on a bounded domain, Chepyzhov and Vishik~\cite{CV} showed that, for translation-compact forcing and a sufficiently small Grashof number, the uniform attractor is the closure of the range of a unique bounded complete solution. Zelik~\cite{Zelik} proved strong uniform attraction for classes of forces that need not be translation compact. In the present problem the time translates of the force are relatively compact in \(L^2_{\rm loc}(\R;L^2)\). Even when the hull consists of the zero force alone, compact attraction below order \(k\) depends on the low horizontal frequencies of the initial magnetic fields.

For the remainder of the introduction assume \(\Lambda_1^{-1}f\in L^2(\R;H^k)\), except in Theorem~\ref{attraction}\textup{(vii)}. By \eqref{force-norm}, \(f\in L^2(\R;L^2)\). The closure of the time translates of \(f\) in \(L^2_{\rm loc}(\R;L^2)\) is
\[
 \mathcal H(f)=\{f(\cdot+s):s\in\R\}\cup\{0\}.
\]
Indeed translations are continuous in \(L^2(\R;L^2)\), and for every \(S>0\) and \(|s|>S\),
\[
 \|f(\cdot+s)\|_{L^2(-S,S;L^2)}^2
 =\int_{s-S}^{s+S}\|f(t)\|_2^2\,dt
 \le\int_{|t|\ge |s|-S}\|f(t)\|_2^2\,dt\longrightarrow0
 \qquad(|s|\to\infty).
\]
For \(g\in\mathcal H(f)\), write \(z_g^\varepsilon(t;\tau,z_{\rm in})\) for the solution with force \(g\) and state \(z_{\rm in}\) at time \(\tau\). Throughout, \(\mathcal B\) denotes a nonempty bounded subset of \(X^k\). The smallness condition used in Theorem~\ref{attraction}\textup{(i)}--\textup{(vi)} and Theorem~\ref{rates} is
\begin{equation}\label{datasmall}
 \sup_{z_{\rm in}\in\mathcal B}\|z_{\rm in}\|_{X^1}^2+
       \alpha^{-1}\|\Lambda_1^{-1} f\|_{L^2(\R;H^1)}^2\le\delta^2 .
\end{equation}
For \(g\in\mathcal H(f)\) let \(U_g^\varepsilon\) denote the unique bounded complete \(H^k\) solution of the damped Navier--Stokes equations with force \(g\), constructed in Section~\ref{sec:response}. The invariance of \(b=0\) gives the complete MHD solution \((U_g^\varepsilon,0)\). Lemma~\ref{lem:complete-magnetic} excludes any other bounded complete \(H^1\) solution. For a fixed family \(\mathcal B\) the set of states reached after time \(T\ge0\) is
\[
 \mathcal S_\varepsilon(T)=
 \{z_g^\varepsilon(\tau+T;\tau,z_{\rm in}):
        \tau\in\R,\ g\in\mathcal H(f),\ z_{\rm in}\in\mathcal B\}.
\]
A compact \(K\subset X^\sigma\) uniformly attracts \(\mathcal B\) at viscosity \(\varepsilon\) if
\[
 \lim_{T\to\infty}\sup_{z\in\mathcal S_\varepsilon(T)}
             \inf_{y\in K}\|z-y\|_{X^\sigma}=0 .
\]
We write \(d_H^{X^\sigma}\) for the symmetric Hausdorff distance, the maximum of the two directed distances between nonempty bounded sets.

Let \(P_r^{\rm h}\) and \(J_R\) denote the Fourier projections onto \(|\xi_1|\le r\) and \(|\xi|\le R\), respectively. The quantity governing compact attraction below order \(k\) is
\begin{equation}\label{strip-mass}
 \mathfrak d(\mathcal B)
 =\lim_{r\downarrow0}\sup_{\mathcal B}\|P_r^{\rm h} b_{\rm in}\|_2
 =\lim_{T\to\infty}\sup_{\mathcal B}\|e^{\kappa T\partial_1^2} b_{\rm in}\|_2 .
\end{equation}
Both limits in \eqref{strip-mass} exist by monotonicity. Section~\ref{sec:necessity} proves their equality by Plancherel's identity.

For the heat equation on \(\R^n\), Bjorland and Schonbek~\cite{BS} and Niche and Schonbek~\cite{NS} related algebraic decay to the behaviour of \(\int_{|\xi|\le r}|\widehat u_{\rm in}(\xi)|^2\,d\xi\) as \(r\downarrow0\). Brandolese~\cite{Br} characterized two-sided algebraic bounds in terms of the low frequencies of the initial datum and obtained corresponding criteria for the Navier--Stokes equations. In \eqref{sys} the symbol of the magnetic diffusion vanishes on the entire line \(\xi_1=0\). Thus \eqref{strip-mass} involves strips of unbounded vertical extent. For each fixed \(b_{\rm in}\in L^2\), \(\|P_r^{\rm h}b_{\rm in}\|_2\to0\) as \(r\downarrow0\). Taking the supremum over \(\mathcal B\) before passing to the limit gives precisely the limiting distance in \eqref{exact-distance}.

The two sufficient conditions in Theorem~\ref{attraction}\textup{(v)} concern spatial localization and Fourier decay, respectively. For \eqref{spatial-tail}, let \(\widetilde J_N\) have symbol \(\chi_0(\xi/N)\), where \(0\le\chi_0\le1\) is smooth and radial, equals one on the unit disk and vanishes outside the disk of radius two. For dyadic \(J\ge8\) let \(\mathcal F_J\) consist of the closed sets \(F\subset\R\) such that
\begin{equation}\label{horizontal-gaps}
 \big|\{x_1\in I:\operatorname{dist}(x_1,F)<r\}\big|
     \le\tfrac12 |I|
 \qquad\text{for every }r\ge1\text{ and every interval }I\text{ of length }Jr .
\end{equation}
In particular, a union of at most \(J/6\) closed unit intervals belongs to \(\mathcal F_J\), regardless of their locations. Subdivision gives \(\mathcal F_J\subset\mathcal F_{2J}\). The Fourier condition \eqref{initial-tail} uses the horizontal frequency scale
\begin{equation}\label{horizontal-scale}
 H_k(r)=
 \begin{cases}
 r^{1/(k+1)},&1\le k<2,\\
 r^{1/3}[\log(e+r)]^{1/6},&k=2,\\
 r^{1/3},&k>2 .
 \end{cases}
\end{equation}

\Needspace{9\baselineskip}
\begin{theorem}[Compact attraction and limiting distance]\label{attraction}
In parts \textup{(i)}--\textup{(vi)} assume \eqref{datasmall}. In parts \textup{(i)}--\textup{(iii)} fix \(0\le\sigma<k\).

\smallskip\noindent\textup{(i) Initial magnetic field.}
There exists a compact subset of \(X^\sigma\) uniformly attracting \(\mathcal B\) for at least one \(\varepsilon\in[0,1]\) if and only if
\begin{equation}\label{strip}
 \mathfrak d(\mathcal B)=0 .
\end{equation}
If \eqref{strip} holds, then
\begin{equation}\label{tracking}
 \lim_{T\to\infty}\sup_{\substack{0\le\varepsilon\le1,\ \tau\in\R\\
   g\in\mathcal H(f),\ z_{\rm in}\in\mathcal B}}
 \big\|z_g^\varepsilon(\tau+T;\tau,z_{\rm in})
            -(U_g^\varepsilon(\tau+T),0)\big\|_{X^\sigma}=0 .
\end{equation}

\smallskip\noindent\textup{(ii) Complete states and limiting distance.}
As \(g\) ranges over \(\mathcal H(f)\), the values at time zero of the bounded complete \(X^1\) solutions of \eqref{sys} form the set
\begin{equation}\label{identified}
 \mathcal A_\varepsilon
 =\{(U_f^\varepsilon(s),0):s\in\R\}\cup\{(0,0)\}.
\end{equation}
Complete solutions are understood to belong on each bounded time interval to the class in Theorem~\ref{positive} with \(k=1\). The set \(\mathcal A_\varepsilon\) is compact in \(X^k\) and is the minimal closed subset of \(X^\sigma\) uniformly attracting every family that satisfies \eqref{datasmall} and \eqref{strip}. For every \(\mathcal B\) satisfying \eqref{datasmall}, whether or not \eqref{strip} holds,
\begin{equation}\label{exact-distance}
 \lim_{T\to\infty}\sup_{0\le\varepsilon\le1}
 \left|d_H^{X^0}\big(\mathcal S_\varepsilon(T),\mathcal A_\varepsilon\big)
                   -\mathfrak d(\mathcal B)\right|=0 .
\end{equation}
Moreover, writing \((u,b)=z_g^\varepsilon(\tau+T;\tau,z_{\rm in})\), we have
\begin{equation}\label{local-decay}
 \lim_{T\to\infty}\sup_{\varepsilon,\tau,g,z_{\rm in}}
 \left(\|u-U_g^\varepsilon(\tau+T)\|_{H^\sigma}
       +\sup_{y\in\R^2}\|b\|_{H^\sigma(B_1(y))}\right)=0 ,
\end{equation}
where the supremum is taken over the parameters in \eqref{tracking}. For each fixed \(\ell\in(X^k)'\),
\[
 \lim_{T\to\infty}\sup_{\varepsilon,\tau,g,z_{\rm in}}
  \left|\ell\big(z_g^\varepsilon(\tau+T;\tau,z_{\rm in})
                      -(U_g^\varepsilon(\tau+T),0)\big)\right|=0 .
\]

\smallskip\noindent\textup{(iii) Vanishing vertical viscosity.}
If \eqref{strip} holds, solutions with the same force and initial state satisfy
\begin{equation}\label{eq:all-time-limit}
 \lim_{\varepsilon\downarrow0}
 \sup_{\substack{T\ge0,\ \tau\in\R\\g\in\mathcal H(f),\ z_{\rm in}\in\mathcal B}}
 \big\|z_g^\varepsilon(\tau+T;\tau,z_{\rm in})
             -z_g^0(\tau+T;\tau,z_{\rm in})\big\|_{X^\sigma}=0 .
\end{equation}

\smallskip\noindent\textup{(iv) Criterion in \(X^k\).}
Let \(\varnothing\ne E\subset[0,1]\). Condition \eqref{endpoint-test} measures the time average of the high-frequency magnetic energy on \(|\xi_1|\le m^{-1/4}\). The magnetic iterates \(Y_{N,b}^j\), the step \(h_N\) and the bandwidth \(\omega_N\) are specified in \eqref{test-scales}--\eqref{data-iteration}. The following assertions are equivalent.
\begin{itemize}
\item A compact subset of \(X^k\) attracts \(\mathcal B\) uniformly in \(\varepsilon\in E\), \(\tau\) and \(g\).
\item The limit \eqref{tracking} holds with \(\sigma=k\) and \(\varepsilon\in E\).
\item Condition \eqref{strip} holds and, for integers \(m\to\infty\),
\begin{equation}\label{endpoint-test}
 \liminf_{m\to\infty}\lim_{R\to\infty}
 \sup_{\substack{\varepsilon\in E,\ g\in\mathcal H(f)\\z_{\rm in}\in\mathcal B}}
 \sum_{\substack{N\ge R\\N\ {\rm dyadic}}}\frac{h_N}{m}
 \sum_{j=0}^{m/h_N-1}
 \int_{\substack{N<|\xi|\le2N\\|\xi_1|\le m^{-1/4}}}
 \langle\xi\rangle^{2k}|\widehat{Y_{N,b}^j}(\xi)|^2\,d\xi=0 .
\end{equation}
\end{itemize}
In \eqref{endpoint-test} one may replace \(\liminf_{m\to\infty}\) by \(\lim_{m\to\infty}\). The equivalence holds for every admissible \(\omega_N\). If \eqref{strip} and \eqref{endpoint-test} hold, then
\begin{equation}\label{reachable-limit}
 \lim_{T\to\infty}d_H^{X^k}\left(
  \overline{\bigcup_{\varepsilon\in E}\mathcal S_\varepsilon(T)}^{\,X^k},
 \bigcup_{\varepsilon\in\overline E}\mathcal A_\varepsilon\right)=0 .
\end{equation}
The set \(\bigcup_{\varepsilon\in\overline E}\mathcal A_\varepsilon\) is compact in \(X^k\) and minimal among closed sets attracting \(\mathcal B\) uniformly over \(E\), \(\tau\in\R\) and \(g\in\mathcal H(f)\).

\smallskip\noindent\textup{(v) Sufficient conditions and dependence on phase.}
Suppose that the initial high frequencies satisfy either the spatial localization condition
\begin{equation}\label{spatial-tail}
 \lim_{\substack{J\to\infty\\J\ {\rm dyadic}}}\lim_{R\to\infty}\sup_{z_{\rm in}\in\mathcal B}
 \sum_{\substack{N\ge R\\N\ {\rm dyadic}}}N^{2k}
 \inf_{F\in\mathcal F_J}\int_{x_1\notin F}
       |(I-\widetilde J_N)z_{\rm in}(x)|^2\,dx=0 ,
\end{equation}
or the Fourier condition
\begin{equation}\label{initial-tail}
 \lim_{R\to\infty}\sup_{z_{\rm in}\in\mathcal B}
 \int_{\substack{\langle\xi\rangle>R\\ |\xi_1|\le B H_k(\langle\xi\rangle)}}
 \langle\xi\rangle^{2k}|\widehat z_{\rm in}(\xi)|^2\,d\xi=0
 \qquad\text{for every } B\ge1 .
\end{equation}
Each of \eqref{spatial-tail} and \eqref{initial-tail} implies \eqref{endpoint-test} for \(E=[0,1]\). Under either assumption, \eqref{strip} is necessary for compact attraction in \(X^k\) at any fixed viscosity and sufficient for \eqref{tracking} with \(\sigma=k\) uniformly in \(\varepsilon\in[0,1]\). If the limit as \(R\to\infty\) in \eqref{spatial-tail} is zero for some fixed \(J\), then for some \(\gamma>0\) and all \(T\ge0\),
\begin{equation}\label{spatial-rate}
 \lim_{R\to\infty}\ \sup_{\substack{0\le\varepsilon\le1,\,\tau\in\R,\,t\ge T\\
    g\in\mathcal H(f),\,z_{\rm in}\in\mathcal B}}
 \|(I-J_R)z_g^\varepsilon(\tau+t;\tau,z_{\rm in})\|_{X^k}^2
 \le C_J(1+T)^{-\gamma}.
\end{equation}

Fix \(J\) and suppose that for each \(z_{\rm in}\in\mathcal B\) there exists \(F\in\mathcal F_J\) with \(\operatorname{supp}z_{\rm in}\subset F\times\R\). Then \eqref{strip} and \eqref{spatial-tail} hold. For some \(\gamma_J>0\) and all \(0\le\sigma\le k\), uniformly in the parameters of \eqref{tracking},
\begin{equation}\label{localized-tracking}
 \begin{aligned}
 &\|z_g^\varepsilon(\tau+T;\tau,z_{\rm in})-(U_g^\varepsilon(\tau+T),0)\|_{X^\sigma}^2\\
 &\quad\le C_J(1+T)^{-\gamma_J(1-\sigma/k)}
 \left([\log(e+T)]^{-\gamma_J/(k+1)}
   +\|(I-J_{(1+T)^{\gamma_J/(16k)}})\Lambda_1^{-1}f\|_{L^2(\R;H^k)}^2\right)^{\sigma/k}.
 \end{aligned}
\end{equation}
For \(\sigma=0\), \eqref{localized-tracking} requires only \(\operatorname{supp}b_{\rm in}\subset F\times\R\).

For \(f=0\), \eqref{datasmall} alone suffices for the following approximation estimate. For every \(F\in\mathcal F_J\) and every \(y\in H^k\times H^k\) supported in \(F\times\R\),
\begin{equation}\label{spatial-unforced}
 \|z_0^\varepsilon(T;0,z_{\rm in})\|_{X^k}^2
 \le C(1+T)^{-c/J^2}\|z_{\rm in}\|_{X^k}^2
      +C\|z_{\rm in}-y\|_{H^k\times H^k}^2 .
\end{equation}
In \eqref{spatial-unforced}, \(c,C\) depend only on \(k,\alpha,\eta,\kappa\) and the \(X^k\) bound of \(\mathcal B\). The approximating pair \(y\) need not be solenoidal.

Under \eqref{strip} and \eqref{initial-tail}, \eqref{eq:all-time-limit} holds with \(\sigma=k\) and \(T\ge h\) for every \(h>0\). The same convergence holds on \(T\ge0\) under \eqref{strip} and the stronger condition
\begin{equation}\label{cone-tail}
 \lim_{B\to\infty}\sup_{z_{\rm in}\in\mathcal B}
 \int_{\langle\xi\rangle>B\langle\xi_1\rangle}
 \langle\xi\rangle^{2k}|\widehat z_{\rm in}(\xi)|^2\,d\xi=0 .
\end{equation}
There exist families satisfying \eqref{strip} and \eqref{initial-tail} for which \eqref{eq:all-time-limit} fails at \(\sigma=k\).

For each integer \(d\ge2\) there exist two families of real solenoidal Schwartz data \(\{(u_n,b_n)\}\) and \(\{(-u_n,b_n)\}\) with \(\|u_n\|_{H^k}\to0\) and identical Fourier products
\begin{equation}\label{joint-products}
 \prod_{j=1}^r\widehat z_{\nu_j}(\xi^{(j)}),\qquad
 \sum_{j=1}^r\xi^{(j)}=0,\qquad 1\le r\le d,\quad 1\le\nu_j\le4 ,
\end{equation}
Here \(z=(u_1,u_2,b_1,b_2)\), and equality holds for each \(n\) and each choice of frequencies and indices in \eqref{joint-products}. For \(f=0\), \(\{(u_n,b_n)\}\) is uniformly attracted to zero in \(X^k\) over \(\varepsilon\in[0,1]\), whereas \(\{(-u_n,b_n)\}\) admits no compact attracting set at any fixed viscosity. The condition
\[
 \lim_{r\downarrow0}\sup_{\mathcal B}\|P_r^{\rm h}b_{\rm in}\|_{H^k}=0
\]
is neither necessary nor sufficient for compact attraction in \(X^k\).

\smallskip\noindent\textup{(vi) Sharp Hausdorff estimates.}
For \(0\le\sigma\le k\), \(\beta\ge0\) and every sufficiently small \(\rho>0\), the attracting sets \eqref{identified} associated with the same force satisfy, as \(\varepsilon\downarrow0\),
\begin{equation}\label{log-viscosity}
 \sup_{\|L_\beta\Lambda_1^{-1} f\|_{L^2(\R;H^k)}\le\rho}
 d_H^{X^\sigma}(\mathcal A_\varepsilon,\mathcal A_0)
 \asymp \begin{cases}
 \varepsilon^{(k-\sigma)/2}[\log(e+\varepsilon^{-1})]^{-\beta},& k-\sigma<2,\\
 \varepsilon,& k-\sigma\ge2 .
 \end{cases}
\end{equation}
For \(k-\sigma\ge2\), a single smooth force attains the order \(\varepsilon\). For \(k-\sigma<2\), each fixed admissible force with \(L_\beta\Lambda_1^{-1} f\in L^2(\R;H^k)\) satisfies
\begin{equation}\label{fixed-viscosity}
 \lim_{\varepsilon\downarrow0}\frac{[\log(e+\varepsilon^{-1})]^\beta}
 {\varepsilon^{(k-\sigma)/2}}\,d_H^{X^\sigma}(\mathcal A_\varepsilon,\mathcal A_0)=0 .
\end{equation}
The convergence in \eqref{fixed-viscosity} is uniform on bounded sets of admissible \(L_\beta\Lambda_1^{-1} f\) with uniformly vanishing spatial Fourier tails in \(L^2(\R;H^k)\).

For every positive \(m(\varepsilon)\to0\) there exist a single force in the ball in \eqref{log-viscosity}, vanishing for \(t<0\), and a sequence \(\varepsilon_j\downarrow0\) such that, for every \(S>0\) and \(0\le k-\sigma<2\) with \(\sigma\ge0\),
\begin{equation}\label{simultaneous}
 \begin{aligned}
 &\frac{[\log(e+\varepsilon_j^{-1})]^\beta}{m(\varepsilon_j)\varepsilon_j^{(k-\sigma)/2}}\\
 &\qquad\times\min\left\{d_H^{X^\sigma}(\mathcal A_{\varepsilon_j},\mathcal A_0),\,
 \sup_{0\le t\le S}\|U_f^{\varepsilon_j}(t)-U_f^0(t)\|_{H^\sigma}\right\}
 \longrightarrow\infty .
 \end{aligned}
\end{equation}
In \eqref{simultaneous}, \(U_f^{\varepsilon_j}(0)=U_f^0(0)=0\). For \(1\le k<2\), the infimum over \(T\ge1\) in \eqref{slow-means} tends to infinity along the same sequence for this force.

\smallskip\noindent\textup{(vii) Sharp condition on the force norm.}
In part \textup{(vii)} the force bound \eqref{multiplier-ball} replaces both \(\Lambda_1^{-1}f\in L^2(\R;H^k)\) and \eqref{datasmall}. Fix \(0\le\varepsilon_*\le1\) and a measurable even function \(\mathfrak m:\R^2\to(0,\infty)\). Put
\[
 d_*(\xi)=\alpha+\eta\xi_1^2+\varepsilon_*\xi_2^2 .
\]
For \(r_0>0\) consider solenoidal \(f\in L^2_{\rm loc}(\R;L^2)\) such that
\begin{equation}\label{multiplier-ball}
 \|\mathfrak m(D)f\|_{L^2(\R;H^k)}^2
 :=\int_\R\!\int_{\R^2} \mathfrak m(\xi)^2\langle\xi\rangle^{2k}
              |\widehat f(t,\xi)|^2\,d\xi\,dt\le r_0^2 ,
\end{equation}
where the Fourier transform is in space. The following conditions are equivalent.
\begin{itemize}
 \item[\textup{(a)}] There is a constant \(c>0\) such that
 \begin{equation}\label{force-threshold}
       \mathfrak m(\xi)\sqrt{d_*(\xi)}\ge c\quad\text{for a.e. }\xi\in\R^2 .
 \end{equation}
 \item[\textup{(b)}] For some \(r_0>0\), every \(f\) satisfying \eqref{multiplier-ball} generates global solutions for all \(\varepsilon\in[\varepsilon_*,1]\) from every bounded \(\mathcal B\subset X^k\) with
 \(\sup_{\mathcal B}\|z_{\rm in}\|_{X^1}\le\delta/2\) satisfying \eqref{strip} and \eqref{initial-tail}. For each \(f\) a compact set in \(X^k\) attracts all these families, with convergence for each family uniform in \(\varepsilon\), initial time and time translates of \(f\).
 \item[\textup{(c)}] For some \(r_0>0\), every smooth force satisfying \eqref{multiplier-ball} and vanishing for \(t\le0\) generates a relatively compact positive orbit in \(X^k\) from rest at time zero for \(\varepsilon=\varepsilon_*\).
\end{itemize}
In \textup{(b)} one may replace \([\varepsilon_*,1]\) by any nonempty subset of \([0,1]\) with infimum \(\varepsilon_*\). If \eqref{force-threshold} fails, one can choose the counterexample to \textup{(c)} with both \(\|\mathfrak m(D)f\|_{L^2(\R;H^k)}\) and the supremum of the \(X^k\) norm of the solution arbitrarily small. For every \(\gamma>1\), the multiplier \(\Lambda_1^{-\gamma}\) admits a single counterexample for all \(0\le\varepsilon\le1\). When \(k>1\), the force in this last example can satisfy \eqref{datasmall} with \(z_{\rm in}=0\), although \(\Lambda_1^{-1}f\notin L^2(\R;H^k)\).
\end{theorem}

\noindent\emph{Individual solutions and bounded families.}
For a singleton \(\mathcal B=\{z_{\rm in}\}\), dominated convergence gives \eqref{strip} and \eqref{initial-tail}. Hence \eqref{tracking} holds in \(X^k\) by Theorem~\ref{attraction}\textup{(v)}. For each fixed \(g,\tau\), \eqref{fixed-tail-decay} applied to \(g(\tau+\cdot)\) gives \(z_g^\varepsilon(\tau+T;\tau,z_{\rm in})\to0\) in \(X^k\). Both conclusions hold uniformly over all spatial translates of \(z_{\rm in}\), since translation preserves the Fourier energy density. Now consider the family
\begin{equation}\label{wide-fields}
 u_{\rm in}=0,\qquad b_{\rm in}=\nabla^\perp\big(aL^{-1/2}G(x_1/L)H(x_2)\big),
 \qquad L\ge1,\qquad \nabla^\perp=(-\partial_2,\partial_1),
\end{equation}
where \(a>0\) and \(G,H\) are nonzero real Schwartz functions on \(\R\) with \(\operatorname{supp}\widehat G\subset[-1,1]\). Then \(\sup_{L\ge1}\|b_{\rm in}\|_{H^k}\le C_k a\) and
\(\mathfrak d(\mathcal B)\ge a\|G\|_2\|H'\|_2>0\). For \(f=0\) and sufficiently small \(a\), \eqref{local-decay} gives uniform decay of the magnetic energy on unit balls, while \eqref{exact-distance} and the velocity estimate in \eqref{local-decay} give
\[
 \lim_{T\to\infty}\sup_{\mathcal B}\|b^\varepsilon(T)\|_2
     =\mathfrak d(\mathcal B)>0 .
\]
Thus no compact set attracts a whole ball about the origin, however small.

\medskip\noindent\emph{Construction of the test in \eqref{endpoint-test}.}
Let \(\mathbb P\) be the Leray projection. For pairs \(v=(u,b)\), \(w=(a,c)\) write
\[
 \begin{aligned}
 \mathcal L_\varepsilon v
 &=\big((\eta\partial_1^2+\varepsilon\partial_2^2-\alpha)u,\kappa\partial_1^2b\big),\\
 \mathcal Q(v,w)
 &=\big(\mathbb P(b\cdot\nabla c-u\cdot\nabla a),
        \mathbb P(b\cdot\nabla a-u\cdot\nabla c)\big).
 \end{aligned}
\]
The second projection in \(\mathcal Q(v,v)\) acts as the identity. For dyadic \(N\ge2\) put
\begin{equation}\label{test-scales}
 M=N^{(k+1/8)/(k+1/4)},\qquad L=(MN)^{1/2},\qquad
 K=N^2,\qquad h_N=N^{-14-\lceil k\rceil}.
\end{equation}
Choose any \(1\le\omega_N\le N/M\) with \(\omega_N\to\infty\), for instance \(\omega_N=\min\{\log(e+N),N/M\}\). For \(g\in\mathcal H(f)\) start with
\[
 Z_N^0=J_M z_{\rm in},\qquad
 Y_N^0=(J_{N\omega_N}-J_{N/\omega_N})z_{\rm in}.
\]
For \(j\ge0\) define
\begin{equation}\label{data-iteration}
 \begin{aligned}
 Z_N^{j+1}&=Z_N^j+h_N\big(\mathcal L_\varepsilon Z_N^j+
                    J_L\mathcal Q(Z_N^j,Z_N^j)\big)
       +\left(J_M\int_{jh_N}^{(j+1)h_N}g(t)\,dt,0\right),\\
 Y_N^{j+1}&=Y_N^j+h_N\big(\mathcal L_\varepsilon Y_N^j+
        J_K[\mathcal Q(Z_N^j,Y_N^j)+\mathcal Q(Y_N^j,Z_N^j)]\big).
 \end{aligned}
\end{equation}
In \eqref{data-iteration}, \(Z_N^j\) depends only on frequencies up to \(M=o(N)\) of the initial data and the force. For fixed \(Z_N^j\), the equation for \(Y_N^j\) is linear in the initial data on \(N/\omega_N<|\xi|\le N\omega_N\). We denote its magnetic component by \(Y_{N,b}^j\). Since \(g(\tau+\cdot)\in\mathcal H(f)\), one may take \(\tau=0\) in \eqref{endpoint-test}.

For fixed \(m,N\), the recursion \eqref{data-iteration} requires \(m/h_N\) steps. In \eqref{endpoint-test} one sums over all dyadic \(N\ge R\), lets \(R\to\infty\) at fixed \(m\), and then takes the lower limit as \(m\to\infty\). By \eqref{average-defect}, the omitted velocity energy and the magnetic energy outside \(|\xi_1|\le m^{-1/4}\) contribute at most \(Cm^{-1/2}\) to the time average of the high-frequency tail. Estimate \eqref{restart-tail} bounds the tail at every \(t\ge m\) by its average on \([0,m]\) and the tail of the force.

\medskip\noindent\emph{Spatial and Fourier localization.}
In \eqref{spatial-tail} the set \(F\) may depend on \(z_{\rm in}\) and on \(N\). The class \(\mathcal F_J\) contains unbounded sets for large \(J\). For example, let
\[
 F=\bigcup_{j\ge1}[2^j,2^j+1].
\]
For \(r\ge1\) the intervals with \(2^j\le4r\) have their \(r\)-neighborhoods in \([-r,6r]\). Among the others at most \(1+\log_2(2+J)\) have \(r\)-neighborhoods meeting a given interval of length \(Jr\), so \eqref{horizontal-gaps} holds for \(J\) sufficiently large.

Suppose each datum is supported in \(F\times\R\) for some \(F\in\mathcal F_J\), with \(J\) fixed. The strip estimate \eqref{support-strip} then holds uniformly in the location of \(F\). For \(f=0\), taking \(y=z_{\rm in}\) in \eqref{spatial-unforced} gives algebraic decay even at order \(k\). For instance, take
\[
 u_n=0,\qquad b_n=c\,n^{-k-1}\nabla^\perp\big(\psi(x)\cos(nx_2)\big),
 \qquad 0\ne\psi\in C_c^\infty(\R^2),
\]
with \(c>0\) small. For fixed \(R,B\), translation of \(\widehat\psi\) by \(\pm n e_2\) and dominated convergence give the limit \(c^2\|\psi\|_2^2/2\) for the integral in \eqref{initial-tail}. Thus \eqref{initial-tail} fails for this family. More generally, \eqref{spatial-unforced} implies uniform decay in \(X^k\) whenever, for every \(\rho>0\), one can choose \(J\) so that each datum is within \(\rho\) in \(H^k\times H^k\) of a pair supported in \(F\times\R\) for some \(F\in\mathcal F_J\). Taking \(T\to\infty\) at fixed \(J\) leaves an upper bound \(C\rho^2\) for the squared norm.

Since \(H_k(r)/r\to0\), \eqref{cone-tail} implies \eqref{initial-tail}. Both allow a nonvanishing \(H^k\) tail, for instance for magnetic fields of fixed small \(H^k\) norm supported in Fourier space on \(n<|\xi_1|<2n\), \(|\xi_2|<1\), with zero initial velocities. Section~\ref{sec:viscosity} gives examples where convergence as \(\varepsilon\downarrow0\) fails in \(X^k\) at times tending to zero under \eqref{initial-tail}, and at \(T=1\) without \eqref{initial-tail}.

\medskip\noindent\emph{Rates of attraction.}
Wiegner~\cite{Wiegner} compared the decay of Leray solutions of the Navier--Stokes equations on \(\R^n\) with that of the Stokes flow. In particular, for the unforced planar equations and \(0<a<1\),
\[
 \|e^{t\Delta}u_{\rm in}\|_2=O(t^{-a})
 \quad\Longrightarrow\quad
 \|u(t)-e^{t\Delta}u_{\rm in}\|_2=o(t^{-a}).
\]
Brandolese, Pageard and Perusato~\cite[Theorem~1.3]{BPP} proved the same implication with \(t^{-a}\) replaced by a positive decreasing function \(\Phi(t)\to0\) satisfying \(t^{-1}\int_0^t\Phi(s)\,ds\le C\Phi(t)\). This includes negative powers of \(\log(e+t)\). For the three-dimensional MHD system with full viscosity and horizontal magnetic diffusion, Li~\cite{Li} showed that nonlinear interactions contribute to the leading term of the horizontal magnetic field.

For \eqref{sys}, the limit formula \eqref{exact-distance} gives no rate for an individual solution. In fact, for every positive function \(\gamma(T)\to0\), Section~\ref{sec:necessity} constructs a single smooth, small initial magnetic field with an \(L^2\) potential and \(u_{\rm in}=0\), \(f=0\), such that
\begin{equation}\label{arbitrary}
 \lim_{T\to\infty}\frac{\inf_{0\le\varepsilon\le1}
                \|b^\varepsilon(T)\|_2}{\gamma(T)}=\infty .
\end{equation}

In the construction of \eqref{arbitrary}, \(\widehat b_{\rm in}\) is supported in \(1\le|\xi|\le\sqrt8\). The frequencies accumulate at \(\xi_1=0\) away from the origin.

A uniform \(L^p\) bound on the initial potentials, \(1\le p<2\), excludes the family \eqref{wide-fields}, since the \(L^p\) norms grow like \(L^{1/p-1/2}\). The transport-diffusion equation \eqref{fluxbalance} for the magnetic potential and Fourier splitting in \(\xi_1\) give the decay estimate \eqref{fluxdecay}, from which we obtain the rates in Theorem~\ref{rates}.

For \(z=(u,b)=z_g^\varepsilon(t;\tau,z_{\rm in})\) and \(0\le\sigma\le k\), the form of \(\mathcal A_\varepsilon\) in \eqref{identified} gives
\begin{equation}\label{distance-sandwich}
 \|b\|_{H^\sigma}
 \le\inf_{y\in\mathcal A_\varepsilon}\|z-y\|_{X^\sigma}
 \le\|z-(U_g^\varepsilon(t),0)\|_{X^\sigma}.
\end{equation}
It therefore suffices to bound the tracking error from above and the magnetic norm from below. For example, under \eqref{datasmall} with a uniform \(L^1\) bound on the initial potentials, the optimal uniform \(L^2\) rate is \(T^{-k/(4k+6)}\). With zero initial velocity and force, a single initial field with \(L^1\) potential can satisfy
\[
 \inf_{0\le\varepsilon\le1}\|b^\varepsilon(T)\|_2
 \ge cT^{-k/(4k+6)}(\log T)^{-\gamma}
 \quad\text{for all large }T,
 \qquad c>0,
\]
if and only if \(\gamma>\tfrac12+k/(2k+3)\). At the critical exponent, the distance to \(\mathcal A_\varepsilon\) divided by \(T^{-k/(4k+6)}(\log T)^{-\gamma}\) is arbitrarily small on some intervals \([T,4T]\) and arbitrarily large on others for a residual set of initial potentials.

\Needspace{10\baselineskip}
For the unforced Navier--Stokes equations on \(\R^n\), Brandolese, Perusato and Zingano~\cite{BPZ} proved that Leray solutions with algebraic \(L^2\) decay form a meagre set in the topology induced by the \(L^2\) distance between initial velocities. Here we fix the initial velocity and the force and vary the magnetic potential in the open set \(\mathcal O\) of Theorem~\ref{rates}\textup{(vii)}. Below order \(k\), every admissible potential gives algebraic decay.

Given any positive \(m(T)\to0\), Theorem~\ref{rates}\textup{(iii)} gives a single initial field for which the ratio in \eqref{single-slow} is unbounded along a sequence of times. For \(\sigma<k\), a lower bound of the form \eqref{persistent-lower} for all sufficiently large times requires the summability condition \eqref{persistent-sub} by \eqref{common-upper}. Theorem~\ref{rates}\textup{(v)} proves the converse. Corollary~\ref{cor:critical} describes the oscillations at the critical rates.

\begin{theorem}[Optimal rates of attraction]\label{rates}
Assume \eqref{datasmall}. For some \(1\le p<2\), suppose the initial magnetic fields have potentials satisfying
\begin{equation}\label{potentialdata}
 b_{\rm in}=\nabla^\perp\psi_{\rm in},\qquad
 \sup_{(u_{\rm in},b_{\rm in})\in\mathcal B}\|\psi_{\rm in}\|_{L^p}<\infty.
\end{equation}

Let \(\beta\ge0\) and assume
\begin{equation}\label{weighted-data}
 \sup_{z_{\rm in}\in\mathcal B}\|L_\beta z_{\rm in}\|_{X^k}
       +\|L_\beta\Lambda_1^{-1} f\|_{L^2(\R;H^k)}<\infty .
\end{equation}
For \(\theta=(2-p)/p\) and \(0\le\sigma\le k\), set
\begin{equation}\label{rate-profile}
 \mathcal R_{\sigma,\beta}(T)
 =(1+T)^{-\frac{(k-\sigma)\theta}{2(2k+2+\theta)}}
 [\log(e+T)]^{-\frac{(2\sigma+2+\theta)\beta}{2k+2+\theta}} .
\end{equation}
For a fixed initial state write
\[
 \mathcal E_\sigma(T;z_{\rm in})=
 \sup_{\substack{0\le\varepsilon\le1,\ \tau\in\R\\g\in\mathcal H(f)}}
 \frac{\|z_g^\varepsilon(\tau+T;\tau,z_{\rm in})-
                 (U_g^\varepsilon(\tau+T),0)\|_{X^\sigma}}
      {\mathcal R_{\sigma,\beta}(T)} .
\]

\smallskip\noindent\textup{(i) Uniform rate.}
For \(T\ge0\),
\begin{equation}\label{sharpupper}
 \sup_{z_{\rm in}\in\mathcal B} \mathcal E_\sigma(T;z_{\rm in})\le C .
\end{equation}
The constant in \eqref{sharpupper} depends only on \(k,p,\sigma,\beta\), the coefficients and the bounds in \eqref{potentialdata} and \eqref{weighted-data}. For \(\beta=0\) the rate \eqref{rate-profile} is algebraic below order \(k\). At \(\sigma=k\), \(\mathcal R_{k,\beta}(T)=[\log(e+T)]^{-\beta}\).

\smallskip\noindent\textup{(ii) Optimality over bounded families.}
For each \(k,p,\beta\) there exists a family satisfying \eqref{datasmall}, \eqref{potentialdata} and \eqref{weighted-data}, with zero initial velocities and smooth compactly supported magnetic fields, such that for zero force and all sufficiently large \(T\),
\begin{equation}\label{sharplower}
 \sup_{z_{\rm in}\in\mathcal B}\ \inf_{0\le\varepsilon\le1}
    \|b^\varepsilon(T;0,z_{\rm in})\|_{H^\sigma}
 \ge c_\sigma\mathcal R_{\sigma,\beta}(T),\qquad 0\le\sigma\le k .
\end{equation}
For \(\beta=0\) no compact subset of \(X^k\) uniformly attracts the family in \eqref{sharplower}.

\smallskip\noindent\textup{(iii) A fixed initial state.}
For every \(z_{\rm in}\in\mathcal B\), \(\mathcal E_\sigma(T;z_{\rm in})\to0\) as \(T\to\infty\), uniformly in \(z_{\rm in}\) if \(L_\beta\mathcal B\) satisfies \eqref{initial-tail}. For each positive \(m(T)\to0\) there is a single magnetic field satisfying \eqref{datasmall}, \eqref{potentialdata} and \eqref{weighted-data} with \(u_{\rm in}=0\), \(f=0\), such that
\begin{equation}\label{single-slow}
 \limsup_{T\to\infty}\ \inf_{\substack{0\le\sigma\le k\\0\le\varepsilon\le1}}\frac{\|b^\varepsilon(T)\|_{H^\sigma}}
 {m(T)\mathcal R_{\sigma,\beta}(T)}=\infty .
\end{equation}

\smallskip\noindent\textup{(iv) Simultaneous bounds at all Sobolev orders.}
Put \(I_j=[4^j,4^{j+1}]\), \(j\ge1\), and
\[
 \frac1{q_\sigma}=\frac12+\frac{(k-\sigma)\theta}{2k+2+\theta}.
\]
For every fixed \(z_{\rm in}\in\mathcal B\) there is a nonnegative sequence
\((h_i)_{i\ge1}\) with \(\sum_i h_i\le1\) such that for all \(j\ge1\) and \(0\le\sigma\le k\),
\begin{equation}\label{common-upper}
 \sup_{\substack{T\in I_j,\ 0\le\varepsilon\le1\\
                  \tau\in\R,\ g\in\mathcal H(f)}}
 \|z_g^\varepsilon(\tau+T;\tau,z_{\rm in})-(U_g^\varepsilon(\tau+T),0)\|_{X^\sigma}^2
 \le C\sum_{i\ge j}\mathcal R_{\sigma,\beta}(4^i)^2 h_i^{2/q_\sigma}.
\end{equation}
In \eqref{common-upper} one sequence \(h\) suffices for all \(\varepsilon,\tau,g,\sigma\). The constant \(C\) is independent of \(z_{\rm in},j,\sigma\).

Conversely, fix a nonnegative sequence \(h\) with \(\sum_i h_i\le1\). For a constant \(\lambda=\lambda(k,p)>0\) put
\[
 \widetilde h_i=\sum_{l\ge1}2^{-\lambda|i-l|}(h_l+2^{-l}).
\]
There exists one magnetic field \(b_{\rm in}\) satisfying \eqref{datasmall}, \eqref{potentialdata} and \eqref{weighted-data}, with \(u_{\rm in}=0\) and \(f=0\), such that the solution from time zero satisfies
\begin{equation}\label{common-lower}
 \|b^\varepsilon(T)\|_{H^\sigma}^2
 \asymp\|z^\varepsilon(T)\|_{X^\sigma}^2
 \asymp\sum_{i\ge j}\mathcal R_{\sigma,\beta}(4^i)^2
                                  \widetilde h_i^{2/q_\sigma}
\end{equation}
for every \(T\in I_j\), \(0\le\varepsilon\le1\), \(0\le\sigma\le k\) and all sufficiently large \(j\). The constants in \eqref{common-lower} and the threshold for \(j\) are independent of \(h,\varepsilon,\sigma\). If \(h_i>0\) and \(h_{i+1}/h_i\to1\), one may replace \(\widetilde h_i\) by \(h_i\) in \eqref{common-lower} with constants depending on \(h\).

\smallskip\noindent\textup{(v) Lower bounds for all large times.}
Fix \(0\le\sigma\le k\) and a bounded function \(m:[2,\infty)\to(0,\infty)\). A single initial field satisfying \eqref{datasmall}, \eqref{potentialdata} and \eqref{weighted-data} with \(u_{\rm in}=0\) and \(f=0\) can satisfy
\begin{equation}\label{persistent-lower}
 \inf_{0\le\varepsilon\le1}\|b^\varepsilon(T)\|_{H^\sigma}
 \ge c\,m(T)\mathcal R_{\sigma,\beta}(T)
 \qquad\text{for all sufficiently large }T
\end{equation}
if and only if \(m\) satisfies the following summability or decay condition. For \(0\le\sigma<k\) the condition is
\begin{equation}\label{persistent-sub}
 \sum_{j\ge1}\Big(\sup_{T\in I_j}m(T)\Big)^{q_\sigma}<\infty .
\end{equation}
For \(\sigma=k\) the condition is
\begin{equation}\label{persistent-top}
 \begin{cases}
 \displaystyle\sum_{j\ge1}\Big(\sup_{4^{2^j}\le T\le4^{2^{j+1}}}m(T)\Big)^2<\infty,
      &\beta>0,\\
 m(T)\to0\quad(T\to\infty),&\beta=0 .
 \end{cases}
\end{equation}
For the forced problem, \(m(T)=\mathcal E_\sigma(T;z_{\rm in})\) satisfies \eqref{persistent-sub} when \(\sigma<k\) and \eqref{persistent-top} when \(\sigma=k\). For fixed \(\sigma\), the sums in \eqref{persistent-sub} and \eqref{persistent-top} are bounded uniformly in \(z_{\rm in}\in\mathcal B\).

\smallskip\noindent\textup{(vi) Horizontal integrability of the potential.}
In place of \eqref{potentialdata} assume that \(b_{\rm in}=\nabla^\perp\psi_{\rm in}\) and
\begin{equation}\label{horizontal-potential}
 \sup_{z_{\rm in}\in\mathcal B}
 \|\psi_{\rm in}\|_{L^r(\R_{x_1};L^2(\R_{x_2}))}<\infty,
 \qquad 1\le r<2.
\end{equation}
Set \(a=(1/r-1/2)/(k+1)\). With the replacements
\begin{equation}\label{horizontal-profile}
 \mathcal R_{\sigma,\beta}(T)
 =(1+T)^{-(k-\sigma)a/2}
 [\log(e+T)]^{-(\sigma+1)\beta/(k+1)},\qquad
 \frac1{q_\sigma}=\frac12+(k-\sigma)a ,
\end{equation}
all assertions \textup{(i)}--\textup{(v)} hold for \(1\le r<2\), with constants depending on \(r\) in place of \(p\). In particular the horizontal \(L^1_{x_1}L^2_{x_2}\) assumption gives the sharp \(L^2\) rate \(T^{-k/(4k+4)}\) when \(\beta=0\).

\smallskip\noindent\textup{(vii) Prescribed velocity and force.}
Fix a solenoidal initial velocity \(v\) and a force \(f\) with \(L_\beta v\in H^k\), \(L_\beta\Lambda_1^{-1}f\in L^2(\R;H^k)\) and
\begin{equation}\label{room}
 \|v\|_{H^1}^2+\alpha^{-1}\|\Lambda_1^{-1} f\|_{L^2(\R;H^1)}^2<\delta^2 .
\end{equation}
Let \(Y=L^p(\R^2)\) in \eqref{potentialdata} or \(Y=L^r_{x_1}L^2_{x_2}\) in \eqref{horizontal-potential}. Use the space of initial potentials
\[
 \mathcal P_Y=\{\psi\in Y:L_\beta\nabla^\perp\psi\in H^k\},\qquad
 \|\psi\|_{\mathcal P_Y}=\|\psi\|_Y+\|L_\beta\nabla^\perp\psi\|_{H^k}.
\]
The admissible potentials form the open set
\[
 \mathcal O=\left\{\psi\in\mathcal P_Y:
 \|(v,\nabla^\perp\psi)\|_{X^1}^2+
   \alpha^{-1}\|\Lambda_1^{-1}f\|_{L^2(\R;H^1)}^2<\delta^2\right\}.
\]

Fix \(\psi_*\in\mathcal O\), \(\varrho>0\), \(0\le\sigma\le k\) and a bounded \(m:[2,\infty)\to(0,\infty)\). There exists \(\psi_{\rm in}\in\mathcal O\) with \(\|\psi_{\rm in}-\psi_*\|_{\mathcal P_Y}<\varrho\) satisfying
\begin{equation}\label{forced-inf}
 \inf_{\substack{0\le\varepsilon\le1,\ \tau\in\R\\g\in\mathcal H(f)}}
 \|b_g^\varepsilon(\tau+T;\tau,(v,\nabla^\perp\psi_{\rm in}))\|_{H^\sigma}
 \ge c\,m(T)\mathcal R_{\sigma,\beta}(T)
\end{equation}
for all sufficiently large \(T\) if and only if \eqref{persistent-sub} holds for \(\sigma<k\) or \eqref{persistent-top} holds for \(\sigma=k\). There also exists a family of smooth compactly supported initial magnetic fields with the same initial velocity \(v\) for which \eqref{sharplower} holds with the infimum taken over \(\varepsilon,\tau,g\) as in \eqref{forced-inf}. When \(\beta=0\), no compact subset of \(X^k\) uniformly attracts this family.

There exists a nonnegative sequence \((\rho_i^{\rm bg})\in\ell^1\), depending only on \(v,f\) and the fixed parameters, with the following property. For each nonnegative \(h\) with \(\sum_i h_i\le1\), one can choose \(\psi_{\rm in}\in\mathcal O\) with \(\|\psi_{\rm in}-\psi_*\|_{\mathcal P_Y}<\varrho\) such that
\begin{equation}\label{forced-realization}
 \begin{aligned}
 \|b_g^\varepsilon(\tau+T)\|_{H^\sigma}^2
 &\asymp\|z_g^\varepsilon(\tau+T)-(U_g^\varepsilon(\tau+T),0)\|_{X^\sigma}^2\\
 &\asymp\sum_{i\ge j}\mathcal R_{\sigma,\beta}(4^i)^2
                         (\widetilde h_i+\rho_i^{\rm bg})^{2/q_\sigma}.
 \end{aligned}
\end{equation}
In \eqref{forced-realization}, \eqref{generic-slow} and \eqref{generic-fast} the initial state at time \(\tau\) is \((v,\nabla^\perp\psi_{\rm in})\). The constants in \eqref{forced-realization} may depend on \(\psi_*,\varrho\) and are uniform in \(T\in I_j\), \(0\le\sigma\le k\), \(\varepsilon,\tau,g,h\) for all large \(j\). The sequence \((\rho_i^{\rm bg})\) accounts for the contribution of \(v,f\) in the upper bound. One may take \(\rho_i^{\rm bg}=0\) for all \(i\) if, for some \(s>0\),
\begin{equation}\label{smoother-background}
 v\in H^{k+s},\qquad \Lambda_1^{-1}f\in L^2(\R;H^{k+s}).
\end{equation}
Under \eqref{smoother-background}, the exponent \(\lambda\) in the definition of \(\widetilde h_i\) in part \textup{(iv)} may also depend on \(s\).

For each sequence \(m_j>0\) tending to zero there is a dense \(G_\delta\) subset of \(\mathcal O\), possibly depending on \((m_j)\), on which
\begin{equation}\label{generic-slow}
 \limsup_{j\to\infty}\ \inf_{\substack{T\in I_j,\ 0\le\sigma\le k\\
                    0\le\varepsilon\le1,\ \tau\in\R,\ g\in\mathcal H(f)}}
 \frac{\|b_g^\varepsilon(\tau+T)\|_{H^\sigma}}
      {m_j\mathcal R_{\sigma,\beta}(T)}=\infty .
\end{equation}
For any fixed \(s,\zeta\ge0\) such that
\begin{equation}\label{fast-background}
 L_\zeta v\in H^{k+s},\qquad L_\zeta\Lambda_1^{-1}f\in L^2(\R;H^{k+s}),
\end{equation}
one can choose the dense \(G_\delta\) set in \eqref{generic-slow} so that its elements also satisfy
\begin{equation}\label{generic-fast}
 \liminf_{j\to\infty}\ \sup_{\substack{T\in I_j,\ 0\le\sigma\le k\\
                        0\le\varepsilon\le1,\ \tau\in\R,\ g\in\mathcal H(f)}}
 \frac{\|z_g^\varepsilon(\tau+T)-(U_g^\varepsilon(\tau+T),0)\|_{X^\sigma}}
 {(1+T)^{-\frac{k+s-\sigma}{4(k+s+1)}}
           [\log(e+T)]^{-\frac{(\sigma+1)\zeta}{k+s+1}}}=0 .
\end{equation}
The choice \(s=0,\ \zeta=\beta\) is always admissible. For \(Y=L^1_{x_1}L^2_{x_2}\) and this choice of parameters, the supremum in \eqref{generic-fast} tends to zero for every \(\psi_{\rm in}\in\mathcal O\).
\end{theorem}

For nonincreasing \(m\), the sums in \eqref{persistent-sub} and in the case \(\beta>0\) of \eqref{persistent-top} are finite if and only if the respective integrals
\[
 \int_4^\infty m(T)^{q_\sigma}\,\frac{dT}{T}
 \quad\text{and}\quad
 \int_{16}^\infty m(T)^2\,\frac{dT}{T\log T},
\]
are finite, by comparison on consecutive intervals. Thus for \(\sigma<k\) the lower bound \eqref{persistent-lower} with \(m(T)=(\log T)^{-\gamma}\) is attainable precisely when \(\gamma>1/q_\sigma\). At order \(k\) with \(\beta>0\), the corresponding threshold for \(m(T)=[\log\log(e^e+T)]^{-\gamma}\) is \(\gamma>1/2\). In particular, \eqref{single-slow} need not hold with a limit in place of the upper limit.

\Needspace{16\baselineskip}
At the critical exponents, the upper and lower estimates hold on different sequences of intervals \(I_j\). The supremum defining \(\mathcal E_\sigma\) and the infimum in \eqref{forced-inf} are both taken over \(\varepsilon\in[0,1]\), \(\tau\in\R\) and \(g\in\mathcal H(f)\).

\begin{corollary}[Oscillation at the critical decay rates]\label{cor:critical}
Under the hypotheses of Theorem~\ref{rates}\textup{(vii)}, fix \(0<d<k\). Put
\[
 \Sigma_d=
 \begin{cases}
 [0,k-d],&\beta=0,\\
 [0,k-d]\cup\{k\},&\beta>0,
 \end{cases}
 \qquad
 c_{\sigma,j}=
 \begin{cases}
 j^{-1/q_\sigma},&\sigma<k,\\
 (1+\log j)^{-1/2},&\sigma=k,\ \beta>0 .
 \end{cases}
\]
For every \(\psi_{\rm in}\in\mathcal O\) and \(z_{\rm in}=(v,\nabla^\perp\psi_{\rm in})\),
\begin{equation}\label{critical-fast}
 \liminf_{j\to\infty}\ \sup_{\substack{T\in I_j\\\sigma\in\Sigma_d}}
 \frac{\mathcal E_\sigma(T;z_{\rm in})}{c_{\sigma,j}}=0 .
\end{equation}
On a dense \(G_\delta\) subset of \(\mathcal O\), independent of \(d\), one also has
\begin{equation}\label{critical-slow}
 \limsup_{j\to\infty}\ 
 \inf_{\substack{T\in I_j,\ \sigma\in\Sigma_d\\
             0\le\varepsilon\le1,\ \tau\in\R,\ g\in\mathcal H(f)}}
 \frac{\|b_g^\varepsilon(\tau+T;\tau,z_{\rm in})\|_{H^\sigma}}
      {c_{\sigma,j}\mathcal R_{\sigma,\beta}(T)}=\infty .
\end{equation}
\end{corollary}

On \(I_j\) the critical factors are comparable to \((\log T)^{-1/q_\sigma}\) below order \(k\) and to \((\log\log T)^{-1/2}\) at order \(k\) when \(\beta>0\). For \(\beta=0\) there is no corresponding critical factor at order \(k\), since \eqref{persistent-top} allows every positive \(m(T)\to0\).

By \eqref{distance-sandwich}, the squared distance to \(\mathcal A_\varepsilon\) is comparable to the series in \eqref{forced-realization} for the data constructed there. In \eqref{critical-fast} one may replace the norm in the numerator defining \(\mathcal E_\sigma\) by the distance to \(\mathcal A_\varepsilon\), and in \eqref{critical-slow} one may replace the magnetic norm by the same distance. The distance tends to zero for each fixed initial state by Theorem~\ref{attraction}\textup{(v)}. The oscillation in \eqref{critical-fast}--\eqref{critical-slow} occurs after division by \(c_{\sigma,j}\mathcal R_{\sigma,\beta}(T)\).

In Section~\ref{sec:energy} we establish the anisotropic product, energy and stability estimates used in the proofs. Sections~\ref{sec:proof-one} and~\ref{sec:proof-two} are devoted to the proofs of Theorems~\ref{positive} and~\ref{attraction}, respectively. In Section~\ref{sec:proof-three} we prove Theorem~\ref{rates} and Corollary~\ref{cor:critical}.

\section{Preliminaries and auxiliary estimates}\label{sec:energy}
\subsection{Anisotropic product and commutator estimates}\label{sec:products}
For smooth, rapidly decreasing fields on \(\R^2\) with \(\nabla\cdot a=0\),
\[
 ((a\cdot\nabla)c,d)+((a\cdot\nabla)d,c)=\int a\cdot\nabla(c\cdot d)=0.
\]
Testing \eqref{sys} by \((u,b)\) and using the cancellation for \(a=u\) and \(a=b\) gives
\begin{equation}\label{base}
 \tfrac12 E_0'+D_0=(f,u).
\end{equation}

The one-dimensional Sobolev inequality applied separately in \(x_1\) and \(x_2\) gives
\begin{equation}\label{aniso}
 \int|acd|\le\|d\|_2\|ac\|_2
 \le 2\|d\|_2
   (\|a\|_2\|\partial_2a\|_2)^{1/2}
   (\|c\|_2\|\partial_1c\|_2)^{1/2}.
\end{equation}
Indeed \(\|ac\|_2^2\le(\int\sup_{x_2}|a|^2\,dx_1)(\int\sup_{x_1}|c|^2\,dx_2)\).
Fourier inversion and Cauchy--Schwarz with weight
\((1+\lambda^2\xi_1^2)(1+\xi_2^2)\) give
\begin{equation}\label{eq:aniso-linfty}
 \begin{aligned}
 \|v\|_\infty^2\le C\|\widehat v\|_1^2
 &\le C\inf_{\lambda>0}\big(\lambda^{-1}\|v\|_{L^2_{x_1}H^1_{x_2}}^2+
                   \lambda\|\partial_1v\|_{L^2_{x_1}H^1_{x_2}}^2\big)\\
 &\le C\|v\|_{H^1}\|\partial_1v\|_{H^1}.
 \end{aligned}
\end{equation}

Let \(u,h\) be solenoidal vector fields and \(\theta=\theta(x_1)\) a Lipschitz function with \(0\le\theta\le1\). Integrating by parts and using the two divergence constraints, we find
\[
 \begin{aligned}
 \int\theta^2(h\cdot\nabla u)\cdot h
 &=-\int u_1\partial_1\big[\theta^2(h_1^2-h_2^2)\big]
      +\int\theta^2h_1h_2(\partial_1u_2+\partial_2u_1),\\
 \|\theta^2h_1h_2\|_2
 &\le C\|\theta h\|_2\big(\|\theta\partial_1h\|_2+\|\theta'\|_\infty\|h\|_2\big).
 \end{aligned}
\]
For the product estimate we used \eqref{aniso} with \(\partial_2(\theta h_2)=-\theta\partial_1h_1\). Cauchy--Schwarz now yields
\begin{equation}\label{stretch}
 \left|\int\theta^2(h\cdot\nabla u)\cdot h\right|
 \le C(\|u\|_\infty+\|\nabla u\|_2)\|\theta h\|_2
          \big(\|\theta\partial_1h\|_2+\|\theta'\|_\infty\|h\|_2\big).
\end{equation}

\medskip\noindent\emph{Commutators with radial multipliers.}
Let \(A\) be the Fourier multiplier with symbol \(m_A(\xi)=\langle\xi\rangle^k w(\langle\xi\rangle)\), where \(k\ge1\), \(w\ge1\) and \(0\le r w'(r)\le Lw(r)\) for \(r\ge1\). The estimates below apply to smooth solutions and to the orthogonal Fourier truncations of \eqref{sys}. After application of \(A\), testing by \((Au,Ab)\) cancels the transport terms as in \eqref{base}. The remaining nonlinear terms have the form \(([A,v\cdot\nabla]h,Ad)\), where \((v,h,d)\) is \((u,u,u)\) or a permutation of \((u,b,b)\).

Let \(p+q=\xi\). The relation \(p\cdot\widehat v(p)=0\) gives
\[
 |\widehat v(p)\cdot q|
 \le |\widehat v(p)|\big(|q_1|+|p_1|\,|q|/|p|\big)\quad(p\ne0).
\]
If \(|p|\le|q|/2\), then \(\langle q+\theta p\rangle\asymp\langle q\rangle\) for \(0\le\theta\le1\). If \(|p|>|q|/2\), then \(\max\{\langle\xi\rangle,\langle q\rangle\}\le3\langle p\rangle\). The mean value theorem in the first region and \(w(3r)\le3^Lw(r)\) in the second yield
\begin{equation}\label{symbol-difference}
 |m_A(\xi)-m_A(q)|\le C_{k,L}
 \begin{cases}
 |p|m_A(q)/\langle q\rangle,& |p|\le |q|/2,\\
 m_A(p),& |p|>|q|/2 .
 \end{cases}
\end{equation}
By solenoidality and \eqref{symbol-difference},
\[
 \begin{aligned}
 &|m_A(\xi)-m_A(q)|\,|\widehat v(p)\cdot q|\\
 &\quad\le C_{k,L}(|p_1|+|q_1|)|\widehat v(p)|
 \big(m_A(q){\bf1}_{|p|\le |q|/2}+m_A(p){\bf1}_{|p|>|q|/2}\big).
 \end{aligned}
\]
In each Fourier integral the factors at \(\xi\) and at either \(p\) or \(q\) carry \(m_A\). For the terms containing two magnetic fields, the triangle inequality \(|p_1|\le|\xi_1|+|q_1|\) and its permutations transfer the horizontal derivative from the velocity to a magnetic field. After extension of the nonnegative integrands to all \(p,q\), the resulting convolutions involve \(u,b,\partial_1 b\) or \(u,u,\partial_1u\).

If the factor without \(m_A\) is \(u\) or \(b\), Young's convolution inequality \(L^1*L^2\subset L^2\) gives the bounds
\[
 \|\widehat u\|_1\,\|A z\|_2\|\partial_1 A z\|_2,\qquad
 \|\widehat b\|_1\,\|Au\|_2\|\partial_1 Ab\|_2 .
\]
If \(\partial_1 v\) carries no weight, the other two factors are \(Au\) and \(Ah\) with \(v,h\in\{u,b\}\). Apply \eqref{aniso} to the inverse transforms of \(|\widehat{\partial_1v}|\), \(|\widehat{Au}|\) and \(|\widehat{Ah}|\), placing \(\partial_2\) on the first and \(\partial_1\) on the second. Plancherel's identity gives the bound
\[
 C\|Ah\|_2
 (\|\partial_1v\|_2\|\partial_2\partial_1v\|_2)^{1/2}
 (\|Au\|_2\|\partial_1 Au\|_2)^{1/2}
 \le C\|Az\|_2\|\partial_1 v\|_{H^1}D_0(Au,Ab)^{1/2}.
\]
Summing over \((u,u,u)\) and the three permutations of \((u,b,b)\), we obtain
\begin{equation}\label{commutator-all}
 \begin{aligned}
 &\sum_{v,h,d}\big|([A,v\cdot\nabla]h,Ad)\big|\\
 &\quad\le C_{k,L}\left[(\|\widehat u\|_1+\|\partial_1z\|_{X^1})\|Az\|_2
                         D_0(Au,Ab)^{1/2}
       +\|\widehat b\|_1\|Au\|_2\|\partial_1Ab\|_2\right].
 \end{aligned}
\end{equation}

\subsection{Weighted energy estimates}\label{sec:weighted}
For \(A=\Lambda\), \eqref{eq:aniso-linfty} and \eqref{diss} imply
\[
 \|\widehat u\|_1+\|\partial_1z\|_{X^1}\le C D_1^{1/2},\qquad
 \|\widehat b\|_1+\|u\|_{H^1}\le C E_1^{1/4}D_1^{1/4}.
\]
Since \(D_0(\Lambda u,\Lambda b)=D_1\), the right-hand side of \eqref{commutator-all} is bounded by \(CE_1^{1/2}D_1\). The \(H^1\) energy inequality becomes
\begin{equation}\label{bootstrap}
 \tfrac12 E_1'+D_1
 \le (\Lambda_1^{-1} \Lambda f,\Lambda_1\Lambda u)+C_{\alpha,\eta,\kappa}\sqrt{E_1}\,D_1 .
\end{equation}
For any scalar Fourier multiplier \(A\), duality in the horizontal variable gives
\begin{equation}\label{force-dual}
 \begin{aligned}
 |(Af,Au)|
 &\le \|A\Lambda_1^{-1}f\|_2\,\|\Lambda_1 Au\|_2\\
 &\le \alpha^{-1}\|A\Lambda_1^{-1}f\|_2^2+
     \tfrac14\big(\alpha\|Au\|_2^2+\eta\|\partial_1 Au\|_2^2\big).
 \end{aligned}
\end{equation}
Choose \(\delta>0\) so that \(4C_{\alpha,\eta,\kappa}\delta\le1/4\) in \eqref{bootstrap}. While \(E_1^{1/2}\le2\delta\), \eqref{bootstrap}, \eqref{force-dual} and \eqref{eq:small-halfline} imply
\begin{equation}\label{order-one-estimate}
 E_1(t)+\int_0^t D_1(s)\,ds
 \le E_1(0)+2\alpha^{-1}\int_0^t\|\Lambda_1^{-1}f(s)\|_{H^1}^2\,ds\le2\delta^2 .
\end{equation}
Continuity excludes a first time at which \(E_1=4\delta^2\). Replacing \(\delta\) by \(2\delta\) in \eqref{eq:small-halfline} gives the same estimate with upper bound \(8\delta^2\), since the corresponding threshold for \(E_1^{1/2}\) is \(4\delta\). At each \(d\ge0\), \eqref{order-one-estimate} gives
\begin{equation}\label{restart-smallness}
 \begin{aligned}
 &E_1(d)+\alpha^{-1}\int_d^\infty\|\Lambda_1^{-1}f(t)\|_{H^1}^2\,dt\\
 &\qquad\le E_1(0)+2\alpha^{-1}\int_0^\infty\|\Lambda_1^{-1}f(t)\|_{H^1}^2\,dt
 \le 2\delta^2 .
 \end{aligned}
\end{equation}

\medskip\noindent\emph{Propagation of weighted Fourier norms.}
For \(A\) as in \eqref{symbol-difference}, Young's inequality gives
\[
 C_{k,L}\|\widehat b\|_1\|Au\|_2\|\partial_1 Ab\|_2
 \le\tfrac{\kappa}{8}\|\partial_1 Ab\|_2^2+
       \big(\tfrac{\alpha}{8}+C_{k,L}'\|\widehat b\|_1^4\big)\|Au\|_2^2 .
\]
Estimating the first term of \eqref{commutator-all} by Young's inequality and the forcing by \eqref{force-dual}, we obtain
\begin{equation}\label{weighted-differential}
 \begin{aligned}
 \tfrac d{dt}\|Az\|_2^2+D_0(Au,Ab)
 &\le C\alpha^{-1}\|A\Lambda_1^{-1}f\|_2^2\\
 &\quad+C_{k,L}\big(\|\widehat u\|_1^2+
       \|\widehat b\|_1^4+\|\partial_1 z\|_{X^1}^2\big)\|Az\|_2^2 .
 \end{aligned}
\end{equation}
By \eqref{eq:aniso-linfty} the coefficient of \(\|Az\|_2^2\) in \eqref{weighted-differential} is bounded by \(C_{k,L}(1+E_1)D_1\), which belongs to \(L^1(0,\infty)\) by \eqref{order-one-estimate}. Gronwall's inequality yields
\begin{equation}\label{weighted-bound}
 \sup_{t\ge0}\|Az(t)\|_2^2+\int_0^\infty D_0(Au,Ab)\,dt
 \le C_{k,L}\big(\|Az_{\rm in}\|_2^2+\alpha^{-1}\|A\Lambda_1^{-1}f\|_{L^2_tL^2_x}^2\big).
\end{equation}
For Fourier truncations, \eqref{weighted-bound} holds on every interval of existence with a constant independent of its length and of the cutoff. In Section~\ref{sec:construction} we pass to the limit on bounded frequency disks. With \(w=1\), \eqref{weighted-bound} gives \eqref{global}. By \eqref{restart-smallness}, both bounds hold from any starting time \(d\ge0\) with constants independent of \(d\).

The proof of \eqref{symbol-difference} uses only monotonicity of the radial symbol and a bound for its logarithmic derivative with respect to \(\log r\). Thus \eqref{commutator-all} and \eqref{weighted-bound} also hold for any positive symbol \(m(\langle\xi\rangle)\) satisfying \(0\le rm'(r)\le Lm(r)\), uniformly for fixed \(L\).

Suppose a bounded family of data and forces has uniformly vanishing Fourier tails in \(X^k\) for \(z_{\rm in}\) and in \(L^2_tH^k\) for \(\Lambda_1^{-1} f\). Choose \(R_1\ge2\), \(R_{j+1}\ge4R_j\) so that the norms of both tails on \(\{\langle\xi\rangle>R_j\}\) are at most \(2^{-3j}\). For a smooth nondecreasing function \(0\le\theta\le1\), vanishing on \([0,1]\) and equal to one on \([2,\infty)\), put
\begin{equation}\label{tail-weight}
 w(r)=1+\sum_{j\ge1}\theta(r/R_j).
\end{equation}
Since the intervals \([R_j,2R_j]\) are disjoint, \(rw'(r)\le2\|\theta'\|_\infty\) and \(w(r)\to\infty\). The bound \(w(r)^2\le C(1+\sum_{j\ge1}(j+1)^2{\bf1}_{r>R_j})\) implies that the right-hand side of \eqref{weighted-bound} is uniformly bounded over the family.

\medskip\noindent\emph{Logarithmic weights.}
For the class \(\mathcal C_{k,\beta}(\rho)\), take \(w(r)=[\log(e+r)]^\beta\). For fixed data and force, multiply this weight by the unbounded function in \eqref{tail-weight} constructed for \(L_\beta z_{\rm in}\) and \(L_\beta\Lambda_1^{-1}f\). Both choices satisfy \(rw'(r)/w(r)\to0\) since the factor in \eqref{tail-weight} is at least \(j\) on \([R_j,2R_j]\) and its derivative is bounded by \(C/r\). Integrating \(w'/w\) gives, for every \(a>0\),
\begin{equation}\label{weight-ratio}
 \frac{w(r)}{w(s)}\le C_a(r/s)^a\qquad(1\le s\le r).
\end{equation}
For \(1\le k<2\) and any \(N\ge1\),
\begin{equation}\label{weighted-symbol}
 \frac{N^{-4}\xi_2^2\langle\xi\rangle^2}{\alpha+N^{-2}\xi_2^2}
 \le C \min\{(\langle\xi\rangle/N)^4,(\langle\xi\rangle/N)^2\}
 \le C\frac{m_A(\xi)^2}{N^{2k}w(N)^2}.
\end{equation}
The last inequality follows from \eqref{weight-ratio} with \(a=2-k\) below \(N\) and monotonicity of \(w\) above \(N\).

\medskip\noindent\emph{A scalar transport equation.}
Let \(v\in L^\infty_{\rm loc}H^2\) with \(v_t\in L^2_{\rm loc}L^2\) solve \(v_t+u\cdot\nabla v=\kappa\partial_1^2v+F\), with \(\nabla\cdot u=0\) and \(u\in L^2_{\rm loc}(H^1\cap L^\infty)\). For \(1\le p\le2\) and \(d>0\), set
\[
 \Phi_d(s)=(s^2+d^2)^{p/2}-d^p,\qquad
 \Phi_d''(s)=p\big(d^2+(p-1)s^2\big)(s^2+d^2)^{p/2-2}\ge0 .
\]
Since \(\Phi_d''\) is bounded and \(\Phi_d(0)=\Phi_d'(0)=0\), the \(L^2\) chain rule applies and \(u\Phi_d(v)\in W^{1,1}(\R^2)\) a.e. in time. Testing by \(\Phi_d'(v)\) gives
\begin{equation}\label{scalar-contraction}
 \frac d{dt}\int_{\R^2}\Phi_d(v)\,dx
  +\kappa\int_{\R^2}\Phi_d''(v)|\partial_1v|^2\,dx
 =\int_{\R^2}F\Phi_d'(v)\,dx .
\end{equation}

The following estimate for the induction equation controls the energy at an intermediate time in terms of the low horizontal frequencies of the magnetic field at either endpoint.

\begin{lemma}[Energy at intermediate times]\label{lem:selection}
Fix \(k\ge1\) and \(T\ge e\). Let \(z=(u,b)\) solve \eqref{sys} on \([0,T]\) in the class of Theorem~\ref{positive}, with
\[
 \sup_{0\le t\le T} E_k(t)+\int_0^T D_0(t)\,dt\le M .
\]
There exist \(s_+,s_-\in[\sqrt T,T]\) such that, for every \(K\ge1\),
\begin{equation}\label{intermediate-mass}
 \begin{aligned}
 E_0(s_+)^{1/2}
 &\le \|P_{T^{-1/4}}^{\rm h}b(0)\|_2
       +C\big(K(\log T)^{-1/2}+K^{-k}\big),\\
 E_0(T-s_-)^{1/2}
 &\le e^\kappa\|P_{T^{-1/4}}^{\rm h}b(T)\|_2
       +C\big(K(\log T)^{-1/2}+K^{-k}\big).
 \end{aligned}
\end{equation}
Here \(C\) depends only on \(M,k,\alpha,\eta,\kappa\).
\end{lemma}
\begin{proof}
Duhamel's formula for the induction equation gives
\begin{equation}\label{induction-duhamel}
 \widehat b(t)=e^{-\kappa t\xi_1^2}\widehat b(0)
 +i\xi^\perp\int_0^t e^{-\kappa(t-s)\xi_1^2}
           \widehat{u_2b_1-u_1b_2}(s)\,ds ,
 \qquad \xi^\perp=(-\xi_2,\xi_1).
\end{equation}
For a solenoidal field \(v\), the identity
\(|\widehat v_2(p,q)|=|p|(p^2+q^2)^{-1/2}|\widehat v(p,q)|\) gives
\[
 \int_\R|\widehat v_2(p,q)|\,dq
 \le (\pi|p|)^{1/2}\|\widehat v(p,\cdot)\|_2
 \qquad\text{for a.e. }p .
\]
Apply Young's convolution inequality in the vertical frequency. Using \(|p|^{1/2}\le|h|^{1/2}+|h-p|^{1/2}\) and Cauchy--Schwarz in the horizontal frequency, we find for a.e. \(h\in\R\),
\begin{align*}
 \|\widehat{u_2b_1-u_1b_2}(h,\cdot)\|_2
 &\le C\int_\R\big(|p|^{1/2}+|h-p|^{1/2}\big)
 \|\widehat u(p,\cdot)\|_2\|\widehat b(h-p,\cdot)\|_2\,dp\\
 &\le C\|u\|_2\big(|h|^{1/2}\|b\|_2+
                     \|b\|_2^{1/2}\|\partial_1 b\|_2^{1/2}\big).
\end{align*}
Apply \eqref{induction-duhamel} on any subinterval \([t_0,t_0+s]\subset[0,T]\). On \(|\xi|\le K\) we have \(|\xi^\perp|\le K\), and the \(L^2\) norms of \(|h|^{1/2}\) and \(1\) on \(|h|\le s^{-1/2}\) are \(s^{-1/2}\) and \(\sqrt2\,s^{-1/4}\), respectively. Hence for \(K\ge1\),
\begin{equation}\label{induction-window}
 \begin{aligned}
 &\|J_K P_{s^{-1/2}}^{\rm h}
     (b(t_0+s)-e^{\kappa s\partial_1^2}b(t_0))\|_2\\
 &\qquad\le CKs^{-1/2}\int_{t_0}^{t_0+s}\|u(t)\|_2\,dt
 +CKs^{-1/4}\int_{t_0}^{t_0+s}\|u(t)\|_2\|\partial_1b(t)\|_2^{1/2}\,dt .
 \end{aligned}
\end{equation}

To apply \eqref{induction-window} on intervals with either endpoint fixed, we use Hardy's inequality. For nonnegative \(a,d\in L^2(0,\infty)\) and \(T>1\), there exists \(s\in[\sqrt T,T]\) such that
\begin{equation}\label{time-selection}
 s(a(s)^2+d(s)^2)
 +\left(s^{-1/2}\int_0^s a\right)^2
 +\left(s^{-1/4}\int_0^s a d^{1/2}\right)^{4/3}
 \le\frac{C}{\log T}\int_0^\infty(a^2+d^2).
\end{equation}
Indeed, integrate the left-hand side of \eqref{time-selection} against \(ds/s\) on \([\sqrt T,T]\). The inequality
\[
 \int_0^\infty\left(\frac1s\int_0^s F(v)\,dv\right)^p ds
 \le \left(\frac p{p-1}\right)^p\int_0^\infty F^p,\qquad F\ge0,\quad p>1,
\]
applied with \((F,p)=(a,2)\) and \((a d^{1/2},4/3)\), together with \(a^{4/3}d^{2/3}\le(2a^2+d^2)/3\), bounds the integral by \(C\int_0^\infty(a^2+d^2)\). Averaging with respect to \(ds/s\) yields \eqref{time-selection} since \(\int_{\sqrt T}^T ds/s=\tfrac12\log T\).

Extend the functions
\[
 a(v)=\|u(v)\|_2,\qquad d(v)=\|\partial_1b(v)\|_2,\qquad 0\le v\le T,
\]
by zero outside \([0,T]\). Apply \eqref{time-selection} to \(a,d\) and to their reflections \(a(T-\cdot),d(T-\cdot)\) to obtain \(s_+\) and \(s_-\), respectively.
For \((t_0,s)=(0,s_+),(T-s_-,s_-)\), the right-hand side of \eqref{induction-window} is bounded by
\(CK((\log T)^{-1/2}+(\log T)^{-3/4})\).
On \(|\xi_1|\le s^{-1/2}\) we have
\[
 e^{-\kappa}\le e^{-\kappa s\xi_1^2}\le1,\qquad s^{-1/2}\le T^{-1/4}.
\]
Use the upper multiplier bound on \([0,s_+]\) and the lower one on \([T-s_-,T]\).
At \((t,s)=(s_+,s_+),(T-s_-,s_-)\), \eqref{time-selection} also gives
\[
 \begin{aligned}
 \|u(t)\|_2+\|(I-P_{s^{-1/2}}^{\rm h})b(t)\|_2+\|(I-J_K)b(t)\|_2
 &\le a(t)+\sqrt s\,d(t)+M^{1/2}K^{-k}\\
 &\le C\big((\log T)^{-1/2}+K^{-k}\big).
 \end{aligned}
\]
Combining the three frequency bounds proves \eqref{intermediate-mass}.
\end{proof}

\subsection{Stability estimates in negative Sobolev spaces}
We use the case \(s=0\) for uniqueness and the case \(s=1/4\) to estimate the error in the linearization on dyadic annuli.

\begin{lemma}[Stability in \(X^{-s}\)]\label{lem:negative}
Fix \(0\le s<1/2\). Suppose on \([0,S]\) that
\[
 \partial_t D=\mathcal L_\varepsilon D+
      \mathcal Q(V,D)+\mathcal Q(D,W)+F ,
 \qquad
 \sum_{v=V,W}\big(\|v\|_{L^\infty_t X^1}
               +\|\partial_1v\|_{L^2_t X^1}\big)\le C_S .
\]
If \(D\in L^\infty(0,S;X^1)\), \(\partial_tD\in L^2(0,S;X^{-1})\) and \(F\in L^1(0,S;X^{-s})\), then
\begin{equation}\label{minus-stability}
 \|D\|_{L^\infty_t X^{-s}}+\|\partial_1D\|_{L^2_t X^{-s}}
 \le C_{S,s}\big(\|D(0)\|_{X^{-s}}+\|F\|_{L^1_t X^{-s}}\big).
\end{equation}
\end{lemma}
\begin{proof}
Set \(d=\Lambda^{-s}D\). Since \((\mathcal Q(V,d),d)=0\), it suffices to prove
\begin{equation}\label{negative-products}
 \begin{aligned}
 &|(\Lambda^{-s}\mathcal Q(V,D)-\mathcal Q(V,d),d)|
       +|(\Lambda^{-s}\mathcal Q(D,W),d)|\\
 &\quad\le C\sum_{v=V,W}(\|v\|_{X^1}+\|\partial_1v\|_{X^1})
           \|d\|_2(\|d\|_2+\|\partial_1d\|_2).
 \end{aligned}
\end{equation}
For fields \(v\) in \(V,W\) and \(a\) in \(d\) write \(\xi=p+q\), where \(p,q\) are their respective frequencies. By \(\langle q\rangle\le 2\langle p\rangle\langle\xi\rangle\) and the mean value theorem for \(|p|\le\langle q\rangle/2\),
\[
 \left|\frac{\langle q\rangle^s}{\langle\xi\rangle^s}-1\right|
 \le C\langle p\rangle^s\min\{1,|p|/\langle q\rangle\}.
\]
Using \(|p|\,|\widehat v_2(p)|=|p_1|\,|\widehat v(p)|\), we bound the two Fourier integrands before pairing with \(d\) by
\[
 \begin{aligned}
 \left|\frac{\langle q\rangle^s}{\langle\xi\rangle^s}-1\right|
   |\widehat v(p)\cdot q|\,|\widehat a(q)|
 &\le C\langle p\rangle^s (|p_1|+|q_1|)|\widehat v(p)|\,|\widehat a(q)|,\\
 \frac{\langle q\rangle^s}{\langle\xi\rangle^s}
   |\widehat a(q)\cdot p|\,|\widehat v(p)|
 &\le C|\widehat v(p)|\big(\langle p\rangle^s |p_1|\,|\widehat a(q)|
           +|p|\langle q\rangle^s|\widehat a_2(q)|\big).
 \end{aligned}
\]
Since \(\langle q\rangle|\widehat a_2(q)|\le\langle q_1\rangle|\widehat a(q)|\) and \(\int_\R\langle y\rangle^{2s-2}dy<\infty\), Cauchy--Schwarz gives
\[
 \begin{aligned}
 \|\langle p\rangle^s\widehat v\|_1
 +\|\langle p\rangle^s p_1\widehat v\|_{L^2_{p_1}L^1_{p_2}}
 +\||p|\widehat v\|_{L^1_{p_1}L^2_{p_2}}
 &\le C\|\langle p_1\rangle\langle p\rangle\widehat v\|_2,\\
 \|\widehat a\|_{L^1_{q_1}L^2_{q_2}}
 +\|\langle q\rangle^s\widehat a_2\|_{L^2_{q_1}L^1_{q_2}}
 &\le C\|\langle q_1\rangle\widehat a\|_2 .
 \end{aligned}
\]
Young's convolution inequality in the vertical and then the horizontal frequency proves \eqref{negative-products}. Testing in \(X^{-1},X^1\) duality and absorbing half the horizontal dissipation gives
\begin{equation}\label{gron}
 \begin{aligned}
 \tfrac12\tfrac{d}{dt}\|d\|_2^2+\tfrac12 D_0(d)
 &\le C_s\left(1+\sum_{v=V,W}\big(\|v\|_{X^1}^2+\|\partial_1v\|_{X^1}^2\big)\right)\|d\|_2^2\\
 &\quad+\langle\Lambda^{-s}F,d\rangle .
 \end{aligned}
\end{equation}
Here \(D_0(d)\) is the dissipation in \eqref{diss} for the two components of \(d\). When \(s=0\), the commutator in \eqref{negative-products} vanishes, so \(V\) can be omitted from the sum in \eqref{gron}. The inequality holds for \(F\in L^2(0,S;X^{-1})\) as well. For \(F\in L^1(0,S;X^{-s})\), the pairing is bounded by \(\|F\|_{X^{-s}}\|d\|_2\). Apply Gronwall's inequality to \((\|d\|_2^2+\rho^2)^{1/2}\) and let \(\rho\downarrow0\). Integration of \eqref{gron} gives \eqref{minus-stability}.
\end{proof}

\medskip\noindent\emph{Relative energy inequality.}
Let \(z=(u,b)\) solve \eqref{sys} with force \(g\) and viscosity \(\varepsilon\) on a finite interval. Compare it with a Navier--Stokes solution \(V\) with force \(\widetilde g\) and viscosity \(0\le\nu\le\varepsilon\). For \(w=u-V\) the identity
\(((b\cdot\nabla)b,w)+((b\cdot\nabla)w,b)=0\) gives
\begin{equation}\label{relative-identity}
 \begin{aligned}
 \tfrac12\tfrac d{dt}\|(w,b)\|_{X^0}^2+D_0(w,b)
 &=-((w\cdot\nabla)V,w)+((b\cdot\nabla)V,b)\\
 &\quad+(g-\widetilde g,w)
       -(\varepsilon-\nu)(\partial_2V,\partial_2w).
 \end{aligned}
\end{equation}
Apply \eqref{stretch} with \(\theta=1\) to the first two terms of \eqref{relative-identity}. Since
\[
 \begin{aligned}
 2|(g-\widetilde g,w)|&\le\alpha\|w\|_2^2+\alpha^{-1}\|g-\widetilde g\|_2^2,\\
 2(\varepsilon-\nu)|(\partial_2 V,\partial_2 w)|
 &\le\varepsilon\|\partial_2w\|_2^2+(\varepsilon-\nu)\|\partial_2V\|_2^2 ,
 \end{aligned}
\]
we add \(\alpha\|b\|_2^2\) on both sides of the resulting inequality and apply Gronwall's inequality. Whenever \(\int_s^t(\|V\|_\infty^2+\|\nabla V\|_2^2)\,dr\le C\), we obtain
\begin{equation}\label{relative-decay}
 \begin{aligned}
 \|(w,b)(t)\|_{X^0}^2
 &\le Ce^{-\alpha(t-s)}\|(w,b)(s)\|_{X^0}^2\\
 &\quad+C\int_s^t e^{-\alpha(t-r)}
   \big(\|b\|_2^2+\|g-\widetilde g\|_2^2+
              (\varepsilon-\nu)\|\partial_2V\|_2^2\big)(r)\,dr .
 \end{aligned}
\end{equation}
For \(g=\widetilde g\) the full damping term remains, so \(\alpha\) may be replaced by \(2\alpha\) in both exponentials of \eqref{relative-decay}.

\section{Proof of Theorem~\ref{positive}}\label{sec:proof-one}
\subsection{Global well-posedness}\label{sec:construction}
Apply \(J_N\) to \eqref{sys} and the Leray projection to the velocity equation, with initial data \(J_Nz_{\rm in}\). Bernstein's inequalities give local existence and uniqueness in \(J_N X^k\). The induction equation preserves solenoidality because \(\nabla\cdot(b\cdot\nabla u-u\cdot\nabla b)=0\) for solenoidal \(u,b\). For \(J_N v_N=v_N\),
\[
 (A J_N F,A v_N)=(AF,J_N A v_N)=(AF,A v_N).
\]
Consequently \eqref{weighted-bound} applies to the approximate solutions \(z_N=(u_N,b_N)\) uniformly in \(N\). In particular, \eqref{global} precludes blow-up in \(J_N X^k\).

Fix \(0<S<\infty\). By the divergence form of the nonlinearities and \(H^1(\R^2)\hookrightarrow L^4(\R^2)\), for a.e. \(t\in[0,S]\) we have
\begin{equation}\label{time-derivative}
 \|\partial_t z_N\|_{X^{-1}}\le C\big(
 \|z_N\|_{X^1}+\|z_N\|_{X^1}^2+\|f\|_{H^{-1}}\big).
\end{equation}
On every bounded time interval \(I\), the bounds in \(L^\infty(I;X^1)\) and \(L^2(I;X^{-1})\) for \(z_N\) and \(\partial_t z_N\), respectively, imply
\[
 \|z_N(t)-z_N(s)\|_{X^0}^2
 \le 2\|z_N\|_{L^\infty(I;X^1)}
       \|\partial_t z_N\|_{L^2(I;X^{-1})}|t-s|^{1/2}.
\]
By Rellich compactness and the Arzel\`a--Ascoli theorem, after diagonal extraction,
\begin{equation}\label{local-compactness}
 z_N\to z\ \text{in } C(I;L^2(B_R)\times L^2(B_R)),\qquad
 z_N\stackrel{*}{\rightharpoonup}z\ \text{in }L^\infty(I;X^k)
\end{equation}
for \(I=[0,S]\) and every \(S,R<\infty\), using \eqref{global} for the second convergence.
For \(a_N,c_N\in\{u_N,b_N\}\) with limits \(a,c\), the products converge locally in \(L^1\) and are bounded in \(L^2(I\times\R^2)\) by the \(L^4\) embedding. Thus for any smooth compactly supported test field \(\phi\),
\[
 a_N\otimes c_N\rightharpoonup a\otimes c\ \text{in }L^2(I\times\R^2),
 \qquad \nabla J_N\phi\to\nabla\phi\ \text{in }L^2(I\times\R^2).
\]
Using solenoidal tests in the velocity equation gives \eqref{sys} in distributions. By weak lower semicontinuity, \eqref{global} holds for \(z\). The Hilbert triple \(X^1\subset X^0\subset X^{-1}\) gives \(z\in C([0,S];X^0)\), with \(z(0)=z_{\rm in}\) by \eqref{local-compactness}.

For fixed data and force choose \(w\) by \eqref{tail-weight}. Weak lower semicontinuity on \(\{|\xi|\le R\}\) and monotone convergence give \eqref{weighted-bound} for \(z\), at every time since \(J_RAz\in C([0,S];X^0)\). For \(R\ge1\), Plancherel's identity gives
\begin{equation}\label{lift-continuity}
 \|v\|_{X^k}\le \langle R\rangle^k\|v\|_{X^0}
             +w(\langle R\rangle)^{-1}\|Av\|_2 .
\end{equation}
Take \(v=z(t)-z(s)\), let \(s\to t\) and then \(R\to\infty\). Since \(w(r)\to\infty\), we obtain \(z\in C([0,S];X^k)\).

If \(V,W\) solve \eqref{sys} with the same viscosity and force, their difference \(D=V-W\) satisfies the equation of Lemma~\ref{lem:negative} with \(F=0\). Taking \(s=0\) gives
\[
 \sup_{0\le t\le S}\|V(t)-W(t)\|_{X^0}\le C_S\|V(0)-W(0)\|_{X^0},
\]
which proves uniqueness.

\subsection{Mean vertical dissipation}\label{sec:mean}
On \(\mathcal C_{k,\beta}(\rho)\) take \(A=\Lambda^k L_\beta\). For the little-\(o\) estimate multiply the symbol by the weight \eqref{tail-weight} associated with the fixed weighted datum and force, as in Section~\ref{sec:weighted}. For \(s\ge0\) and \(T>0\), \eqref{weighted-bound} and velocity damping imply
\[
 \int_s^{s+T}\|Au^\varepsilon\|_2^2\,dt\le C\min\{T,1\},\qquad
 \varepsilon\int_s^{s+T}\|\partial_2 Au^\varepsilon\|_2^2\,dt\le C .
\]
For \(k\ge2\), \(\|\partial_2u^\varepsilon\|_{H^1}\le\|Au^\varepsilon\|_2\), so \(T\mathcal D_\varepsilon(T)\le C\varepsilon\min\{T,1\}\).
For \(1\le k<2\), apply \eqref{weighted-symbol} with \(N^{-2}=\varepsilon\min\{T,1\}\). By Plancherel's identity,
\[
 \varepsilon\int_s^{s+T}\|\partial_2u^\varepsilon\|_{H^1}^2\,dt
 \le \frac{C\varepsilon N^{4-2k}}{w(N)^2}
       \left(\min\{T,1\}+\frac{N^{-2}}{\varepsilon}\right)
 \le \frac{C N^{2-2k}}{w(N)^2}.
\]
Taking the supremum over \(s\ge0\) proves the upper bound in \eqref{means}. The extra factor in \eqref{tail-weight} tends to infinity with \(N\), giving the little-\(o\) estimate for fixed data and force when \(1\le k<2\). For \(\beta=0\), the constant in the upper bound is \(C_{\alpha,\eta,\kappa,k}\rho^2\).

\medskip\noindent\emph{Decay for a fixed initial state and force.}
We show, for \(k\ge1\) and fixed \(z_{\rm in},f\) as in Theorem~\ref{positive}, that
\begin{equation}\label{fixed-tail-decay}
 \lim_{T\to\infty}\sup_{0\le\nu\le1}
 \left(\sup_{t\ge T}\|z^\nu(t)\|_{X^k}^2+
       \int_T^\infty D_k(z^\nu(t))\,dt\right)=0 ,
\end{equation}
where \(D_k\) is evaluated at viscosity \(\nu\).
By \eqref{global} we may apply Lemma~\ref{lem:selection} on \([0,T]\) with \(M\) independent of \(T,\nu\). For \(s_\nu=s_+(T,\nu)\in[\sqrt T,T]\), the first inequality in \eqref{intermediate-mass} gives
\[
 \limsup_{T\to\infty}\sup_{0\le\nu\le1}\|z^\nu(s_\nu)\|_{X^0}
 \le \lim_{T\to\infty}\|P_{T^{-1/4}}^{\rm h}b_{\rm in}\|_2+CK^{-k}=CK^{-k}.
\]
Let \(K\to\infty\). Choose \(w\) by \eqref{tail-weight} for \(z_{\rm in},\Lambda_1^{-1}f\).
For every \(R\ge1\), \eqref{lift-continuity} and \eqref{weighted-bound} imply
\[
 \limsup_{T\to\infty}\sup_{0\le\nu\le1}\|z^\nu(s_\nu)\|_{X^k}
 \le C w(\langle R\rangle)^{-1}\xrightarrow[R\to\infty]{}0 .
\]
By \eqref{restart-smallness} and \eqref{global} applied from \(s_\nu\),
\[
 \sup_{t\ge T}\|z^\nu(t)\|_{X^k}^2+\int_T^\infty D_k(z^\nu(t))\,dt
 \le C\left(\|z^\nu(s_\nu)\|_{X^k}^2+
      \alpha^{-1}\int_{\sqrt T}^\infty\|\Lambda_1^{-1}f(t)\|_{H^k}^2\,dt\right).
\]
This proves \eqref{fixed-tail-decay}.

\medskip\noindent\emph{First-order asymptotics of the dissipation for \(k\ge2\).}
Fix \(S>0\). Apply Lemma~\ref{lem:negative} with \(s=0\) to \(D=z^\varepsilon-z^0\), with \(V=z^\varepsilon\), \(W=z^0\) and \(F=(\varepsilon\partial_2^2u^0,0)\). By \eqref{global},
\[
 \sup_{0\le t\le S}\|z^\varepsilon(t)-z^0(t)\|_{X^0}
 \le C_S\varepsilon\int_0^S\|u^0(t)\|_{H^2}\,dt
 \le C_S\varepsilon .
\]
Thus \eqref{lift-continuity} with the same weight gives convergence in \(C([0,S];X^k)\). Since \(D_k(z^\nu)\ge\alpha\|u^\nu\|_{H^2}^2\), letting \(\varepsilon\downarrow0\) and then \(S\to\infty\) in view of \eqref{fixed-tail-decay} yields
\[
 u^\varepsilon\longrightarrow u^0\quad\text{in }L^\infty(0,\infty;H^2)\cap L^2(0,\infty;H^2) .
\]
Consequently, by Cauchy--Schwarz on \([s,s+T]\),
\[
\begin{aligned}
 &\sup_{s\ge0}\left|\int_s^{s+T}
 \big(\|\partial_2u^\varepsilon(t)\|_{H^1}^2-\|\partial_2u^0(t)\|_{H^1}^2\big)\,dt\right|\\
 &\qquad\le C\min\big\{T\|u^\varepsilon-u^0\|_{L^\infty_tH^2},
                      \|u^\varepsilon-u^0\|_{L^2_tH^2}\big\}
 =o(\min\{T,1\}).
\end{aligned}
\]
Multiplication by \(\varepsilon\) and the inequality \(|\sup F-\sup G|\le\sup|F-G|\) prove \eqref{first-order-means}.

\subsection{Vanishing vertical viscosity on finite time intervals}\label{sec:finite}
Let \(Y=z^\varepsilon-z^0\) for the same initial data and force. Subtraction gives the additional velocity source \(\varepsilon\partial_2^2u^0\) in the equation for \(Y\), with vertical viscosity \(\varepsilon\) on the left. For any test velocity \(v\), Plancherel's identity and Young's inequality give
\[
 |\varepsilon(\partial_2u^0,\partial_2v)|
 \le \tfrac18(\alpha\|v\|_2^2+\varepsilon\|\partial_2v\|_2^2)
 +2\int_{\R^2}\frac{\varepsilon^2\xi_2^4}{\alpha+\varepsilon\xi_2^2}|\widehat u^0|^2\,d\xi .
\]
Take \(A\) with either of the logarithmic weights in Section~\ref{sec:weighted} and \(N=\varepsilon^{-1/2}\). For \(1\le k<2\), the multiplier in the last integral is bounded by the left-hand side of \eqref{weighted-symbol}. In \eqref{gron} take \(s=0\), \(D=Y\), \(F=(\varepsilon\partial_2^2u^0,0)\). With \(v=u^\varepsilon-u^0\), the damping and vertical dissipation absorb \(\tfrac18(\alpha\|v\|_2^2+\varepsilon\|\partial_2v\|_2^2)\). Since \(Y(0)=0\), Gronwall's inequality and \eqref{weighted-bound} give
\[
 \sup_{0\le t\le S}\|Y(t)\|_{X^0}^2
 \le C_S\frac{N^{-2k}}{w(N)^2}\int_0^S\|Au^0\|_2^2\,dt
 \le C_S\frac{N^{-2k}}{w(N)^2} .
\]

For \(k\ge2\) let \(P\) have symbol \(m_P(\xi)=\langle\xi\rangle^{k-2}w(\langle\xi\rangle)\). If \(\xi=p+q\), the mean value theorem for \(|p|\le |q|/2\) and the bound \(m_P(\xi)+m_P(q)\le C m_P(p)\) otherwise give
\[
 |q|\,|m_P(\xi)-m_P(q)|+|p|m_P(\xi)\le C|p|\big(m_P(p)+m_P(q)\big).
\]
With \(p\) the frequency of \(V\), convolution and Cauchy--Schwarz as in \eqref{eq:aniso-linfty} imply
\begin{equation}\label{linearized-products}
 \begin{aligned}
 \|[P,V\cdot\nabla]h\|_2+\|P(h\cdot\nabla V)\|_2
 &\le C\||p|m_P(p)\widehat V(p)\|_1\|Ph\|_2,\\
 \||p|m_P(p)\widehat V(p)\|_1
 &\le C\big(\|AV\|_2+\|\partial_1 AV\|_2\big).
 \end{aligned}
\end{equation}
Apply \(P\) to the difference equations and test with \(PY\). Incompressibility cancels the transport by \(u^\varepsilon\) and the two terms containing \(b^\varepsilon\cdot\nabla PY\). Using \eqref{linearized-products} and \(\|P\partial_2^2u^0\|_2\le\|Au^0\|_2\) yields
\begin{equation}\label{linearized-energy}
 \begin{aligned}
 \tfrac12\tfrac d{dt}\|PY\|_2^2+D_0(PY)
 &\le C\sum_{\nu\in\{0,\varepsilon\}}
 (\|Az^\nu\|_2+\|\partial_1Az^\nu\|_2)\|PY\|_2^2\\
 &\quad +\varepsilon\|Au^0\|_2\|P(u^\varepsilon-u^0)\|_2 .
 \end{aligned}
\end{equation}
The test in \eqref{linearized-energy} is legitimate since \eqref{weighted-bound} gives \(PY\in L^\infty(0,S;X^2)\) and \eqref{linearized-products} bounds the commutators and differentiated products in \(L^2(0,S;L^2)\). Absorbing the last term in \eqref{linearized-energy} by velocity damping and applying Gronwall's inequality with \eqref{weighted-bound}, we have
\[
 \sup_{0\le t\le S}\|PY(t)\|_2\le C_S\varepsilon\|Au^0\|_{L^2(0,S;L^2)} .
\]
For \(0\le\sigma\le k-2\), \(\|Y\|_{X^\sigma}\le\|PY\|_2\), giving the second upper bound in \eqref{local}. For \(k\ge2\) and \(k-2<\sigma\le k\), apply \eqref{weight-ratio} with \(a=\sigma-k+2\) to obtain
\begin{equation}\label{low-factor}
 \sup_{1\le r\le N}\frac{r^{\sigma-k+2}}{w(r)}\le C\frac{N^{\sigma-k+2}}{w(N)} .
\end{equation}
For \(0\le k-\sigma<2\), the low and high frequencies satisfy
\[
 \begin{aligned}
 \|{\bf1}_{\langle\xi\rangle\le N}\langle\xi\rangle^\sigma\widehat Y\|_2
 &\le
 \begin{cases}
 N^\sigma\|Y\|_{X^0},&1\le k<2,\\
 C N^{\sigma-k+2}w(N)^{-1}\|PY\|_2,&k\ge2,
 \end{cases}\\
 \|{\bf1}_{\langle\xi\rangle>N}\langle\xi\rangle^\sigma\widehat Y\|_2
 &\le N^{\sigma-k}w(N)^{-1}(\|Az^\varepsilon\|_2+\|Az^0\|_2).
 \end{aligned}
\]
By \eqref{gron} with the source estimated in \eqref{weighted-symbol} for \(k<2\), and by \eqref{linearized-energy} and \eqref{low-factor} for \(k\ge2\), the first norm is bounded by \(C_SN^{\sigma-k}/w(N)\) on \([0,S]\). The second satisfies the same bound by \eqref{weighted-bound}. Since \(\log(e+N)\asymp\log(e+\varepsilon^{-1})\), the logarithmic weight proves the first upper bound in \eqref{local}. For fixed data and force, the additional factor \eqref{tail-weight} gives the corresponding little-\(o\) estimate.

\subsection{Optimality of the estimates}\label{sec:sharp3}
For the lower bounds in Theorem~\ref{positive} we take \(b_{\rm in}=0\), so \(b=0\) by uniqueness. For \(0\le\nu\le1\), write \(u_f^\nu\) for the velocity with force \(f\), vertical viscosity \(\nu\) and zero initial data at \(t=0\). The damped Stokes semigroup has Fourier multiplier \(e^{-td_\nu(\xi)}\), where
\begin{equation}\label{stokes-symbol}
 d_\nu(\xi)=\alpha+\eta\xi_1^2+\nu\xi_2^2 .
\end{equation}

\medskip\noindent\emph{Comparison with the damped Stokes flow.}
On an unforced interval starting at \(s\), \eqref{weighted-differential} with \(w=1\) and \(D_0(Au,0)\ge\alpha\|Au\|_2^2\) yield
\begin{equation}\label{free-decay}
 \|u(t)\|_{H^k}^2\le C e^{-\alpha(t-s)}\|u(s)\|_{H^k}^2
\end{equation}
by Gronwall's inequality and \eqref{order-one-estimate}, uniformly for the small \(H^1\) data in \eqref{restart-smallness}.

Let \(v,V\) solve the damped Navier--Stokes and Stokes equations on an interval starting at \(s\), with the same force and viscosity. Suppose
\[
 \operatorname{supp}\widehat V(t)\subset\Gamma\subset
 \{\xi:R\le\langle\xi\rangle\le4R\},\quad
 |\Gamma|\le8,\quad R\ge1,\quad \sup_t\|V(t)\|_2\le C aR^{-k}.
\]
By Fourier inversion \(\|V\|_\infty+R^{-1}\|\nabla V\|_\infty\le C aR^{-k}\). Testing the difference equation with \(Y=v-V\) yields
\[
 \tfrac12\tfrac d{dt}\|Y\|_2^2+\alpha\|Y\|_2^2
 \le \|\nabla V\|_\infty\big(\|Y\|_2^2+\|V\|_2\|Y\|_2\big).
\]
For \(k\ge1\) and small \(a\), \(\|\nabla V\|_\infty\le\alpha/2\). Hence, with \(\Pi_\Gamma\) the Fourier projection onto \(\Gamma\),
\begin{equation}\label{packet-error}
 \sup_t\|\Pi_\Gamma Y(t)\|_{H^k}
 \le (4R)^k\sup_t\|Y(t)\|_2
 \le C\big(R^k\|Y(s)\|_2+a^2R^{1-k}\big).
\end{equation}

\medskip\noindent\emph{Initial velocities concentrated at high vertical frequencies.}
Fix a nonzero real Schwartz function \(\phi\) with Fourier support in \([-1,1]^2\). For \(N\ge3\), \(|l|\le N\) put
\begin{equation}\label{two-squares}
 F_{N,l}=N^{-k-1}\nabla^\perp\big(\phi(x)\cos(lx_1+Nx_2)\big).
\end{equation}
Let \(\Pi_{N,l}\) project onto the two squares of side two centered at \(\pm(l,N)\). Translation of \(\widehat\phi\) gives \(\Pi_{N,l}F_{N,l}=F_{N,l}\) and \(\|F_{N,l}\|_{H^s}\asymp N^{s-k}\) for \(0\le s\le k+1\). Write \(F_N=F_{N,0}\), \(\Pi_N=\Pi_{N,0}\).

With \(b=0\), use \(a F_{N,l}\) as initial velocity for the unforced equation or as a force on \([0,h]\), \(0<h\le1\), starting from rest. For \(t\ge0\) the Stokes multipliers acting on \(a F_{N,l}\) are, respectively,
\[
 e^{-td_\nu(\xi)},\qquad
 \int_0^{\min(t,h)}e^{-(t-s)d_\nu(\xi)}\,ds .
\]
Both are bounded by one. Since \(N/2\le\langle\xi\rangle\le2N\) on the squares, \eqref{packet-error} gives
\(\sup_{t\ge0}\|\Pi_{N,l}(v^\nu-V^\nu)(t)\|_{H^k}\le C a^2\)
for the nonlinear and Stokes velocities \(v^\nu,V^\nu\), uniformly in \(0\le\nu\le1\) and small \(a\).

For the unforced problem with initial velocity \(a F_{N,l}\), we thus obtain, for \(0\le\sigma\le k\),
\begin{equation}\label{unforced-gap}
 \begin{aligned}
 N^{k-\sigma}\|v^0(t)-v^\varepsilon(t)\|_{H^\sigma}
 &\ge c\|\Pi_{N,l}(v^0(t)-v^\varepsilon(t))\|_{H^k}\\
 &\ge ca e^{-t(\alpha+\eta(|l|+1)^2)}(1-e^{-4t\varepsilon N^2/9})-Ca^2 .
 \end{aligned}
\end{equation}
Take \(l=0\), \(t=\min\{S,1\}\) and \(N=\varepsilon^{-1/2}\). Replace \(a\) by \(\lambda_N=a[\log(e+N)]^{-\beta}\). Since \(\lambda_N\|L_\beta F_N\|_{H^k}\le C_{k,\beta}a\), \(((\lambda_N F_N,0),0)\in\mathcal C_{k,\beta}(\rho)\) for small \(a\). The right-hand side of \eqref{unforced-gap} is then at least \(c_S\lambda_N-C\lambda_N^2\ge c_S\lambda_N/2\), proving the lower bound in \eqref{local} for \(k-\sigma<2\).

For \eqref{means} take initial velocity \(\lambda_N F_N\) with \(N=(\varepsilon\min\{T,1\})^{-1/2}\) if \(1\le k<2\) and \(N=3\) if \(k\ge2\). For \(0\le t\le\min\{T,1\}\), \(td_\varepsilon\le\alpha+\eta+16\) on the support of \(\widehat F_N\). The Stokes multiplier and \eqref{packet-error} give
\[
 \begin{aligned}
 \|\Pi_N v^\varepsilon(t)\|_{H^k}&\ge c \lambda_N-C_k \lambda_N^2\ge c \lambda_N/2,\\
 T\mathcal D_\varepsilon(T)&\ge c\varepsilon N^{4-2k}
 \int_0^{\min\{T,1\}}\|\Pi_N v^\varepsilon(t)\|_{H^k}^2\,dt
  \ge c'\varepsilon\min\{T,1\} N^{4-2k}\lambda_N^2 .
 \end{aligned}
\]
Substitution of \(N\) gives \eqref{means}. For \(k\ge2\) the same smooth initial velocity works for every \(\varepsilon,T\).

\medskip\noindent\emph{A fixed smooth force.}
Choose a real solenoidal \(v\in C_c^\infty(\R^2)\) with \(\|v\|_2=1\) and \(\partial_2 v\ne0\). Fix \(s_0=\min\{S/2,1\}\), where \(S\) is the time in \eqref{local}. Let \(0\le\chi\le1\) be smooth, compactly supported in \((0,2s_0)\), with its unique maximum \(\chi(s_0)=1\). For \(a>0\) prescribe the force
\begin{equation}\label{fixed-smooth-force}
 f=a(\chi'v+\alpha\chi v-\eta\chi\partial_1^2v)
       +a^2\chi^2\mathbb P((v\cdot\nabla)v).
\end{equation}
Then \(u_f^0(t)=a\chi(t)v\), and \(\|f\|_{L^2_tH^r}\le C_{r,S}a\) at each fixed order \(r\). For \(W=u_f^\varepsilon-u_f^0\), apply \eqref{linearized-energy} at order three with \(w=1\). By \eqref{global} at order four, \(\sup_{\nu,t}\|u_f^\nu(t)\|_{H^4}\le C_Sa\). Hence
\[
 \tfrac12\tfrac d{dt}\|W\|_{H^1}^2+\alpha\|W\|_{H^1}^2
 \le C_Sa\|W\|_{H^1}^2+C_Sa\varepsilon\|W\|_{H^1}.
\]
For \(C_Sa\le\alpha/2\), this gives \(\sup_{t\ge0}\|W(t)\|_{H^1}\le C_Sa\varepsilon\). Consequently
\[
 \|\mathbb P((u_f^\varepsilon\cdot\nabla)W+(W\cdot\nabla)u_f^0)\|_{L^\infty_tL^2_x}
 \le Ca^2\varepsilon .
\]
Since \(e^{-rd_\varepsilon(\xi)}\le e^{-\alpha r}\) for \(r\ge0\), Duhamel's formula and Plancherel's identity give
\begin{equation}\label{first-variation}
 \begin{aligned}
 (u_f^\varepsilon(t),v)
 &=a\chi(t)-a\varepsilon\int_0^t\chi(s)
     \int_{\R^2}\xi_2^2 e^{-(t-s)d_\varepsilon(\xi)}
                    |\widehat v(\xi)|^2\,d\xi\,ds+O(a^2\varepsilon)
 \end{aligned}
\end{equation}
uniformly in \(t\ge0\). For \(t\) in the compact set \(\{\chi\ge1/2\}\), the integral is bounded below by
\[
 \min_{\chi(t)\ge1/2}\int_0^\infty\!\chi(t-r)
 \int_{\R^2}\xi_2^2e^{-r d_1(\xi)}|\widehat v(\xi)|^2\,d\xi\,dr>0 .
\]
Indeed, the integrand after integration in \(\xi\) is continuous and strictly positive at \(r=0\) since \(\partial_2v\ne0\). Elsewhere \(\chi<1/2\) and the integral in \eqref{first-variation} is nonnegative. Thus, for small \(a,\varepsilon>0\),
\begin{equation}\label{smooth-gap}
 \|u_f^0(s_0)-u_f^\varepsilon(s_0)\|_{H^\sigma}
 \ge a-\sup_{t\ge0}(u_f^\varepsilon(t),v)\ge ca\varepsilon .
\end{equation}
Since \(s_0\le S\) and \(\|L_\beta f\|_{L^2_tH^k}\le C_{k,\beta,S}a\), this proves the lower bound in \eqref{local} for \(k-\sigma\ge2\).

\medskip\noindent\emph{Sharpness of the little-\(o\) estimates for a fixed force.}
First take \(f(t)=a{\bf1}_{[0,h]}(t)F_N\), \(0<h\le1\). The Stokes velocity \(V^\nu\) from rest has maximal \(H^k\) norm at \(t=h\). On the support of \(\widehat F_N\), \(d_0\le\alpha+\eta\), \(4/9\le N^{-2}\xi_2^2\le16/9\) and
\[
 \int_0^h e^{-r d_0}(1-e^{-rN^{-2}\xi_2^2})\,dr
 \ge e^{-\alpha-\eta}\int_0^h(1-e^{-4r/9})\,dr\ge c h^2 .
\]
Since \(\int_0^h e^{-r d_{N^{-2}}}\,dr\asymp h\), the multiplier at \(\nu=0\) dominates that at \(\nu=N^{-2}\) by a factor \(1+c h\). Thus
\begin{equation}\label{stokes-maxima}
 \sup_{t\ge0}\|V^0(t)\|_{H^k}-\sup_{t\ge0}\|V^{N^{-2}}(t)\|_{H^k}
 \ge c h\|V^{N^{-2}}(h)\|_{H^k}\ge c' a h^2 .
\end{equation}

Fix any \(m(\varepsilon)>0\) with \(m(\varepsilon)\to0\) as \(\varepsilon\downarrow0\). We use pulses accumulating at zero to estimate the error on each finite interval and pulses of length one to prove \eqref{slow-means}. For \(s_j=2^{-j}\), \(t_1>2\) and \(t_{j+1}>t_j+2\), put
\begin{equation}\label{pulse-data}
 \begin{aligned}
 a_j&=a2^{-2j^2}[\log(e+N_j)]^{-\beta},\qquad \varepsilon_j=N_j^{-2},\\
  f(t)&=\sum_{j\ge1}a_j\big({\bf1}_{[s_j,2s_j)}(t)+{\bf1}_{[t_j,t_j+1)}(t)\big)
     F_{N_j}.
 \end{aligned}
\end{equation}
The intervals are disjoint. Choose \(a>0\) so small that
\[
 \|L_\beta f\|_{L^2_tH^k}^2\le C_{k,\beta}a^2\sum_{j\ge1}2^{-4j^2}
 \le\min\{1,\alpha\}\rho^2
\]
and \eqref{eq:small-halfline} holds for zero initial data. Choose \(N_j\ge3\) increasing to infinity so fast that
\begin{equation}\label{pulse-frequencies}
 m(\varepsilon_j)\le 2^{-6j^2},\qquad
 1+\sum_{i<j}a_iN_i\le a_j^2 N_j .
\end{equation}
The choice \eqref{pulse-frequencies} is possible since \(N[\log(e+N)]^{-2\beta}\to\infty\). If \(\widetilde f\) is obtained by deleting pulses, \eqref{global} and \eqref{eq:aniso-linfty} yield
\(\int_0^\infty(\|u_{\widetilde f}^\nu\|_\infty^2+\|\nabla u_{\widetilde f}^\nu\|_2^2)\,dt\le C\).
By \eqref{relative-decay} with equal viscosities and \(b=0\),
\begin{equation}\label{past-stability}
 \sup_{0\le\nu\le1,\,0\le t\le d}\|u_f^\nu(t)-u_{\widetilde f}^\nu(t)\|_2
 \le C\|f-\widetilde f\|_{L^2(0,d;L^2)}\qquad(d>0).
\end{equation}
For the Stokes velocity \(V^\nu\) of the short pulse on \([s_j,2s_j)\) alone, \eqref{packet-error} and \eqref{past-stability} with \(d=2s_j\) give
\[
 \begin{aligned}
 \sup_{0\le t\le2s_j}\|\Pi_{N_j}(u_f^\nu-V^\nu)(t)\|_{H^k}
 &\le C a_j^2+C N_j^k\sum_{i>j}\sqrt{s_i}\,a_iN_i^{-k}\\
 &\le C(a_j^2+2^{-4j}a_j)=o(s_j^2 a_j).
 \end{aligned}
\]
For each \(S>0\), \(2s_j\le S\) for all sufficiently large \(j\). At \(t=2s_j\), \eqref{stokes-maxima} with \(h=s_j\) gives an \(H^k\) gap of at least \(c s_j^2a_j\). Since \(\|\Pi_{N_j}v\|_{H^k}\le C N_j^{k-\sigma}\|v\|_{H^\sigma}\), \eqref{pulse-frequencies} gives, for \(0\le\sigma\le k\) with \(k-\sigma<2\),
\begin{equation}\label{short-pulses}
 \frac{[\log(e+\varepsilon_j^{-1})]^\beta\sup_{0\le t\le S}
        \|u_f^{\varepsilon_j}(t)-u_f^0(t)\|_{H^\sigma}}
 {m(\varepsilon_j)\varepsilon_j^{(k-\sigma)/2}}
 \ge c_{k,\sigma} a\,2^{4j^2-2j}\longrightarrow\infty .
\end{equation}

In each gap between pulses \eqref{free-decay} gives exponential decay. Since later pulses have no effect on earlier times by \eqref{past-stability}, we may choose \(t_1,t_2,\ldots\) successively so that
\begin{equation}\label{pulse-initial}
 \sup_{0\le\nu\le1}\|u_f^\nu(t_j)\|_{H^k}\le a_j^2N_j^{-k} .
\end{equation}
On \([t_j,t_{j+1}]\) let \(V_j^\nu\) be the Stokes velocity of the pulse on \([t_j,t_j+1)\) alone. By \eqref{packet-error},
\begin{equation}\label{unit-pulses}
 \sup_{[t_j,t_{j+1}]}\|\Pi_{N_j}(u_f^\nu-V_j^\nu)\|_{H^k}
 \le C\big(N_j^k\|u_f^\nu(t_j)\|_2+a_j^2\big)\le C a_j^2 .
\end{equation}
For \(1\le k<2\) and \(t_j+1/2\le t\le t_j+1\), on the support of \(\widehat F_{N_j}\) we have
\[
 \int_{t_j}^t e^{-(t-s)d_{\varepsilon_j}(\xi)}\,ds
 \ge\tfrac12 e^{-\alpha-\eta-16/9}.
\]
Estimate \eqref{unit-pulses} gives \(\|\Pi_{N_j}u_f^{\varepsilon_j}(t)\|_{H^k}\ge c a_j\) throughout this interval. For every \(T\ge1\),
\[
 T\mathcal D_{\varepsilon_j}(T)\ge
 \varepsilon_j\int_{t_j+1/2}^{t_j+1}\|\partial_2u_f^{\varepsilon_j}\|_{H^1}^2\,dt
 \ge c\varepsilon_j N_j^{4-2k}a_j^2=c\varepsilon_j^{k-1}a_j^2 .
\]
The quotient in \eqref{slow-means} at \(\varepsilon_j\) is at least \(c a^2 2^{-4j^2}/m(\varepsilon_j)\ge c a^2 2^{2j^2}\). This proves \eqref{slow-means} and completes the proof of Theorem~\ref{positive}.

\section{Proof of Theorem~\ref{attraction}}\label{sec:proof-two}
\subsection{Compact attraction in the energy space}\label{sec:necessity}
We first show that \(\mathfrak d(\mathcal B)\) bounds the distance to every compact set from below. We then prove that \eqref{strip} implies uniform decay of the magnetic field in \(L^2\). The passage from magnetic decay to \eqref{tracking} uses the bounded complete velocity constructed in Section~\ref{sec:response}.

\medskip\noindent\emph{Necessity of \eqref{strip}.}
Plancherel's identity gives, for every \(r,T>0\),
\[
 e^{-2\kappa Tr^2}\|P_r^{\rm h}b_{\rm in}\|_2^2
 \le\|e^{\kappa T\partial_1^2}b_{\rm in}\|_2^2
 \le\|P_r^{\rm h}b_{\rm in}\|_2^2+e^{-2\kappa Tr^2}\|b_{\rm in}\|_2^2 .
\]
Take the supremum over \(\mathcal B\). For the lower bound let \(r\downarrow0\) at fixed \(T\). For the upper bound let \(T\to\infty\) and then \(r\downarrow0\). The two bounds yield \eqref{strip-mass}.

Since \(\mathcal H(f)\) is invariant under time translations, take \(\tau=0\) and write \(z_g^\varepsilon(t;0,z_{\rm in})=(u(t),b(t))\). By \eqref{global}, \(\int_0^t\|u(s)\|_2\|b(s)\|_2\,ds\le C\sqrt t\). Thus, for \(0<r\le1\le K\), \eqref{induction-duhamel} implies
\begin{equation}\label{eq:test-induction}
 \|J_KP_r^{\rm h}(b(t)-b_{\rm in})\|_2
 \le C\big(tr^2+\sqrt{trK^3}\big).
\end{equation}
Indeed, \(1-e^{-\kappa t\xi_1^2}\le\kappa tr^2\) on \(|\xi_1|\le r\), and \(\int_{|\xi_1|\le r,\,|\xi|\le K}|\xi|^2\,d\xi\le4rK^3\). By \eqref{global}, \(\|(I-J_K)(b(t)-b_{\rm in})\|_2\le CK^{-k}\). For fixed \(t\), letting \(r\downarrow0\) and then \(K\to\infty\) in \eqref{eq:test-induction} gives
\[
 \lim_{r\downarrow0}\sup_{\varepsilon,g,z_{\rm in}}
 \|P_r^{\rm h}(b(t)-b_{\rm in})\|_2=0 .
\]
Since \(P_r^{\rm h}\to0\) strongly on \(L^2\) and \(\|P_r^{\rm h}\|_{L^2\to L^2}\le1\), a finite covering of any nonempty compact set \(\mathcal K\subset X^0\) gives \(\sup_{(v,h)\in\mathcal K}\|P_r^{\rm h}h\|_2\to0\). Passing to the limit in
\[
 \|P_r^{\rm h}b_{\rm in}\|_2
 \le\|P_r^{\rm h}(b_{\rm in}-b(t))\|_2
    +\|z_g^\varepsilon(t;0,z_{\rm in})-(v,h)\|_{X^0}
    +\|P_r^{\rm h}h\|_2
\]
after taking the infimum over \(\mathcal K\) and the supremum over \(\mathcal B\), we obtain, for fixed \(\varepsilon,g,t\),
\begin{equation}\label{compact-lower}
 \mathfrak d(\mathcal B)
 \le\sup_{z_{\rm in}\in\mathcal B}\inf_{y\in\mathcal K}
        \|z_g^\varepsilon(t;0,z_{\rm in})-y\|_{X^0}.
\end{equation}
Every compact subset of \(X^\sigma\) is compact in \(X^0\) if \(\sigma\ge0\). Hence \eqref{compact-lower} proves necessity in Theorem~\ref{attraction}\textup{(i)}.

\medskip\noindent\emph{Slow decay.}
For the data in \eqref{wide-fields} the potential is \(\psi_L=aL^{-1/2}G(x_1/L)H(x_2)\). Changing variables gives
\[
 \begin{aligned}
 \|\psi_L\|_p&=aL^{1/p-1/2}\|G\|_p\|H\|_p,\qquad
 \|b_{\rm in}\|_{H^k}\le C_k a,\\
 \int_{|\xi_1|\le L^{-1}}|\widehat b_{\rm in}(\xi)|^2\,d\xi
 &=\|b_{\rm in}\|_2^2\ge\|\partial_2\psi_L\|_2^2
   =a^2\|G\|_2^2\|H'\|_2^2 .
 \end{aligned}
\]
The family of potentials in \eqref{wide-fields} is bounded in \(L^p\) for each \(2\le p\le\infty\). Since \(\mathfrak d(\mathcal B)\ge a\|G\|_2\|H'\|_2>0\) for every \(a>0\), \eqref{strip} fails even for arbitrarily small data.

To prove \eqref{arbitrary}, set \(\psi_L=L^{-1/2}G(x_1/L)H(x_2)\) with \(G,H\) now nonzero real Schwartz functions whose Fourier transforms are supported in \(\{q:1\le |q|\le2\}\). The normalized fields \(Q_L=\nabla^\perp\psi_L/\|\nabla^\perp\psi_L\|_2\) have Fourier support in \(\{L^{-1}\le|\xi_1|\le2L^{-1},\ 1\le|\xi|\le\sqrt8\}\).
Let \(a_j=a2^{-j}\) with \(a>0\) small and choose \(T_j\uparrow\infty\) so that \(\sup_{T\ge T_j}\gamma(T)\le a_j^2\). For \(L_1\ge2\), \(L_{j+1}>3L_j\), put \(u_{\rm in}=0\), \(b_{\rm in}=\sum_j a_jQ_{L_j}\). Orthogonality gives
\[
 (b_{\rm in},Q_{L_j})=a_j,\qquad
 \|b_{\rm in}\|_{H^m}^2\le 9^m\sum_j a_j^2\quad(m\ge0),\qquad
 \|\psi_{\rm in}\|_2\le\|b_{\rm in}\|_2 ,
\]
where \(\widehat\psi_{\rm in}=-i\xi^\perp\cdot\widehat b_{\rm in}/|\xi|^2\).
By \eqref{eq:test-induction} with \(r=2/L_j\), \(K=3\),
\[
 \inf_{0\le T\le T_{j+1}}(b^\varepsilon(T),Q_{L_j})\ge a_j-C\big(T_{j+1}/L_j^2+\sqrt{T_{j+1}/L_j}\big) .
\]
The constant in \eqref{eq:test-induction} depends only on the uniform bounds in \eqref{global}. Choose \(L_j\) successively with \(L_1\ge2\), \(L_{j+1}>3L_j\) and \(C(T_{j+1}/L_j^2+\sqrt{T_{j+1}/L_j})\le a_j/2\). It follows that
\[
 \inf_{\substack{T_j\le T\le T_{j+1}\\0\le\varepsilon\le1}}
 \frac{\|b^\varepsilon(T)\|_2}{\gamma(T)}
 \ge\frac{1}{2a_j}\longrightarrow\infty .
\]

\medskip\noindent\emph{Uniform decay under \eqref{strip}.}
With the velocity \(u\) of \eqref{sys} held fixed, consider the linear induction equation
\begin{equation}\label{eq:linear-induction}
 \partial_t h+u\cdot\nabla h=\kappa\partial_1^2h+h\cdot\nabla u,\qquad
 \nabla\cdot h=0 .
\end{equation}
Taking \(\theta=1\) and testing \eqref{eq:linear-induction} by \(h\), we obtain from \eqref{stretch}, Young's inequality, \eqref{global} and \eqref{eq:aniso-linfty}
\begin{equation}\label{frozen}
 \|h(t)\|_2^2
 \le \|h(s)\|_2^2\exp\!\left(C_\kappa\int_s^t
        (\|u\|_\infty^2+\|\nabla u\|_2^2)\,dv\right)
 \le C\|h(s)\|_2^2,\qquad t\ge s\ge0 .
\end{equation}

We claim that for \(T>0\) and \(0<r\le1\le K\),
\begin{equation}\label{magnetic-strip-bound}
 \|b(T)\|_2^2\le C\left(
 K^{-2k}+\frac{1}{Tr^2}
 +\int_{\R^2}\min\left\{1,\frac{rK^3}{\xi_1^2}\right\}
                  |\widehat b_{\rm in}(\xi)|^2\,d\xi\right).
\end{equation}
First assume that the data and force have bounded Fourier support in space. Define the high horizontal frequency part of the free heat flow by
\[
 \widehat q(t,\xi)={\bf1}_{|\xi_1|>(rK^3)^{1/2}}e^{-\kappa t\xi_1^2}
                         \widehat b_{\rm in}(\xi).
\]
Let \(\phi\) solve
\[
 \partial_t\phi+u\cdot\nabla\phi
       =\kappa\partial_1^2\phi+u_2q_1-u_1q_2,\qquad \phi(0)=0 .
\]
By \eqref{global} at order four, \(u\in L^\infty_tW^{2,\infty}_x\). The Fourier truncations of the scalar equation satisfy
\[
 \tfrac d{dt}\|\phi_n\|_{H^2}^2
 \le C(1+\|u\|_{W^{2,\infty}})\|\phi_n\|_{H^2}^2
       +C\|u_2q_1-u_1q_2\|_{H^2}^2 .
\]
Weak compactness gives \(\phi\in L^\infty_{\rm loc}H^2\) with \(\partial_t\phi\in L^2_{\rm loc}L^2\).

Apply \eqref{scalar-contraction} with \(v=\phi\), \(F=u_2q_1-u_1q_2\) and \(p=1\). Since \(|\Phi_d'|\le1\), integration followed by \(d\downarrow0\) gives, by Fatou's lemma, \eqref{global} and Plancherel's identity,
\[
 \sup_{t\ge0}\|\phi(t)\|_1^2
 \le\left(\int_0^\infty\|u\|_2\|q\|_2\,dt\right)^2
 \le C\int_{|\xi_1|>(rK^3)^{1/2}}\frac{|\widehat b_{\rm in}(\xi)|^2}{\xi_1^2}\,d\xi .
\]
Since \(\nabla^\perp(u_2q_1-u_1q_2)=q\cdot\nabla u-u\cdot\nabla q\), the field
\(h=b-q-\nabla^\perp\phi\) solves \eqref{eq:linear-induction} with
\(\widehat h(0)={\bf1}_{|\xi_1|\le(rK^3)^{1/2}}\widehat b_{\rm in}\).
Since \((rK^3)^{1/2}\ge r\), \(P_r^{\rm h}q=0\). By \eqref{frozen} and \(\|\widehat\phi\|_\infty\le C\|\phi\|_1\),
\[
 \begin{aligned}
 \int_{|\xi_1|\le r,\,|\xi|\le K}|\widehat b(t)|^2\,d\xi
 &\le 2\|h(t)\|_2^2+C rK^3\|\phi(t)\|_1^2\\
 &\le C\int_{\R^2}\min\left\{1,\frac{rK^3}{\xi_1^2}\right\}
                  |\widehat b_{\rm in}(\xi)|^2\,d\xi .
 \end{aligned}
\]
Apply \eqref{frozen} to \(b\) on \([t,T]\) and average over \(0\le t\le T\). By \eqref{global}, the contributions from \(|\xi_1|>r\) and \(|\xi|>K\) are bounded by
\[
 \frac C{Tr^2}\int_0^T\|\partial_1 b(t)\|_2^2\,dt
       +C K^{-2k}\sup_{t\le T}\|b(t)\|_{H^k}^2
 \le C\big((Tr^2)^{-1}+K^{-2k}\big).
\]
This proves \eqref{magnetic-strip-bound} for spectrally truncated data and force. For general data let \(z_n\) solve \eqref{sys} with \(J_nz_{\rm in},J_ng\). By \eqref{gron} with source \(((J_n-I)g,0)\),
\[
 \sup_{0\le t\le T}\|z_n(t)-z(t)\|_{X^0}^2
 \le C_T\left(\|(I-J_n)z_{\rm in}\|_{X^0}^2
             +\|(I-J_n)g\|_{L^2(0,T;L^2)}^2\right)\to0 .
\]
Dominated convergence in the integral in \eqref{magnetic-strip-bound} completes the proof for \(z\).

For fixed \(K\), the integral in \eqref{magnetic-strip-bound} is bounded by
\[
 \|P_{r^{1/4}}^{\rm h}b_{\rm in}\|_2^2+K^3r^{1/2}\|b_{\rm in}\|_2^2 .
\]
Take the supremum over the parameters in \eqref{tracking} and let \(T\to\infty\), \(r\downarrow0\) and \(K\to\infty\) in this order. By \eqref{strip-mass} and \eqref{strip}, the magnetic component of \(z_g^\varepsilon\) satisfies
\begin{equation}\label{fielddecay}
 \lim_{T\to\infty}
 \sup_{\substack{0\le\varepsilon\le1,\ \tau\in\R\\
          g\in\mathcal H(f),\ z_{\rm in}\in\mathcal B}}
 \|b_g^\varepsilon(\tau+T;\tau,z_{\rm in})\|_2=0 .
\end{equation}

\subsection{Complete trajectories and the limiting distance}\label{sec:response}
For \(g\in\mathcal H(f)\) let \(V_n\) solve the damped Navier--Stokes equations with viscosity \(\varepsilon\), force \(g\) and \(V_n(-n)=0\). By \eqref{global} and \eqref{eq:aniso-linfty},
\[
 \sup_{n\ge1}\int_{-n}^\infty
       (\|V_n\|_\infty^2+\|\nabla V_n\|_2^2)\,dr\le C .
\]
Taking \((u,b)=(V_n,0)\), \(V=V_m\), \(s=-m\) in \eqref{relative-decay} yields
\[
 \|V_n(t)-V_m(t)\|_2^2\le Ce^{-2\alpha(t+m)}
       \qquad(n>m,\ t\ge-m).
\]
Take the weight \eqref{tail-weight} for \(\Lambda_1^{-1}f\). By time translation and \eqref{weighted-bound},
\[
 \sup_{n\ge1,\,t\ge-n,\,\varepsilon,g}\|AV_n(t)\|_2\le C .
\]
By \eqref{lift-continuity} applied to \((V_n-V_m,0)\), the sequence converges in \(C(I;H^k)\) on each compact interval \(I\). Its limit \(U_g^\varepsilon\) solves the velocity equation with \(b=0\) since the quadratic terms converge in \(C(I;L^1)\). Lower semicontinuity and \eqref{global} give
\begin{equation}\label{complete}
 \sup_{t\in\R}\|U_g^\varepsilon(t)\|_{H^k}^2+
 \int_\R\big(\|U_g^\varepsilon\|_{H^k}^2+
        \|\partial_1 U_g^\varepsilon\|_{H^k}^2+
        \|U_g^\varepsilon\|_\infty^2\big)\,dt\le C .
\end{equation}
Set \(V=U_g^\varepsilon\), \(\nu=\varepsilon\), \(\widetilde g=g\). If \(b=0\), letting \(s\to-\infty\) in \eqref{relative-decay} proves uniqueness among bounded complete velocity solutions. For general \(b\), split the integral in \eqref{relative-decay} at \(\tau+T/2\) and use \eqref{global} to obtain
\begin{equation}\label{tracking-L2}
 \|(u-U_g^\varepsilon,b)(\tau+T)\|_{X^0}^2
 \le Ce^{-\alpha T}+C\sup_{T/2\le r\le T}\|b(\tau+r)\|_2^2 .
\end{equation}
Under \eqref{strip}, the right-hand side vanishes uniformly by \eqref{fielddecay}. Interpolation with \eqref{global} and \eqref{complete} proves \eqref{tracking} for \(0\le\sigma<k\).

\medskip\noindent\emph{Compactness and minimality.}
Take \((u,b)=(U_f^\varepsilon,0)\) in \eqref{relative-decay}, first with \(V=0\), then with \(V=U_f^\nu\). Letting \(s\to-\infty\) and using \eqref{complete} gives
\begin{equation}\label{complete-continuity}
 \begin{aligned}
 \|U_f^\varepsilon(t)\|_2^2
 &\le C\int_{-\infty}^t e^{-\alpha(t-r)}\|f(r)\|_2^2\,dr
       \xrightarrow[|t|\to\infty]{}0,\\
 \sup_t\|U_f^\varepsilon(t)-U_f^\nu(t)\|_2^2&\le C|\varepsilon-\nu|.
 \end{aligned}
\end{equation}
The convolution in \eqref{complete-continuity} tends to zero by dominated convergence since \(f\in L^2(\R;L^2)\). By \eqref{lift-continuity} and the uniform bound on \(AV_n\), we obtain continuity of \((\varepsilon,t)\mapsto U_f^\varepsilon(t)\) on \([0,1]\times[-\infty,\infty]\) with values in \(H^k\) and \(U_f^\varepsilon(\pm\infty)=0\). In particular, the union in \eqref{reachable-limit} is compact in \(X^k\).

Uniqueness gives \(U_{f(\cdot+r)}^\varepsilon(t)=U_f^\varepsilon(t+r)\) and \(U_0^\varepsilon=0\). Thus the comparison states in \eqref{tracking} belong to \(\mathcal A_\varepsilon\). Conversely, fix \(z_{\rm in}\in\mathcal B\). For each \((U_f^\varepsilon(r),0)\) in \eqref{identified} use the reachable state \(z_f^\varepsilon(r;r-T,z_{\rm in})\), and for the origin use \(z_0^\varepsilon(T;0,z_{\rm in})\). Taking both directed distances, we obtain for \(\varnothing\ne E\subset[0,1]\) and \(0\le\sigma\le k\),
\begin{equation}\label{both-directions}
\begin{aligned}
 &d_H^{X^\sigma}\left(
  \overline{\bigcup_{\varepsilon\in E}\mathcal S_\varepsilon(T)}^{\,X^\sigma},
             \bigcup_{\varepsilon\in\overline E}\mathcal A_\varepsilon\right)\\
 &\qquad\le\sup_{\varepsilon\in E,\,\tau,g,z_{\rm in}}
 \|z_g^\varepsilon(\tau+T;\tau,z_{\rm in})-(U_g^\varepsilon(\tau+T),0)\|_{X^\sigma}.
\end{aligned}
\end{equation}
Continuity of \(U_f^\varepsilon(r)\) in \(\varepsilon\) extends the second directed distance bound to \(\overline E\). Whenever the right-hand side of \eqref{both-directions} tends to zero, every closed attracting set contains \(\bigcup_{\varepsilon\in\overline E}\mathcal A_\varepsilon\). For \(E=\{\varepsilon\}\), \eqref{tracking} proves minimality under \eqref{strip}.

\medskip\noindent\emph{Bounded complete solutions of the MHD equations.}
\begin{lemma}\label{lem:complete-magnetic}
Assume \(\alpha^{-1}\|\Lambda_1^{-1} f\|_{L^2(\R;H^1)}^2\le\delta^2\). Let \(g\in\mathcal H(f)\) and \(0\le\varepsilon\le1\). Every complete solution \(z=(u,b)\) of \eqref{sys} with force \(g\), bounded in \(X^1\) and locally in the solution class of Theorem~\ref{positive} at order one, satisfies \(b(t)=0\) for all \(t\in\R\). No smallness of \(\sup_{t\in\R}\|z(t)\|_{X^1}\) is required.
\end{lemma}
\begin{proof}
Fix \(t\in\R\). Testing by \(z\) in \(X^{-1},X^1\) duality as in \eqref{base} gives, for \(s>0\),
\[
 E_0(t)+\int_{t-s}^t D_0(v)\,dv
 \le E_0(t-s)+\alpha^{-1}\int_{t-s}^t\|g(v)\|_2^2\,dv
 \le C .
\]
Apply Lemma~\ref{lem:selection} on \([t-T,t]\) with \(k=1\). The uniform \(X^1\) bound and the preceding energy inequality permit the same \(M\) for all \(T\ge e\). The second estimate in \eqref{intermediate-mass} yields \(s_-\in[\sqrt T,T]\) such that
\[
 E_0(t-s_-)^{1/2}
 \le e^\kappa\|P_{T^{-1/4}}^{\rm h}b(t)\|_2
       +C\big(K(\log T)^{-1/2}+K^{-1}\big).
\]
Since \(b(t)\in L^2\), letting \(T\to\infty\) and then \(K\to\infty\) gives a sequence \(s_n\to\infty\) with \(E_0(t-s_n)\to0\).
In \eqref{relative-identity} take \(V=U_g^\varepsilon\), \(\nu=\varepsilon\), \(\widetilde g=g\). By \eqref{stretch} with \(\theta=1\),
\[
 \frac d{dt}\|(u-V,b)\|_{X^0}^2
 \le C(\|V\|_\infty^2+\|\nabla V\|_2^2)\|(u-V,b)\|_{X^0}^2 .
\]
Integrating from \(t-s_n\) to \(t\), we obtain from \eqref{complete} and \eqref{complete-continuity} that
\[
 \|(u-V,b)(t)\|_{X^0}^2
 \le C\big(E_0(t-s_n)+\|V(t-s_n)\|_2^2\big)\longrightarrow0 .\qedhere
\]
\end{proof}

\noindent\emph{Local decay of the magnetic field.}
By Lemma~\ref{lem:complete-magnetic} and uniqueness of the bounded complete velocity, \(z(t)=(U_g^\varepsilon(t),0)\) on \(\R\). At \(t=0\), varying \(g\in\mathcal H(f)\) gives \eqref{identified}. To prove \eqref{local-decay} without \eqref{strip}, suppose first that uniform local \(L^2\) decay of \(b\) fails. Then for some sequence of parameters in \eqref{tracking}, \(T_n\to\infty\) and \(y_n\in\R^2\), the translates \(z_n=(u_n,b_n)\) at times \(t_n=\tau_n+T_n\) satisfy
\[
 z_n(t,x)=z_{g_n}^{\varepsilon_n}(t_n+t;\tau_n,z_{{\rm in},n})(x+y_n),
 \qquad \|b_n(0)\|_{L^2(B_1(0))}\ge c>0 .
\]
Passing to a subsequence, we have \(\varepsilon_n\to\varepsilon_*\) and \(g_n(t_n+\cdot,\cdot+y_n)\) converges in \(L^2_{\rm loc}(\R\times\R^2)\) to zero or to a space-time translate of \(f\). Indeed, bounded translation parameters admit a convergent subsequence, and translates going to infinity converge locally to zero since \(f\in L^2(\R\times\R^2)\). For each \(m\ge1\), \eqref{global} and \eqref{time-derivative} give the bounds required in \eqref{local-compactness} on \([-m,m]\) for \(T_n>m\). Thus, after diagonal extraction,
\[
 z_n\to z\quad\text{in }C([-m,m];L^2(B_m)\times L^2(B_m)),\qquad
 \sup_{t\in\R}\|z(t)\|_{X^1}\le C .
\]
Passing to the limit as in Section~\ref{sec:construction} yields a complete solution at viscosity \(\varepsilon_*\). The bounds on \(\partial_1z_n\) and \(\sqrt{\varepsilon_n}\partial_2u_n\) pass to the limit by weak lower semicontinuity. The Hilbert triple in Section~\ref{sec:construction} gives \(z\in C_{\rm loc}(\R;X^0)\cap C_w(\R;X^1)\). After undoing the spatial translation of the limiting force, Lemma~\ref{lem:complete-magnetic} gives \(b(0)=0\), contradicting the lower bound on \(B_1(0)\).

Summing the two-dimensional Gagliardo--Nirenberg inequality over the unit squares in \(\R^2\) gives
\begin{equation}\label{local-L4}
 \|b\|_4^4\le C\sup_{y\in\R^2}\|b\|_{L^2(B_1(y))}^2\|b\|_{H^1}^2 .
\end{equation}
Thus \(\|b(\tau+T)\|_4\to0\) uniformly in the parameters of \eqref{tracking}. Set \(V=U_g^\varepsilon\) and \(w=u-V\). Test the velocity difference equation by \(w\). By \eqref{stretch} with \(\theta=1\) and \(|((b\cdot\nabla)b,w)|\le\|b\|_4^2\|\nabla w\|_2\),
\[
 \frac d{dt}\|w\|_2^2+\alpha\|w\|_2^2
 \le C(\|V\|_\infty^2+\|\nabla V\|_2^2)\|w\|_2^2
       +2\|b\|_4^2\|\nabla w\|_2 .
\]
Since \eqref{global} and \eqref{complete} bound \(\sup_t\|\nabla w(t)\|_2\), Gronwall's inequality gives
\[
 \|w(\tau+T)\|_2^2\le Ce^{-\alpha T}
 +C\int_0^T e^{-\alpha(T-v)}\|b(\tau+v)\|_4^2\,dv\longrightarrow0
\]
uniformly, by splitting the integral at \(T/2\). Interpolation with the uniform \(X^k\) bound, on \(\R^2\) for \(w\) and on the balls \(B_1(y)\) for \(b\), yields \eqref{local-decay}. Density of compactly supported smooth tests in \(H^{-k}\) and the uniform \(X^k\) bound give the weak convergence in Theorem~\ref{attraction}\textup{(ii)}.

\medskip\noindent\emph{Sharp upper bound in the energy space.}
Take \(\tau=0\) by time translation. For each \(T\ge e\) and \((\varepsilon,g,z_{\rm in})\), \eqref{global} and \eqref{intermediate-mass} give \(s\in[\sqrt T,T]\) such that
\[
 E_0(s)^{1/2}\le \|P_{T^{-1/4}}^{\rm h}b_{\rm in}\|_2+
                 C\big(K(\log T)^{-1/2}+K^{-k}\big),
\]
with \(C\) independent of \(T,K,\varepsilon,g,z_{\rm in}\).
Let \(g=f(\cdot+\ell)\) and \(R\ge1\). If \([s,T]\cap[-\ell-R,-\ell+R]=[p,q]\ne\varnothing\), test the induction equation by \(b\) on \([p,q]\) and use \eqref{base} on the two complementary intervals. Since \(q-p\le2R\), we obtain
\[
 \begin{aligned}
 \|b(T)\|_2^2
 &\le E_0(s)+\alpha^{-1}\int_{|v|>R}\|f(v)\|_2^2\,dv
\\
 &\quad+2\int_p^q\|\nabla u(t)\|_2\|b(t)\|_4^2\,dt
     +{\bf1}_{\{q<T\}}\|u(q)\|_2^2 .
 \end{aligned}
\]
By \eqref{global}, the integral over \([p,q]\) is at most \(CR\sup_{t\ge\sqrt T}\|b(t)\|_4^2\). For \(q<T\), \(q+\ell=R\), whence
\[
 \|u(q)\|_2\le\sup_{t\ge\sqrt T}\|u(t)-U_g^\varepsilon(t)\|_2
                   +\|U_f^\varepsilon(R)\|_2 .
\]
If \(g=0\) or the intersection is empty, \eqref{base} gives
\(\|b(T)\|_2^2\le E_0(s)+\alpha^{-1}\int_{|v|>R}\|f(v)\|_2^2\,dv\).
In either case, \eqref{intermediate-mass}, \eqref{strip-mass}, \eqref{local-decay} and \eqref{local-L4} yield
\[
 \limsup_{T\to\infty}\sup_{\varepsilon,g,z_{\rm in}}\|b(T)\|_2^2
 \le (\mathfrak d(\mathcal B)+CK^{-k})^2
 +\alpha^{-1}\int_{|v|>R}\|f(v)\|_2^2\,dv
 +\sup_\varepsilon\|U_f^\varepsilon(R)\|_2^2 .
\]
Letting \(K,R\to\infty\) and using \eqref{complete-continuity} yields
\[
 \limsup_{T\to\infty}\sup_{\varepsilon,g,z_{\rm in}}
                 \|b(T)\|_2\le\mathfrak d(\mathcal B).
\]
For each \(\varepsilon\), apply \eqref{compact-lower} with \(\mathcal K=\mathcal A_\varepsilon\) and \eqref{both-directions} with \(E=\{\varepsilon\}\). Since time translation preserves \(\mathcal H(f)\),
\[
 \mathfrak d(\mathcal B)
 \le d_H^{X^0}\big(\mathcal S_\varepsilon(T),\mathcal A_\varepsilon\big)
 \le \sup_{g,z_{\rm in}}\|b(T)\|_2
     +\sup_{g,z_{\rm in}}\|u(T)-U_g^\varepsilon(T)\|_2 .
\]
The velocity term vanishes uniformly in \(\varepsilon\) by \eqref{local-decay}, proving \eqref{exact-distance}.

\subsection{Compact attraction in the highest Sobolev norm}\label{sec:endpoint}
By translation invariance of \(\mathcal H(f)\) take \(\tau=0\) and write \(z(t)=z_g^\varepsilon(t;0,z_{\rm in})\). On \([0,S]\) the constants \(C_S\) are uniform in \(z_{\rm in}\in\mathcal B\), \(g\in\mathcal H(f)\), \(\varepsilon\in[0,1]\) and the frequency cutoffs.

\begin{lemma}[Reconstruction on dyadic annuli]\label{lem:reconstruction}
For the iterates in \eqref{data-iteration}, with \(N\) dyadic,
\begin{equation}\label{reconstruction}
 \lim_{R\to\infty}\sup_{\varepsilon,g,z_{\rm in}}
 \sum_{N\ge R}\sup_{0\le t\le S}
 \|(J_{2N}-J_N)(z(t)-Y_N^{\lfloor t/h_N\rfloor})\|_{X^k}^2=0
 \qquad(0<S<\infty).
\end{equation}
\end{lemma}

\medskip\noindent\emph{Time averages of the high-frequency energy.}
For each integer \(m\ge1\) let
\[
 B_m=\lim_{R\to\infty}\sup_{\varepsilon\in E,\,g,z_{\rm in}}
       \frac1m\int_0^m\|(I-J_R)z(t)\|_{X^k}^2\,dt .
\]
Let \(B_m^{\rm mag}\) denote the inner limit in \eqref{endpoint-test}. For dyadic \(R\), the sums in \eqref{endpoint-test} integrate the squared norms of the piecewise constant iterates on disjoint annuli. Orthogonality and the triangle inequality in \(L^2(0,m;H^k)\) give, by \eqref{reconstruction} with \(S=m\),
\[
 B_m^{\rm mag}=\lim_{R\to\infty}\sup_{\varepsilon\in E,\,g,z_{\rm in}}
 \frac1m\int_0^m\|(I-J_R)P_{m^{-1/4}}^{\rm h}b(t)\|_{H^k}^2\,dt .
\]
Both limits in \(R\) exist by monotonicity. On \(|\xi_1|>m^{-1/4}\) we have \(1\le\sqrt m\,\xi_1^2\). Hence \eqref{global} gives
\begin{equation}\label{average-defect}
 0\le B_m-B_m^{\rm mag}\le
 \frac1m\sup_{\varepsilon\in E,\,g,z_{\rm in}}\int_0^m
 \big(\|u(t)\|_{H^k}^2+\sqrt m\,\|\partial_1b(t)\|_{H^k}^2\big)\,dt
 \le C m^{-1/2}.
\end{equation}
If a compact \(K\subset X^k\) attracts \(\mathcal B\) uniformly over \(E\), then \eqref{compact-lower} gives \eqref{strip}. Given \(\varrho>0\), choose \(t_0\) such that all states at \(t\ge t_0\) lie within \(\varrho\) of \(K\). Since \(J_R\to I\) uniformly on \(K\), splitting at \(t_0\) and using \eqref{global} yields
\[
 B_m^{\rm mag}\le B_m\le Ct_0/m+2\varrho^2\qquad(m>t_0).
\]
Thus \(B_m^{\rm mag}\to0\).

For the converse we first record a tail estimate valid for every \(t\ge0\) and \(L\ge2\). By \eqref{restart-smallness}, apply \eqref{weighted-bound} from \(t\) with \(w(r)=(1+L^2)r/(L^2+r)\). After division by \(1+L^2\), the weight is at least \(1/2\) on \(|\xi|\ge L^2\) and at most \(2/L\) on \(|\xi|\le L\). Hence
\begin{equation}\label{localized-restart}
 \sup_{\rho\ge t}\|(I-J_{L^2})z(\rho)\|_{X^k}^2
 \le C L^{-2}+C\|(I-J_L)z(t)\|_{X^k}^2
       +C\|(I-J_L)\Lambda_1^{-1}f\|_{L^2(\R;H^k)}^2 .
\end{equation}
For \(U_g^\varepsilon\) we may drop the initial term and take the supremum over \(\rho\in\R\), by passage to the limit from zero data at \(-n\) in Section~\ref{sec:response}. Under uniform bounds for \(L_\beta z_{\rm in}\) in \(X^k\) and \(L_\beta\Lambda_1^{-1}f\) in \(L^2(\R;H^k)\), \eqref{localized-restart} also holds with \(z,f\) replaced by \(L_\beta z,L_\beta f\), since multiplying \(w\) by \([\log(e+r)]^\beta\) gives \(rw'/w\le1+\beta\).

Suppose \eqref{strip} and \eqref{endpoint-test} hold. Taking \(L=\sqrt R\) in \eqref{localized-restart} and averaging the starting time over \([0,m]\) gives
\begin{equation}\label{restart-tail}
 \begin{aligned}
 \sup_{t\ge m}\|(I-J_R)z(t)\|_{X^k}^2
 &\le C R^{-1}+\frac Cm\int_0^m\|(I-J_{\sqrt R})z(d)\|_{X^k}^2\,dd\\
 &\quad+C\|(I-J_{\sqrt R})\Lambda_1^{-1}f\|_{L^2(\R;H^k)}^2 .
 \end{aligned}
\end{equation}
The \(H^k\) tails of \(U_g^\varepsilon\) vanish uniformly by \eqref{localized-restart}. For fixed \(R\), the inequality \(\|J_R v\|_{X^k}\le\langle R\rangle^k\|v\|_{X^0}\) and \eqref{tracking} at order zero control the low frequencies. Letting \(t\to\infty\) and then \(R\to\infty\) in this decomposition, we obtain from \eqref{restart-tail} and \eqref{average-defect}
\[
 \limsup_{t\to\infty}\sup_{\varepsilon\in E,\,g,z_{\rm in}}
 \|z(t)-(U_g^\varepsilon(t),0)\|_{X^k}^2
  \le C B_m\le C(B_m^{\rm mag}+m^{-1/2}) .
\]
Now \(\liminf_{m\to\infty}B_m^{\rm mag}=0\) gives \eqref{tracking} in \(X^k\) over \(E\). Compactness in Section~\ref{sec:response} and \eqref{both-directions} give \eqref{reachable-limit} and minimality. The necessity argument gives a limit in \eqref{endpoint-test} for every admissible \(\omega_N\).

\begin{proof}[Proof of Lemma~\ref{lem:reconstruction}]
\emph{Linearization on an annulus.}
We use \eqref{minus-stability} at \(s=1/4\) to estimate vertical transport by the frequencies omitted from the linearization.
Consider the continuous equations corresponding to \eqref{data-iteration}, with the same initial values,
\begin{equation}\label{band-systems}
 \begin{aligned}
 \dot Z_N&=\mathcal L_\varepsilon Z_N+J_L\mathcal Q(Z_N,Z_N)+(J_M g,0),\\
 \dot Y_N&=\mathcal L_\varepsilon Y_N+
          J_K[\mathcal Q(Z_N,Y_N)+\mathcal Q(Y_N,Z_N)] .
 \end{aligned}
\end{equation}
The Fourier truncations of Section~\ref{sec:construction} give global solvability of the first equation in \eqref{band-systems}. The second is a linear equation on \(J_KX^0\) with bounded coefficients. Since \(J_K\) is orthogonal and \(Y_N=J_KY_N\), the energy estimate \eqref{minus-stability} for \(s=0\) yields \(\sup_{t\le S}\|Y_N(t)\|_2\le C_S\).

Let \(z_*\) solve \eqref{sys} with data \(J_{N/\omega_N}z_{\rm in}\) and force \(g\). Choose an integer \(q\ge k\) with \((L/M)^q\ge M^{5/4}\), possible by \eqref{test-scales}. Since \(\mathcal Q\) is in divergence form, Young's convolution inequality, \eqref{eq:aniso-linfty} and \eqref{global} at orders \(1,q+1\) give
\begin{equation}\label{coarse-residual}
 \begin{aligned}
 \|(I-J_L)\mathcal Q(Z_N,Z_N)\|_{L^1_t X^0}
 &\le C_q L^{-q}\|\widehat Z_N\|_{L^1_t L^1_\xi}\|Z_N\|_{L^\infty_t X^{q+1}}\\
 &\le C_{q,S}L^{-q} M^{q+1-k}\le C_S M^{-k-1/4}.
 \end{aligned}
\end{equation}
For \(V=z,z_*\) take \(D=V-Z_N\), \(W=Z_N\) in Lemma~\ref{lem:negative}. Then
\[
 F=((I-J_M)g,0)+(I-J_L)\mathcal Q(Z_N,Z_N).
\]
Since \(M\le N/\omega_N\), both initial differences vanish in Fourier space on \(|\xi|\le M\). In \eqref{gron} apply \eqref{force-dual} with \(A=\Lambda^{-s}\) to the force tail. Gronwall's inequality then gives, with \(d=\Lambda^{-s}D\),
\[
 \begin{aligned}
 \sup_{t\le S}\|d(t)\|_2^2+\int_0^S D_0(d)\,dt
 &\le C_S M^{-2(k+s)}
   \big(\|z_{\rm in}\|_{X^k}^2+\|\Lambda_1^{-1}f\|_{L^2(\R;H^k)}^2\big)\\
 &\quad+C_S\sup_{t\le S}\|d(t)\|_2
           \|(I-J_L)\mathcal Q(Z_N,Z_N)\|_{L^1_t X^{-s}} .
 \end{aligned}
\]
By Young's inequality, \eqref{coarse-residual} and \eqref{global},
\begin{equation}\label{small-difference}
 \begin{aligned}
 \|D\|_{L^\infty_t X^{-s}}+\|\partial_1D\|_{L^2_t X^{-s}}
       &\le C_S M^{-k-s}\qquad(s=0,1/4),\\
 \|D\|_{L^\infty_t X^1}+\|\partial_1D\|_{L^2_t X^1}&\le C_S .
 \end{aligned}
\end{equation}
For vector fields \(a,c\) from \(D\), the horizontal product satisfies
\[
 \int_0^S\|a_1\partial_1 c\|_2\,dt
 \le C\|a\|_{L^2_tL^2}^{1/2}\|\partial_1a\|_{L^2_tL^2}^{1/2}
          \|\partial_1 c\|_{L^2_tL^2}^{1/2}
          \|\partial_2\partial_1 c\|_{L^2_tL^2}^{1/2}
 \le C_S M^{-3k/2}
\]
by \eqref{aniso} and \eqref{small-difference}. For vertical transport, the identity \(\xi_2\widehat a_2=-\xi_1\widehat a_1\) and one-dimensional Sobolev embedding yield
\begin{equation}\label{vertical-product-bound}
 \begin{aligned}
 \|a_2\|_{L^2_t L^2_{x_1}L^\infty_{x_2}}
 &\le C\|a_2\|_{L^2_t H^{3/4}}
 \le C(\|a\|_{L^2_t H^{-1/4}}+\|\partial_1a\|_{L^2_t H^{-1/4}}),\\
 \int_0^S\|a_2\partial_2 c\|_2\,dt
 &\le \|a_2\|_{L^2_t L^2_{x_1}L^\infty_{x_2}}
      \|\partial_2c\|_{L^2_t L^\infty_{x_1}L^2_{x_2}}\le C_S M^{-k-1/4}.
 \end{aligned}
\end{equation}
Since \(3k/2\ge k+1/4\), the horizontal estimate and \eqref{vertical-product-bound} imply \(\|\mathcal Q(D,D)\|_{L^1_t X^0}\le C_S M^{-k-1/4}\) for both differences.

Subtracting the equations for \(z-Z_N\) and \(z_*-Z_N\) cancels \(F\). Thus \(D_*=z-z_*\) satisfies
\[
 \begin{aligned}
 \partial_t D_*&=\mathcal L_\varepsilon D_*+
       \mathcal Q(Z_N,D_*)+\mathcal Q(D_*,Z_N)\\
 &\quad+\mathcal Q(z-Z_N,z-Z_N)-\mathcal Q(z_*-Z_N,z_*-Z_N).
 \end{aligned}
\]
By \eqref{test-scales} we have \(L<K/8\) for large \(N\). Commute \(\widetilde J_{K/2}\) through the linearized terms and project onto \(J_KX^0\). The \(X^0\) norm of the commutator is bounded by
\[
 C\||p|\widehat Z_N(p)\|_1\|(I-J_{K/4})D_*\|_2
 \le C L K^{-k}.
\]
Indeed, on the support \(|p|\le L\) of \(\widehat Z_N\), the difference of the cutoff symbols is bounded by \(C|p|/K\) and vanishes unless \(K/4<|q|\le2K\), where \(q\) is the frequency of \(D_*\). Cauchy--Schwarz gives \(\||p|\widehat Z_N\|_1\le CL\|Z_N\|_{X^1}\). Since \(N\omega_N\le K/M<K/2\) for large \(N\),
\[
 \widetilde J_{K/2}D_*(0)-Y_N^0=\widetilde J_{K/2}(I-J_{N\omega_N})z_{\rm in}.
\]
Applying \eqref{minus-stability} in \(J_KX^0\) to \(\widetilde J_{K/2}D_*-Y_N\), we obtain
\begin{equation}\label{linear-tail-error}
 \sup_{t\le S}\|\widetilde J_{K/2}D_*(t)-Y_N(t)\|_2
 \le C_S\big(M^{-k-1/4}+L K^{-k}+\|(I-J_{N\omega_N})z_{\rm in}\|_2\big) .
\end{equation}
The symbol of \(\widetilde J_{K/2}\) equals one on \(N<|\xi|\le2N\). Both \(N^k M^{-k-1/4}=N^{-1/8}\) and \(N^k L K^{-k}=L N^{-k}\) are square summable in dyadic \(N\).

For the remaining two tails use the symbols
\begin{equation}\label{annular-symbol}
 A_N(\xi)=\langle\xi\rangle^k\,\frac{N\langle\xi\rangle}{N^2+\langle\xi\rangle^2}.
\end{equation}
The radial profile \(m(r)=r^{k+1}N/(N^2+r^2)\) satisfies \(0\le rm'(r)\le(k+1)m(r)\), so \eqref{weighted-bound} applies by Section~\ref{sec:weighted}. On \(N<|\xi|\le2N\), \(A_N(\xi)\asymp\langle\xi\rangle^k\). For \(1\le \lambda\le R\), geometric summation gives
\begin{equation}\label{annular-sums}
 \begin{aligned}
 \sum_{N\ge R}\big({\bf1}_{|\xi|\le 2N/\lambda} A_N(\xi)^2
       +{\bf1}_{|\xi|>\lambda N}N^{2k}\big)
 &\le C_k\lambda^{-2}\langle\xi\rangle^{2k},\\
 \sum_{N\ge R}A_N(\xi)^2
 &\le C\langle\xi\rangle^{2k}\min\{1,\langle\xi\rangle^2/R^2\}.
 \end{aligned}
\end{equation}
Indeed, the first indicator requires \(N\ge \lambda\langle\xi\rangle/\sqrt5\), the second \(N<|\xi|/\lambda\), and \(A_N/\langle\xi\rangle^k\le\min\{N/\langle\xi\rangle,\langle\xi\rangle/N\}\). Take \(R\) dyadic and \(\lambda=\inf_{N\ge R}\omega_N\le R\). By \eqref{weighted-bound} for \(z_*\), whose data are supported on \(|\xi|\le N/\omega_N\), and \eqref{annular-sums},
\[
 \begin{aligned}
 &\sum_{N\ge R}\left(\sup_{t\le S}\|(J_{2N}-J_N)z_*(t)\|_{X^k}^2
     +N^{2k}\|(I-J_{N\omega_N})z_{\rm in}\|_2^2\right)\\
 &\qquad\le C \lambda^{-2}
 +C\int_\R\!\int_{\R^2}\sum_{N\ge R} A_N(\xi)^2|\widehat{\Lambda_1^{-1}f}(t,\xi)|^2\,d\xi\,dt
 \longrightarrow0 .
 \end{aligned}
\]
Here \(\lambda\to\infty\), and dominated convergence applies by \eqref{annular-sums} and \eqref{force-norm}. Integration over \(\R\) gives uniformity in \(g\). Summing \eqref{linear-tail-error} now proves \eqref{reconstruction} with \(Y_N(t)\) in place of the iterates.

\medskip\noindent\emph{Time discretization.}
Let \(\widetilde Z,\widetilde Y\) interpolate \eqref{data-iteration} by integrating \eqref{band-systems} on each step with the fields frozen at \(Z_N^j,Y_N^j\) and \(g(t)\) unchanged. Up to time \(S\), stop at the first exit from the ball in \(X^0\times X^0\) of radius \(2+\sup_{t\le S}(\|Z_N(t)\|_2+\|Y_N(t)\|_2)\). On this ball the right-hand side is \(C_SK^2\)-Lipschitz by Bernstein's inequality on \(J_KX^0\). On the \(j\)-th step,
\[
 \|\widetilde Z(t)-Z_N^j\|_2\le C_S h_N K^2+\int_{jh_N}^t\|g(v)\|_2\,dv,\qquad
 \|\widetilde Y(t)-Y_N^j\|_2\le C_S h_N K^2 .
\]
Integration and summation bound the residuals in \(L^1_t X^0\) by \(C_S K^2 h_N(K^2+\|g\|_{L^1(0,S;L^2)})\le C_S h_NK^4\). For the first error, the term \(\mathcal Q(\widetilde Z,\widetilde Z-Z_N)\) cancels in the energy identity. For the second, keep \(Z_N\) as coefficient and bound the two terms containing \(\widetilde Z-Z_N\) by \(C_S K^2\|\widetilde Z-Z_N\|_2\). Applying \eqref{gron} and \eqref{minus-stability} at \(s=0\) successively gives
\[
 \begin{aligned}
 \sup_{t\le S}\|\widetilde Z-Z_N\|_2&\le C_S h_NK^4,\\
 \sup_{t\le S}\|\widetilde Y-Y_N\|_2
 &\le C_S(h_NK^4+K^2\sup_{t\le S}\|\widetilde Z-Z_N\|_2)\le C_S h_NK^6 .
 \end{aligned}
\]
Initially the suprema are restricted to times before exit. Since \(h_NK^6\to0\), no exit occurs before \(S\) for large \(N\). The stepwise bound for \(\widetilde Y-Y_N^j\) and \eqref{test-scales} yield
\[
 N^k\sup_{0\le t\le S}\|Y_N(t)-Y_N^{\lfloor t/h_N\rfloor}\|_2
 \le C_S N^k h_NK^6\le C_S N^{-2}.
\]
Squaring and summing over dyadic \(N\ge R\) proves \eqref{reconstruction}.
\end{proof}

\subsection{Spatial and Fourier localization}\label{sec:localization}
We prove that each of \eqref{spatial-tail} and \eqref{initial-tail} implies \eqref{endpoint-test}. We first treat spatial localization and derive \eqref{spatial-rate}--\eqref{spatial-unforced}. By time translation take \(\tau=0\). The argument uses the same localized energy estimate for the difference of two solutions, the induction equation and the unforced system.

\medskip\noindent\emph{From localized energy to decay.}
For \(F\in\mathcal F_J\) and \(R\ge1\), convolve \({\bf1}_{\operatorname{dist}(\cdot,F)>R/2}\) with a nonnegative smooth mollifier of radius \(R/4\). The resulting cutoff \(0\le\theta_R\le1\) vanishes on \(F\), equals one where \(\operatorname{dist}(x_1,F)\ge R\) and satisfies \(\|\partial_1^l\theta_R\|_\infty\le C_lR^{-l}\) for \(l\ge1\). For any real \(s\ge0\),
\begin{equation}\label{gap-coercivity}
 \|v\|_{H^s}^2\le C_s\big(\|\theta_Rv\|_{H^s}^2
                           +J^2R^2\|\partial_1v\|_{H^s}^2\big).
\end{equation}
Indeed, on each interval \(I\) of length \(JR\),
\begin{equation}\label{interval-bound}
 \sup_{x_1\in I}\|w(x_1,\cdot)\|_2^2
 \le |I|^{-1}\|w\|_{L^2(I\times\R)}^2+
                 2\int_{I\times\R}|w||\partial_1w|\,dx .
\end{equation}
By \eqref{horizontal-gaps}, \(|I\cap\{\theta_R<1\}|\le |I|/2\). Multiplying \eqref{interval-bound} by this measure and summing over a partition into intervals of length \(JR\) gives
\[
 \tfrac12\|w\|_2^2\le\|\theta_Rw\|_2^2+JR\|w\|_2\|\partial_1w\|_2 .
\]
Take \(w=(1-\partial_2^2)^{s/2}v\). This multiplier commutes with \(\theta_R\), and
\(\langle\xi\rangle^{2s}\le C_s(\langle\xi_2\rangle^{2s}+\xi_1^2\langle\xi\rangle^{2s})\)
by splitting at \(|\xi_1|=1\). Young's inequality proves \eqref{gap-coercivity}.

\begin{lemma}[Decay from localized energy estimates]\label{lem:localized}
For \(s\ge0\), \(F\in\mathcal F_J\) and the cutoffs \(\theta_R\) in \eqref{gap-coercivity}, let \(e=\|v\|_{H^s}^2\) be absolutely continuous and \(d\ge c\|\partial_1v\|_{H^s}^2\). Assume that \(d,a,Q\) are nonnegative and integrable on \([0,T]\), that \(\int_0^T a\le C\), and that for each fixed \(R\ge1\) we have, with constants independent of \(F,J,R,T\),
\begin{equation}\label{spatial-energy}
 \begin{aligned}
 e'+cd&\le Cae+Q,\\
 \|\theta_Rv(t)\|_{H^s}^2
 &\le C\left(\|\theta_Rv(0)\|_{H^s}^2+\int_0^t\!\left(Q+R^{-2}e+R^{-1}\Phi\right)ds\right),\\
 \Phi&=(1+\sqrt a)\sqrt{ed}+\sqrt a\,e .
 \end{aligned}
\end{equation}
Then for some \(c_0>0\) independent of \(F,J,T\),
\begin{equation}\label{weighted-difference}
 e(T)\le C(1+T)^{-c_0/J^2}e(0)
       +C\sup_{R\ge1}\|\theta_Rv(0)\|_{H^s}^2+C\int_0^T Q .
\end{equation}
\end{lemma}
\begin{proof}
For \(0<p\le1/4\) set
\[
 M_p=\sup_{t\le T} (1+t)^p e(t)+\int_0^T (1+t)^p d(t)\,dt,\qquad
 I_p=\int_0^T (1+t)^{p-1}e(t)\,dt .
\]
Multiplication of the first inequality in \eqref{spatial-energy} by
\((1+t)^p\exp(-C\int_0^t a)\) gives
\[
 M_p\le C\left(e(0)+pI_p+(1+T)^p\int_0^T Q\right).
\]
In \eqref{gap-coercivity} take \(R=K\sqrt{1+t}\), \(K\ge1\), fixed on \([0,t]\) when applying \eqref{spatial-energy}. For \(\nu=1,1/2\) and nonnegative \(h\), Fubini's theorem gives
\[
 \int_0^T (1+t)^{p-1-\nu}\int_0^t h(s)\,ds\,dt
 \le\frac1{\nu-p}\int_0^T (1+t)^{p-\nu} h(t)\,dt .
\]
Since \((1+t)^{-1/2}\Phi\le C((1+t)^{-1}e+ae+d)\) and \(\int_0^T(1+t)^pae\le C M_p\), integration of \eqref{gap-coercivity} against \((1+t)^{p-1}\) gives
\[
 I_p\le \frac{C(1+T)^p}{p}
   \left(\sup_{R\ge1}\|\theta_Rv(0)\|_{H^s}^2+\int_0^T Q\right)
    +CK^{-1} I_p+C J^2 K^2 M_p .
\]
Fix \(K\) so that \(C/K\le1/2\). Substituting into the bound for \(M_p\), choose \(p=c_0/J^2\) with \(c_0\) small enough to absorb the term \(CpJ^2K^2M_p\). Division by \((1+T)^p\) proves \eqref{weighted-difference}.
\end{proof}

\medskip\noindent\emph{Localized estimates for the difference and the magnetic field.}
For dyadic \(N\ge2\), let \(z=(u,b)\) and \(\bar z=(U,H)\) solve \eqref{sys} with the same \(g,\varepsilon\) and data \(z_{\rm in}\), \(\widetilde J_N z_{\rm in}\), respectively. We apply Lemma~\ref{lem:localized} at \(s=0\) to \(D=(w,h)=z-\bar z\) and to \(b\). In both cases put \(e=\|v\|_2^2\), \(a=D_k(z)+D_k(\bar z)\) and take
\[
 d=\begin{cases}
 \|w\|_2^2+\|\partial_1D\|_2^2,&v=D,\\
 \|\partial_1b\|_2^2,&v=b .
 \end{cases}
\]
In particular \(\int_0^\infty a\le C\) by \eqref{global}. By \eqref{eq:aniso-linfty},
\begin{equation}\label{spatial-coefficients}
 \|\widehat u\|_1+\|\widehat U\|_1\le C\sqrt a,\qquad
 \|\widehat z\|_1+\|\widehat{\bar z}\|_1\le C a^{1/4}.
\end{equation}
For the difference, \(\widehat{D(0)}\) vanishes on \(|\xi|\le N\). The coefficient of \(\|d\|_2^2\) in \eqref{gron} is bounded by \(C(1+a)\). Thus for \(l=0,1/4\),
\[
 \|D\|_{L^\infty(0,T;X^{-l})}+
 \|\partial_1D\|_{L^2(0,T;X^{-l})}\le Ce^{CT} N^{-l}\|D(0)\|_2 .
\]
By \eqref{vertical-product-bound} and Sobolev embedding in \(x_1\),
\[
 N^{1/4}\sum_{\varphi=w,h}\|\varphi_2\|_{L^2_tL^2_{x_1}L^\infty_{x_2}}
 +\|D\|_{L^2_tL^\infty_{x_1}L^2_{x_2}}\le Ce^{CT}\|D(0)\|_2 .
\]

For \(\theta=1,\theta_R\), test the difference equations and the induction equation by \(\theta^2D\) and \(\theta^2b\), respectively, in \(H^{-1},H^1\) duality. Estimate the terms containing \(\nabla U,\nabla u\) by \eqref{stretch}. For \(\nabla H\) use
\[
 (h\cdot\nabla H)\cdot w-(w\cdot\nabla H)\cdot h
   =(h_1 w_2-w_1 h_2)\operatorname{curl} H .
\]
The absolute value of the resulting integral is at most
\[
 Q=C\|\nabla H\|_2\|D\|_{L^\infty_{x_1}L^2_{x_2}}
            \sum_{\varphi=w,h}\|\varphi_2\|_{L^2_{x_1}L^\infty_{x_2}},
 \qquad \int_0^T Q\le C e^{CT}N^{-1/4}\|D(0)\|_2^2 .
\]
For \(v=b\) take \(Q=0\). Integration by parts gives the respective transport and pressure contributions
\[
 \int\theta\theta'\big(u_1|D|^2-2b_1w\cdot h+2(\pi-\bar\pi)w_1\big)\,dx,\qquad
 \int\theta\theta' u_1|b|^2\,dx .
\]
For \(v=D\), the double Riesz transform formula gives
\(\|\pi-\bar\pi\|_2\le C(\|z\|_\infty+\|\bar z\|_\infty)\sqrt e\).
Thus \eqref{spatial-coefficients} bounds the fluxes by \(C\|\theta'\|_\infty\Phi\), including the horizontal diffusion error \(C\|\theta'\|_\infty\sqrt{ed}\). With \(\Phi\) as in \eqref{spatial-energy}, both tests yield
\begin{equation}\label{localized-difference}
 \frac{d}{dt}\|\theta v\|_2^2+c\|\theta\partial_1v\|_2^2
 \le C a\|\theta v\|_2^2+Q+C\|\theta'\|_\infty\Phi ,
\end{equation}
with the additional term \(c\|\theta w\|_2^2\) on the left for \(v=D\). Taking \(\theta=1\), then applying Gronwall's inequality for \(\theta=\theta_R\), proves \eqref{spatial-energy}. Since \(\theta_R=0\) on \(F\), \eqref{weighted-difference} gives
\begin{equation}\label{spatial-decay}
 \|D(t)\|_2^2\le C\inf_{F\in\mathcal F_J}\int_{x_1\notin F}|D(0,x)|^2\,dx
       +C\big((1+t)^{-c_0/J^2}+e^{Ct}N^{-1/4}\big)\|D(0)\|_2^2 .
\end{equation}
For \(v=b\) and \(F\in\mathcal F_J\) it gives
\begin{equation}\label{localized-magnetic-decay}
 \|b(T)\|_2^2\le C(1+T)^{-c_0/J^2}\|b_{\rm in}\|_2^2
      +C\int_{x_1\notin F}|b_{\rm in}|^2\,dx .
\end{equation}

\medskip\noindent\emph{Summation in frequency.}
For \(M\ge1\) write
\[
 s_J(M)=\sup_{z_{\rm in}\in\mathcal B}
 \sum_{N\ge M} N^{2k}\inf_{F\in\mathcal F_J}
       \int_{x_1\notin F}|(I-\widetilde J_N)z_{\rm in}(x)|^2\,dx ,
\]
with dyadic \(N\ge2\). Fix dyadic \(A\ge4\) and \(L\ge4A\). On each annulus \(AN<|\xi|\le2AN\), \(AN\ge L/2\), use \(z=D+\bar z\) with cutoff \(\widetilde J_N\). By \eqref{annular-sums} with \(\lambda=1,A\), respectively,
\[
 \begin{aligned}
 \sum_{N\ge2}N^{2k}\|(I-\widetilde J_N)z_{\rm in}\|_2^2&\le C\|z_{\rm in}\|_{X^k}^2,\\
 \sum_{AN\ge L/2} A_{AN}(\xi)^2|\chi_0(\xi/N)|^2
     &\le C A^{-2}\langle\xi\rangle^{2k}.
 \end{aligned}
\]
For the forcing, the second bound in \eqref{annular-sums} gains \(C/L\) on \(|\xi|\le\sqrt L\). Summing \eqref{spatial-decay} for \(D\) and \eqref{weighted-bound} with symbol \(A_{AN}\) for \(\bar z\) yields
\begin{equation}\label{spatial-bound}
 \begin{aligned}
 \|(I-J_L)z(t)\|_{X^k}^2
 &\le C\big(A^{-2}+L^{-1}+\|(I-J_{\sqrt L})\Lambda_1^{-1}f\|_{L^2(\R;H^k)}^2\big)\\
 &\quad+C A^{2k}\left[s_J(L/(2A))+(1+t)^{-c_0/J^2}
                                +e^{Ct}(A/L)^{1/4}\right].
 \end{aligned}
\end{equation}
Combine \eqref{localized-restart} and \eqref{spatial-bound} and let \(L\to\infty\) at fixed \(t,A,J\). If \(\lim_{M\to\infty}s_J(M)=0\), taking \(A\asymp(1+t)^{c_0/(2J^2(k+1))}\) proves \eqref{spatial-rate}. For general \(J\), splitting the average defining \(B_m\) in Section~\ref{sec:endpoint} at \(t<m\) gives
\[
 B_m\le Ct/m+C A^{-2}+C A^{2k}\big(\lim_{M\to\infty}s_J(M)+(1+t)^{-c_0/J^2}\big).
\]
Let \(m\to\infty\), then \(t\to\infty\), \(J\to\infty\) and finally \(A\to\infty\). By \eqref{spatial-tail}, \(B_m\to0\), proving \eqref{endpoint-test} by \eqref{average-defect}.

\medskip\noindent\emph{Data supported in \(F\times\R\).}
Assume \(F\in\mathcal F_J\) and \(z_{\rm in}=0\) for \(x_1\notin F\). For \(F^+=\{x_1:\operatorname{dist}(x_1,F)\le1\}\) we have \(F^+\in\mathcal F_{2J}\) by \eqref{horizontal-gaps} at radius \(2r\). Outside \(F^+\), convolution with the Schwartz kernel of \(\widetilde J_N\) gives, for \(q>k\),
\[
 \|{\bf1}_{x_1\notin F^+}(I-\widetilde J_N)z_{\rm in}\|_2
 \le C\|z_{\rm in}\|_2\int_{|y_1|>N}|\mathcal F^{-1}\chi_0(y)|\,dy
 \le C_qN^{-q}\|z_{\rm in}\|_2 .
\]
Taking \(q=k+1\) and summing gives \(s_{2J}(M)\le CM^{-2}\), hence \eqref{spatial-tail}.

For the low frequencies, divide any interval of length \(J^m\), \(m\ge1\), into \(J\) equal subintervals. At most \(J/2\) meet \(F\), since each such subinterval lies, up to endpoints, in the \(J^{m-1}\)-neighborhood of \(F\). Iteration gives
\[
 \sup_{|I|=J^m}|F\cap I|\le 2^{-m}J^m .
\]
Given \(0<r\le J^{-1}\), choose \(m\) so that \(J^m\le r^{-1}<J^{m+1}\). Put
\(v=P_r^{\rm h}b_{\rm in}\). Summing \eqref{interval-bound} over intervals of length \(J^m\) gives
\[
 \|{\bf1}_{F\times\R}v\|_2^2
 \le 2^{-m}\big(\|v\|_2^2+2J^m\|v\|_2\|\partial_1v\|_2\big)
 \le 3\cdot2^{-m}\|v\|_2^2 .
\]
Since \(\|v\|_2^2=(b_{\rm in},{\bf1}_{F\times\R}v)\), we obtain
\begin{equation}\label{support-strip}
 \int_{|\xi_1|\le r}|\widehat b_{\rm in}(\xi)|^2\,d\xi
 \le 6r^{\log 2/\log J}\|b_{\rm in}\|_2^2 .
\end{equation}
All constants are independent of the location of \(F\), proving \eqref{strip}.

\medskip\noindent\emph{Rate of convergence to the complete trajectory.}
If \(b_{\rm in}\) is supported in \(F\times\R\), \eqref{localized-magnetic-decay} and \eqref{relative-decay} give \eqref{localized-tracking} at \(\sigma=0\) with \(\gamma_J=c_0/(2J)^2\).

If both initial fields are supported in \(F\times\R\), use \eqref{spatial-bound} with \(2J\) in place of \(J\) and \(s_{2J}(M)\le CM^{-2}\). For \(L\) sufficiently large take \(t=c_1\log L\), where \(Cc_1<1/8\) for the constant in \(e^{Ct}\) in \eqref{spatial-bound}, and \(A\asymp(1+t)^{\gamma_J/(2k+2)}\). By \eqref{localized-restart},
\[
 \sup_{\rho\ge t}\|(I-J_{L^2})z(\rho)\|_{X^k}^2
 \le C_J[\log L]^{-\gamma_J/(k+1)}
      +C\|(I-J_{\sqrt L})\Lambda_1^{-1}f\|_{L^2(\R;H^k)}^2 .
\]
By \eqref{localized-restart} for zero initial data the same bound holds for \(U_g^\varepsilon\). Set \(L=(1+T)^{\gamma_J/(8k)}\). For large \(T\), \(c_1\log L\le T\), and \eqref{localized-tracking} at \(\sigma=0\) gives
\[
 \|J_{L^2}(z(T)-(U_g^\varepsilon(T),0))\|_{X^k}^2
 \le C_J L^{4k}(1+T)^{-\gamma_J}=C_J(1+T)^{-\gamma_J/2}.
\]
This proves \eqref{localized-tracking} at \(\sigma=k\), with bounded times covered by \eqref{global} and \eqref{complete}. Interpolation gives the intermediate orders.

\medskip\noindent\emph{Algebraic decay at order \(k\) for zero force.}
First take smooth data. We verify \eqref{spatial-energy} with \(v=z\), \(s=k\), \(e=E_k\), \(d=a=D_k\) and \(Q=0\). The first inequality follows from \eqref{weighted-differential}, since
\(\|\widehat u\|_1^2+\|\widehat b\|_1^4+\|\partial_1z\|_{X^1}^2\le C D_k\).
For \(\theta=\theta_R\) and \(j=1,k\) write
\[
 e_{\theta,j}=\|\theta z\|_{H^j}^2,\qquad
 d_{\theta,j}=D_j(\theta u,\theta b),
\]
using the product norm without a divergence constraint on \(\theta z\).

Multiply \eqref{sys} by \(\theta\) before applying \(\Lambda^j\). The transport terms with coefficients \(u,b\) cancel in the sum of the two energy identities. For the commutators we have, for any \(\lambda>0\),
\begin{equation}\label{top-commutators}
 \begin{aligned}
 &\sum_{v,h,\varphi}
 \big|([\Lambda^j,v\cdot\nabla](\theta h),\Lambda^j(\theta\varphi))\big|\\
 &\quad\le \lambda d_{\theta,j}
    +C_{j,\lambda}\big(\|\widehat u\|_1^2+\|\widehat b\|_1^4
                        +D_j+\|u\|_{H^j}^4\big)e_{\theta,j}
    +C_j E_j^{1/2}d_{\theta,1}^{1/2}d_{\theta,j}^{1/2},
 \end{aligned}
\end{equation}
where the triples are \((u,u,u)\) and the permutations of \((u,b,b)\). In \eqref{symbol-difference} only \(v\) needs to be solenoidal. If both weights fall on the localized factors, use \eqref{commutator-all} with these factors localized. Otherwise the unweighted field is \(\theta h\). As in Section~\ref{sec:products}, transfer horizontal derivatives off the velocity in the mixed terms and off \(\theta h\) in the pure velocity term. If \(h=u\), use \(\|\widehat{\theta u}\|_1\le C d_{\theta,1}^{1/2}\). If \(\partial_1\) falls on the unweighted \(\theta b\), use \eqref{aniso} with \(\partial_2\) on the inverse transform of \(|\widehat{\partial_1(\theta b)}|\) and \(\partial_1\) on the weighted velocity. Both estimates give
\[
 C d_{\theta,1}^{1/2}
 \big(D_j^{1/2}e_{\theta,j}^{1/2}+E_j^{1/2}d_{\theta,j}^{1/2}\big).
\]
For undifferentiated, unweighted \(\theta b\), \eqref{eq:aniso-linfty} and velocity damping imply
\(\|\widehat{\theta b}\|_1+\|\theta u\|_{H^j}\le C e_{\theta,j}^{1/4}d_{\theta,j}^{1/4}\), whence
\[
 \begin{aligned}
 C\|\widehat{\theta b}\|_1\|\partial_1 b\|_{H^j}\|\theta u\|_{H^j}
    &\le C D_j^{1/2}e_{\theta,j}^{1/2}d_{\theta,j}^{1/2},\\
 C\|\widehat{\theta b}\|_1\|u\|_{H^j}\|\partial_1(\theta b)\|_{H^j}
    &\le C\|u\|_{H^j} e_{\theta,j}^{1/4}d_{\theta,j}^{3/4}.
 \end{aligned}
\]
Young's inequality and \(d_{\theta,1}\le d_{\theta,j}\) give \eqref{top-commutators}.

For the pressure, \(\nabla\cdot(\theta u)=\theta'u_1\) gives
\[
 (\theta\nabla\pi,\theta u)_{H^j}
 =-(\theta\pi,\theta'u_1)_{H^j}-(\theta'\pi,\theta u_1)_{H^j}.
\]
The double Riesz transform formula and Fourier convolution yield
\[
 \|\pi\|_{H^j}\le C_j\|\widehat z\|_1 E_j^{1/2},\qquad
 \|u_i b_l\|_{H^j}\le C_j\big(\|\widehat u\|_1\|b\|_{H^j}
                          +\|\widehat b\|_1\|u\|_{H^j}\big).
\]
Multiplication by \(\partial_1^l\theta\) on \(H^j\) has norm at most \(C_{j,l}R^{-l}\) by the integer product rule and interpolation. Thus the pressure and the terms with \(\theta'v_1h\) are bounded by
\(C R^{-1}(\|\widehat z\|_1\sqrt{ed}+\|\widehat u\|_1 e)\).
The diffusion errors \(-2\theta'\partial_1z-\theta''z\), with coefficients \(\eta,\kappa\), contribute at most \(C(R^{-1}\sqrt{ed}+R^{-2}e)\). The vertical diffusion commutes with \(\theta\).

Take \(\lambda=1/4\). For \(j=1\) the last term in \eqref{top-commutators} is at most \(d_{\theta,1}/4\) after decreasing \(\delta\), if necessary, by a factor depending only on \(\alpha,\eta,\kappa\). For \(j=k>1\) it is at most \(d_{\theta,k}/4+C_k(\sup E_k)d_{\theta,1}\). Adding a sufficiently large multiple of the order-one estimate to the order-\(k\) estimate, we obtain for some fixed \(B>0\),
\[
 \frac{d}{dt}(e_{\theta,k}+B e_{\theta,1})
 \le C D_k(e_{\theta,k}+B e_{\theta,1})
      +C(R^{-1}\Phi+R^{-2}e) .
\]
Here \(\|u\|_{H^k}^4\le C D_k\) by \eqref{global}. Gronwall's inequality gives the second bound in \eqref{spatial-energy}.

For general data apply \eqref{weighted-difference} to the smooth solutions from \(J_nz_{\rm in}\). Each comparison pair \(y\) in \eqref{spatial-unforced} satisfies \(\theta_R y=0\), so
\[
 \sup_{R\ge1}\|\theta_R J_n z_{\rm in}\|_{H^k}
 \le C\big(\|(I-J_n)z_{\rm in}\|_{X^k}
          +\|z_{\rm in}-y\|_{H^k\times H^k}\big).
\]
By \eqref{gron} the solutions converge in \(C([0,T];X^0)\). Weak lower semicontinuity in \(X^k\) at \(T\) gives \eqref{spatial-unforced}.

\medskip\noindent\emph{Fourier localization at positive times.}
We treat \eqref{initial-tail} and its logarithmically weighted version together. For the force estimate in Theorem~\ref{attraction}\textup{(vii)} we allow a lower bound \(0\le\varepsilon_*\le1\) on the viscosity. With \(d_*=d_{\varepsilon_*}\) as in \eqref{stokes-symbol}, put
\[
 \Lambda_*=(d_*(D)/\alpha)^{1/2}.
\]
Thus \(\Lambda_*=\Lambda_1\) when \(\varepsilon_*=0\). For \(\varepsilon\ge\varepsilon_*\), the force pairing on each Fourier truncation satisfies
\[
 |(Ag,Au)|\le\|A\Lambda_*^{-1}g\|_2\|\Lambda_* Au\|_2
 \le\alpha^{-1}\|A\Lambda_*^{-1}g\|_2^2+\tfrac14 D_0(Au,Ab).
\]
Moreover \(\|g\|_2\le C\|\Lambda_*^{-1}g\|_{H^1}\). Hence the construction in Section~\ref{sec:construction} and estimates \eqref{global}, \eqref{weighted-bound} and \eqref{localized-restart} hold with \(\Lambda_*\) in place of \(\Lambda_1\) under the corresponding smallness condition \eqref{datasmall}.

Let \(\beta\ge0\), assume this smallness condition and suppose that \(L_\beta\mathcal B\) is bounded in \(X^k\) and satisfies \eqref{initial-tail}, with \(L_\beta\Lambda_*^{-1}f\in L^2(\R;H^k)\). For each \(h>0\) we claim that
\begin{equation}\label{delayed-tail}
 \lim_{R\to\infty}
 \sup_{\substack{T\ge h,\ \varepsilon_*\le\varepsilon\le1,\ \tau\in\R\\
                  g\in\mathcal H(f),\ z_{\rm in}\in\mathcal B}}
 \|(I-J_R)L_\beta z_g^\varepsilon(\tau+T;\tau,z_{\rm in})\|_{X^k}=0 .
\end{equation}
By translation take \(\tau=0\) and write \(z=(u,b)\). Set \(A=\Lambda^k L_\beta\).

\medskip\noindent\emph{Frequency-localized energy estimates.}
For dyadic \(N\ge1\), let \(P_N,Q_N\) have symbols \(m_N(\xi)\) and \(m_N(\xi)\chi_N(\xi_1)\), respectively, where
\[
 m_N(\xi)=\langle\xi\rangle^k[\log(e+\langle\xi\rangle)]^\beta
                  \varphi(\langle\xi\rangle/N),\qquad
 \chi_N(s)=\chi\big(s/(B H_k(N))\big),\quad B\ge1 .
\]
The cutoffs take values in \([0,1]\), with \(\varphi\in C_c^\infty((1/2,4))\) equal to one on \([1,2]\) and \(\chi\in C_c^\infty((-2,2))\) even and equal to one on \([-1,1]\). By absolute continuity,
\[
 \omega_f(d)=\sup_{\tau\in\R}
       \|L_\beta\Lambda_*^{-1}f\|_{L^2(\tau,\tau+d;H^k)}
           \longrightarrow0\qquad(d\downarrow0).
\]
There are nonnegative \(G_N\) such that, for \(0<d\le1\) and uniformly in \(B\),
\begin{equation}\label{dyadic-energy}
 \begin{aligned}
 \tfrac d{dt}\|P_N z\|_2^2&\le G_N,\\
 \tfrac d{dt}\|Q_N z\|_2^2&\le G_N+C N\|P_N z\|_2^2
 \int_{\R^2}\min\{1,|p_1|/H_k(N)\}|\widehat z(p)|\,dp,\\
 \sum_N\int_0^d G_N(t)\,dt&\le C(d^{1/4}+\omega_f(d)) .
 \end{aligned}
\end{equation}
Indeed, \(P_Nz,Q_Nz\) are locally absolutely continuous in \(X^0\) since \(\partial_t z\in L^2_{\rm loc}([0,\infty);X^{-1})\). After the cancellations in \eqref{base}, the commutator for \(Q_N\) splits, for \(\xi=p+q\), according to
\[
 \chi_N(\xi_1)\big(m_N(\xi)-m_N(q)\big)
       +m_N(q)\big(\chi_N(\xi_1)-\chi_N(q_1)\big).
\]
On the support of \(m_N(q)\), \(|q|\le4N\). Thus
\(\left|\chi_N(\xi_1)-\chi_N(q_1)\right|\le C\min\{1,|p_1|/H_k(N)\}\)
and Young's convolution inequality give the second term in the estimate for \(Q_Nz\).

Let \(G_N\) be twice the sum of the integrals of the absolute values of the Fourier integrands for the force and the commutators with \(m_N\), omitting the factors \(\chi_N\). Since \(|\nabla m_N(\xi)|\le C m_A(\xi)/\langle\xi\rangle\), the bounds in \eqref{symbol-difference} hold with \(m_N\) on the left and \(m_A\) on the right. The output annuli have bounded overlap. Summing before applying the convolution estimates in the proof of \eqref{commutator-all}, we get
\[
 \sum_N G_N\le C\|A\Lambda_*^{-1}g\|_2\|\Lambda_* Au\|_2+
          C(1+\|\widehat z\|_1)\|\partial_1Az\|_2 .
\]
Here \(\|Az\|_2\le C\) by \eqref{weighted-bound}, and the term in \eqref{aniso} with \(v=u,b\) satisfies
\[
 (\|\partial_1v\|_2\|\partial_2\partial_1v\|_2
    \|Au\|_2\|\partial_1Au\|_2)^{1/2}\le C\|\partial_1Az\|_2 .
\]
Since \(\int_0^d\|\widehat z\|_1^2\,dt\le C\sqrt d\) by \eqref{eq:aniso-linfty} and \eqref{global}, Cauchy--Schwarz and \eqref{weighted-bound} prove \eqref{dyadic-energy}. In particular,
\begin{equation}\label{sum-sup}
 \sum_N\sup_{0\le t\le1}\|P_N z(t)\|_2^2
 \le \sum_N\|P_N z_{\rm in}\|_2^2+\sum_N\int_0^1G_N\le C .
\end{equation}

\medskip\noindent\emph{Time scale of the horizontal diffusion.}
For \(H\ge1\), Cauchy--Schwarz on \(|p|\le H\) and \(|p|>H\), respectively, gives
\[
 \begin{aligned}
 \int\min\{1,|p_1|/H\}|\widehat z(p)|\,dp
 &\le \frac{\|z\|_{X^k}}{H}
       \left(\int_{|p|\le H}\frac{|p|^2}{\langle p\rangle^{2k}}\,dp\right)^{1/2}\\
 &\quad+\|\partial_1 z\|_{X^k}
 \left(\int_{|p|>H}\frac{\min\{H^{-2},|p_1|^{-2}\}}{\langle p\rangle^{2k}}\,dp\right)^{1/2}.
 \end{aligned}
\]
In polar coordinates the first integral is bounded by \(C_k H^{4-2k}\) for \(k<2\), by \(C\log(e+H)\) for \(k=2\), and by \(C_k\) for \(k>2\). In the second use \(p=Hy\) and
\[
 \int_{|y|>1}\min\{1,|y_1|^{-2}\}|y|^{-2k}\,dy
 \le C\int_{|y|>1}\frac{dy}{(1+y_1^2)(1+y_2^2)}<\infty .
\]
Thus the second square root is bounded by \(C H^{-k}\). Taking \(H=H_k(N)\) from \eqref{horizontal-scale} and \(s_N=(B H_k(N)^2)^{-1}\), Cauchy--Schwarz in time and \eqref{global} yield
\begin{equation}\label{horizontal-time-integral}
 \begin{aligned}
 &N\int_0^{s_N}\int\min\{1,|p_1|/H\}|\widehat z(t,p)|\,dp\,dt\\
 &\quad\le \frac{CN}{B H^3}
       \left(\int_{|p|\le H}\frac{|p|^2}{\langle p\rangle^{2k}}\,dp\right)^{1/2}
       +\frac{CN}{\sqrt B H^{k+1}}\le C_k B^{-1/2} .
 \end{aligned}
\end{equation}
At \(k=2\), the factor \([\log(e+N)]^{1/6}\) in \(H_2(N)\) ensures \(NH_2(N)^{-3}\sqrt{\log(e+H_2(N))}\le C\).

Fix \(0<d\le1\). Take \(R\) so large that \(s_N\le d\) for \(N\ge R\). By the first line of \eqref{dyadic-energy}, averaging the starting time over \([0,s_N]\) gives
\[
 \|P_N z(d)\|_2^2\le \sup_{0\le t\le s_N}\|Q_N z(t)\|_2^2
 +B^{-1}\int_0^{s_N}\|\partial_1 P_N z\|_2^2\,dt+\int_0^d G_N(t)\,dt .
\]
Indeed \(Q_N=P_N\) on \(|\xi_1|\le BH_k(N)\), and \(s_N^{-1}|\xi_1|^{-2}\le B^{-1}\) on the complement. Integrate the second inequality of \eqref{dyadic-energy} over \([0,t]\), \(t\le s_N\), and sum over \(N\ge R\). By \eqref{weighted-bound}, \eqref{sum-sup} and \eqref{horizontal-time-integral},
\[
 \sum_{N\ge R}\|P_N z(d)\|_2^2
 \le \sum_{N\ge R}\|Q_N z_{\rm in}\|_2^2+C_k\big(d^{1/4}+\omega_f(d)+B^{-1/2}\big).
\]
On the support of \(Q_N\), \(\langle\xi\rangle>N/2\) and \(|\xi_1|\le C_k B H_k(\langle\xi\rangle)\). Bounded overlap and \eqref{initial-tail} for \(L_\beta\mathcal B\) show that the initial sum tends uniformly to zero for fixed \(B\). Taking \(R\to\infty\) and then \(B\to\infty\) yields
\[
 \limsup_{R\to\infty}\sup_{\varepsilon,g,z_{\rm in}}
       \|(I-J_{2R})L_\beta z(d)\|_{X^k}^2
 \le C(d^{1/4}+\omega_f(d)).
\]
Apply \eqref{localized-restart} at \(0<d<\min\{h,1\}\) to \(L_\beta z\) with force norm \(\|L_\beta\Lambda_*^{-1}f\|_{L^2_tH^k}\). Its force tail vanishes as \(R\to\infty\), so the same upper bound holds for the squared norm in \eqref{delayed-tail}. Letting \(d\downarrow0\) proves the claim.

When \(\beta=\varepsilon_*=0\), splitting the average defining \(B_m\) in Section~\ref{sec:endpoint} at \(0<h<m\) gives \(B_m\le Ch/m\) by \eqref{global} and \eqref{delayed-tail}. Hence \(B_m=0\), which implies \eqref{endpoint-test} by \eqref{average-defect}.
In both localization cases the criterion in Section~\ref{sec:endpoint} now gives \eqref{tracking} at order \(k\) under \eqref{strip}.

\subsection{Dependence on the relative phase}\label{sec:phase}
For the examples in Theorem~\ref{attraction}\textup{(v)}, set \(f=0\). Vertical transport of a magnetic oscillation of frequency \(N\) by a velocity of order \(N^{-1}\) produces a term of order one in the amplitude equation. We compute the limiting horizontal mean of the amplitude and relate it to compact attraction in \(X^k\).

\medskip\noindent\emph{Evolution of the horizontal amplitude.}
Use normalized measure on \(\mathbb T=\R/(2\pi\mathbb Z)\), and write \(\widehat A(q)=\langle A(y)e^{-iqy}\rangle_{\mathbb T}\). Let \(V_0\) be real, smooth, periodic and of mean zero, and \(A_0\) a smooth complex periodic function. Set
\begin{equation}\label{amplitude}
 V(t)=e^{t(\eta\partial_y^2-\alpha)}V_0,\qquad
 \partial_t A=\kappa\partial_y^2 A-i V(t,y)A,\qquad A(0)=A_0 .
\end{equation}
Picard iteration in \(C([0,S];H^j(\mathbb T))\) for the Duhamel formula gives a unique smooth solution of \eqref{amplitude} for every finite \(S\) and every integer \(j\ge0\). Multiplication by \(\overline A\), integration and passage to real parts give
\[
 \tfrac12\tfrac d{dt}\|A\|_{L^2(\mathbb T)}^2
       +\kappa\|\partial_y A\|_{L^2(\mathbb T)}^2=0 .
\]
Since \(\|V(t)\|_\infty\le e^{-\alpha t}\|V_0\|_\infty\), the spectral gap for the nonzero modes in the Duhamel formula gives
\[
 \|A(t)-\langle A(t)\rangle_{\mathbb T}\|_2
 \le\|A_0\|_2
 \left(e^{-\kappa t}+\|V_0\|_\infty\int_0^t e^{-\kappa(t-s)-\alpha s}\,ds\right)
 \longrightarrow0 .
\]
Integrating \(\partial_t\langle A\rangle_{\mathbb T}=-i\langle VA\rangle_{\mathbb T}\) yields
\begin{equation}\label{limit-amplitude}
 A(t)\longrightarrow c_{V_0}(A_0):=\widehat A_0(0)
       -i\int_0^\infty\langle V(s)A(s)\rangle_{\mathbb T}\,ds
 \quad\text{in }L^2(\mathbb T).
\end{equation}

To express \(c_{V_0}(A_0)\) in terms of the initial profiles, let \(p_1,\ldots,p_r\) be nonzero integers and put \(q_r=0\), \(q_{j-1}=-\sum_{s=j}^r p_s\). Then
\begin{equation}\label{mean-series}
 c_{V_0}(A_0)=\widehat A_0(0)+
 \sum_{r=1}^\infty\ \sum_{p_1,\ldots,p_r\ne0}
 \widehat A_0(q_0)\prod_{j=1}^r
 \frac{-i\widehat V_0(p_j)}
      {\kappa q_{j-1}^2+\sum_{s=j}^r(\alpha+\eta p_s^2)} .
\end{equation}
Indeed, in the iterated Duhamel formula the \(j\)-th factor \(V\) changes \(q_{j-1}\) into \(q_j=q_{j-1}+p_j\). For \(0=t_0<t_1<\cdots<t_r\), the substitution \(s_j=t_j-t_{j-1}\) gives
\[
 \begin{aligned}
 &\sum_{j=1}^r\big[\kappa q_{j-1}^2(t_j-t_{j-1})+(\alpha+\eta p_j^2)t_j\big]\\
 &\qquad=\sum_{j=1}^r s_j\left[\kappa q_{j-1}^2+\sum_{l=j}^r(\alpha+\eta p_l^2)\right].
 \end{aligned}
\]
Thus integration of the exponential of the negative sum over \(s_j>0\) gives the denominators in \eqref{mean-series}. Each denominator is at least \((r-j+1)\alpha\), so the absolute sum at order \(r\), even with a finite time cutoff, is bounded by
\(\|A_0\|_{L^2(\mathbb T)}(\|\widehat V_0\|_{\ell^1}/\alpha)^r/r!\).
This justifies termwise integration and passage to \(t=\infty\).

\medskip\noindent\emph{Localization on the plane.}
Let \(\Psi(t,\cdot)\) be the mean-zero periodic primitive of \(V(t,\cdot)\). Choose real \(\chi,\phi\in C_c^\infty(\R^2)\), with \(\|\chi\|_2=\sqrt2\) and \(\phi=1\) on a neighborhood of \(\operatorname{supp}\chi\). For integers \(n\to\infty\) put \(N=n^4\), and for a fixed small \(\rho_0>0\) set
\begin{equation}\label{phase-data}
 \begin{aligned}
 u_n&=\frac1N\nabla^\perp\big(\phi(x/n)\Psi(0,x_1)\big),\\
 B_n(t)&=\frac{\rho_0}{nN^{k+1}}\nabla^\perp
    \operatorname{Re}\big(i e^{iNx_2}\chi(x/n)A(t,x_1)\big),\qquad b_n=B_n(0).
 \end{aligned}
\end{equation}
For every fixed \(q\ge0\), differentiation and interpolation imply
\[
 \|u_n\|_{H^q}\le C_q n/N,\qquad
 \sup_{0\le t\le S}\|B_n(t)\|_{H^q}\le C_{q,S}\rho_0 N^{q-k},\qquad
 \sup_{t\le S}\|B_n(t)\|_\infty\le C_S\rho_0 n^{-1}N^{-k}.
\]
Choose \(\rho_0\) small and \(n\) sufficiently large for \eqref{datasmall}. For fixed \(t\) and \(0<r<1/2\),
\begin{equation}\label{amplitude-norm}
 \begin{aligned}
 \lim_{n\to\infty}\|B_n(t)\|_{H^k}&=\rho_0\|A(t)\|_{L^2(\mathbb T)},\\
 \lim_{n\to\infty}\|P_r^{\rm h}B_n(t)\|_{H^k}&=\rho_0|\widehat A(t,0)| .
 \end{aligned}
\end{equation}
Indeed \(n^{-1}\chi(x/n)A(t,x_1)\) is bounded in \(H^{k+1}\). Expanding the rotated gradient and using
\(\left|N^{-k}\langle\xi\pm N e_2\rangle^k-1\right|\le C_k N^{-1}\langle\xi\rangle^k\)
gives
\[
 \left\|\Lambda^k B_n(t)-\frac{\rho_0}{n}\chi(x/n)
        \operatorname{Re}\big(e^{iNx_2}A(t,x_1)\big)e_1\right\|_2
 \le C_S N^{-1}.
\]
For each Fourier mode \(\ell\) of \(A\), the leading term has two profiles \(n\widehat\chi(n\,\cdot)\) centered at \(\pm(\ell,N)\) with coefficients of modulus \(\rho_0|\widehat A(t,\ell)|/2\). Each profile has squared norm \(2\) and vanishing mass outside any fixed neighborhood of its center. Distinct centers therefore give asymptotically orthogonal terms. The strip retains only \(\ell=0\). Absolute summability of the coefficients and Parseval's identity prove both limits in \eqref{amplitude-norm}.

Let \(V_n\) solve the unforced damped Navier--Stokes equations with initial velocity \(u_n\) and viscosity \(\varepsilon\). By \eqref{global}, \(\sup_t\|V_n(t)\|_{H^3}\le Cn/N\). Since \(\Psi_t=\eta\partial_y^2\Psi-\alpha\Psi\), the residual
\[
 (\partial_t-\eta\partial_1^2-\varepsilon\partial_2^2+\alpha)
        N^{-1}\nabla^\perp(\phi(x/n)\Psi(t,x_1))
\]
contains a derivative of \(\phi(x/n)\) in every term, hence is \(O_S((nN)^{-1})\) in \(L^\infty\). The nonlinear term satisfies
\(\|\mathbb P(V_n\cdot\nabla V_n)\|_\infty\le C\|V_n\cdot\nabla V_n\|_{H^2}\le C n^2/N^2\).
By Duhamel's formula, \(L^\infty\) contractivity of the heat semigroup and \(\phi=1\) near \(\operatorname{supp}\chi\),
\begin{equation}\label{phase-velocity}
 \sup_{\substack{t\le S\\x\in n\operatorname{supp}\chi}}
 |V_n(t,x)- N^{-1}V(t,x_1)e_2|
 \le C_S\big((nN)^{-1}+n^2/N^2\big)=o(N^{-1}) .
\end{equation}
The constants are independent of \(0\le\varepsilon\le1\).

Set \(v=N^{-1}V(t,x_1)e_2\). By \eqref{amplitude}, \((\partial_t+v\cdot\nabla-\kappa\partial_1^2)(e^{iNx_2}A(t,x_1))=0\). Applying the same operator to \(e^{iNx_2}\chi(x/n)A(t,x_1)\) and dividing by \(e^{iNx_2}\) gives
\[
 A\big(v\cdot\nabla\chi(x/n)-\kappa\partial_1^2[\chi(x/n)]\big)
 -2\kappa\,\partial_1[\chi(x/n)]\,\partial_y A ,
\]
where the derivatives act on the rescaled cutoff. These terms are uniformly bounded in \(H^1(\R^2)\) on \([0,S]\). For solenoidal \(v\),
\(\nabla^\perp(v\cdot\nabla\psi)=v\cdot\nabla\nabla^\perp\psi-
(\nabla^\perp\psi)\cdot\nabla v\). Applying this identity to the potential in \eqref{phase-data} and using \eqref{phase-velocity}, we obtain
\[
 \begin{aligned}
 &\sup_{t\le S}\|(\partial_t+V_n\cdot\nabla-\kappa\partial_1^2)B_n
                   -B_n\cdot\nabla V_n\|_2\\
 &\quad\le C_S\big(n^{-1}N^{-k}+o(N^{-1})N^{1-k}
                         +(n/N)N^{-k}\big)=o(N^{-k}),\\
 &\sup_{t\le S}\|(B_n\cdot\nabla)B_n\|_2
       \le C_S n^{-1}N^{1-2k}=o(N^{-k}) .
 \end{aligned}
\]
Here \(\|\nabla(V_n-v)\|_\infty\le C n/N\) by the \(H^3\) estimate for \(V_n\). Let \(z_n^\varepsilon\) solve \eqref{sys} with data \((u_n,b_n)\) and zero force. With the induction residual and the Leray projection of \((B_n\cdot\nabla)B_n\) as sources, \eqref{minus-stability} at \(s=0\) gives
\[
 \sup_{0\le\varepsilon\le1,\,0\le t\le S}\|z_n^\varepsilon(t)-(V_n(t),B_n(t))\|_{X^0}
 =o(N^{-k}) .
\]
The coefficient bound in Lemma~\ref{lem:negative} for \(z_n^\varepsilon\) follows from \eqref{global}, and that for \((V_n,B_n)\) from \eqref{phase-data}, since \(\|\partial_1B_n\|_{H^1}\le C_S N^{1-k}\). At order \(k+1\) both pairs are bounded by \(C_S N\). Interpolation bounds the \(X^k\) error by \(o(N^{-k})^{1/(k+1)}(C_SN)^{k/(k+1)}=o(1)\). By \eqref{amplitude-norm}, for each \(t\ge0\),
\begin{equation}\label{phase-limit}
 \lim_{n\to\infty}\sup_{0\le\varepsilon\le1}
 \left(\|z_n^\varepsilon(t)\|_{X^0}+
 \left|\|z_n^\varepsilon(t)\|_{X^k}-\rho_0\|A(t)\|_{L^2(\mathbb T)}\right|\right)=0 .
\end{equation}

If \(c_{V_0}(A_0)=0\), for any \(\varrho>0\) choose \(t_0\) by \eqref{limit-amplitude} so that \(\rho_0\|A(t_0)\|_{L^2(\mathbb T)}<\varrho\). For sufficiently large \(n\), \eqref{phase-limit}, \eqref{restart-smallness} and \eqref{global} give
\[
 \sup_{0\le\varepsilon\le1,\,t\ge t_0}\|z_n^\varepsilon(t)\|_{X^k}\le C\varrho .
\]
The finitely many remaining solutions decay uniformly in \(X^k\) by \eqref{fixed-tail-decay}. Conversely, for fixed \(t,\varepsilon\), \eqref{phase-limit} implies \(z_n^\varepsilon(t)\rightharpoonup0\) in \(X^k\). A finite net in any nonempty compact \(K_0\subset X^k\) gives \(\sup_{y\in K_0}|(z_n^\varepsilon(t),y)_{X^k}|\to0\). Thus
\[
 \liminf_{n\to\infty}\inf_{y\in K_0}\|z_n^\varepsilon(t)-y\|_{X^k}^2
 \ge \rho_0^2\|A(t)\|_{L^2(\mathbb T)}^2\ge \rho_0^2|c_{V_0}(A_0)|^2 .
\]
The last inequality follows from monotonicity of \(\|A(t)\|_{L^2(\mathbb T)}\) and \eqref{limit-amplitude}. Thus the family \eqref{phase-data} admits a compact attracting set exactly when \(c_{V_0}(A_0)=0\).

By \eqref{amplitude-norm} at \(t=0\),
\[
 \lim_{r\downarrow0}\sup_n\|P_r^{\rm h} b_n\|_{H^k}=0
 \quad\Longleftrightarrow\quad \langle A_0\rangle_{\mathbb T}=0 .
\]
For sufficiency first take \(r=1/4\) to control all large \(n\), then decrease \(r\) for the finitely many remaining fields.

\medskip\noindent\emph{Equality of the products \eqref{joint-products}.}
Fix \(d\ge2\) and choose an odd integer \(\ell>d\). For \(V_0=a\sin y\), only \(p_j=\pm1\) occur in \eqref{mean-series}. For \(A_0=e^{i\ell y}\) the condition \(\sum p_j=-\ell\) forces \(r\ge\ell\) and \(r-\ell\) even. At \(r=\ell\) all \(p_j=-1\), and \(-i\widehat V_0(-1)=a/2\). Thus, as \(a\to0\),
\begin{equation}\label{phase-mean}
 \begin{aligned}
 c_{a\sin y}(1)&=1+O(a^2),\qquad c_{-a\sin y}(1)=c_{a\sin y}(1),\\
 c_{a\sin y}(e^{i\ell y})&=\left(\frac a2\right)^\ell
   \prod_{j=1}^\ell\frac1{j(\alpha+\eta)+\kappa j^2}
   +O_\ell(a^{\ell+2}),\\
 c_{-a\sin y}(e^{i\ell y})&=-c_{a\sin y}(e^{i\ell y}).
 \end{aligned}
\end{equation}
Choose \(a>0\) so small that \(c_{a\sin y}(1)c_{a\sin y}(e^{i\ell y})\ne0\). For \(A_0=e^{i\ell y}\), the initial horizontal mean vanishes and the limiting mean is nonzero. The weighted strip condition holds and compact attraction fails. Next set
\[
 A_0=e^{i\ell y}-c_{a\sin y}(e^{i\ell y})/c_{a\sin y}(1).
\]
Then \(\langle A_0\rangle_{\mathbb T}\ne0\), so the weighted strip condition fails. By linearity in \(A_0\) and \eqref{phase-mean},
\[
 c_{a\sin y}(A_0)=0,\qquad
 c_{-a\sin y}(A_0)=-2c_{a\sin y}(e^{i\ell y})\ne0 .
\]
Thus changing \(u_n\) to \(-u_n\) destroys compact attraction in \(X^k\). Both families satisfy \eqref{strip} since \(\|b_n\|_2\to0\).

To obtain the equalities in \eqref{joint-products}, apply real, even, smooth Fourier cutoffs with values in \([0,1]\) to \(u_n\) and \(b_n\). Take the cutoffs supported in balls of radius \(1/(10d)\) about the respective centers
\[
 \{\pm(1,0)\},\qquad \{\pm(0,N),\,\pm(\ell,N)\},
\]
and equal to one on the concentric balls of radius \(1/(20d)\). Denote the resulting real solenoidal Schwartz data by \((\widetilde u_n,\widetilde b_n)\). For every \(q,L>0\),
\[
 \|(\widetilde u_n-u_n,\widetilde b_n-b_n)\|_{X^q}
       \le C_{q,L,d,\ell} n^{-L}.
\]
Indeed the Fourier transforms in \eqref{phase-data} at \(t=0\) are sums of translates of rescaled Schwartz functions multiplied by polynomials in \(\xi\) and powers of \(n\). Outside the smaller balls each rescaled Fourier variable has length at least \(n/(20d)\), and \(N=n^4\). By \eqref{gron} the errors of the corresponding solutions on \([0,S]\) are \(O_{S,L}(n^{-L})\) in \(X^0\) for both signs of the velocity. Interpolation with the \(O_S(N)\) bound in \(X^{k+1}\) preserves \eqref{phase-limit} and hence both conclusions on compact attraction.

For a nonzero product in \eqref{joint-products}, the sum of the horizontal coordinates of the centers is an integer of absolute value at most \(1/10<1\), hence zero. The magnetic centers contribute a multiple of \(\ell\), while the velocity centers contribute an integer of absolute value at most \(d<\ell\). Each contribution must vanish. Thus the numbers of factors from the velocity centers \(1\) and \(-1\) are equal, and the product is unchanged by reversing the velocity. This proves the phase assertion of Theorem~\ref{attraction}\textup{(v)} for every \(d\ge2\).

\subsection{Optimality of the force norm}\label{sec:force}
Assume \eqref{force-threshold} in Theorem~\ref{attraction}\textup{(vii)}. Choose \(r_0\le c\delta/2\). For the data in \textup{(b)},
\[
 \sup_{\mathcal B}\|z_{\rm in}\|_{X^1}^2+
 \alpha^{-1}\|\Lambda_*^{-1}f\|_{L^2_tH^k}^2
 \le \delta^2/4+c^{-2}\|\mathfrak m(D)f\|_{L^2_tH^k}^2
 \le\delta^2/2 .
\]
Thus the global estimates and \eqref{delayed-tail} apply with \(\beta=0\). The proof in Section~\ref{sec:response} with \(\Lambda_*\) gives \eqref{tracking} at order zero by \eqref{magnetic-strip-bound} and \eqref{relative-decay}. The common weight \eqref{tail-weight} for \(\Lambda_*^{-1}f\) and \eqref{complete-continuity} give compactness of
\[
 \bigcup_{\varepsilon_*\le\varepsilon\le1}
 \big(\{(U_f^\varepsilon(s),0):s\in\R\}\cup\{(0,0)\}\big)
 \quad\text{in }X^k .
\]
For fixed \(R\), \eqref{tracking} controls the \(X^k\) norm below frequency \(R\) by \(\langle R\rangle^k\) times the \(X^0\) error. Compactness of the complete states and \eqref{delayed-tail} control the complement as \(R\to\infty\), proving \textup{(b)}. For the orbit from rest, continuity in \(X^k\) gives compactness on bounded closed time intervals. This and \textup{(b)} imply \textup{(c)}.

\medskip\noindent\emph{Necessity of \eqref{force-threshold}.}
Suppose \eqref{force-threshold} fails. There exist pairwise disjoint symmetric measurable sets \(\Gamma_j\) with \(0<|\Gamma_j|\le1\) and numbers \(R_j\ge1\), \(\lambda_j\ge\alpha\) such that on \(\Gamma_j\),
\begin{equation}\label{bad-frequencies}
 R_j\le\langle\xi\rangle\le2R_j,\qquad \lambda_j\le d_*(\xi)\le2\lambda_j,\qquad
 \mathfrak m(\xi)\sqrt{d_*(\xi)}\le2^{-j}.
\end{equation}
Indeed the positive function \(\mathfrak m\sqrt{d_*}\) has infinitely many dyadic level sets of positive measure accumulating at zero. Select distinct such sets, intersect each with one dyadic band for \(\langle\xi\rangle\) and one for \(d_*/\alpha\), and choose a compact symmetric subset of positive measure at most one in each intersection. Take real solenoidal \(w_j\) of unit \(H^k\) norm with Fourier support in \(\Gamma_j\), for instance by normalizing \(i\xi^\perp{\bf1}_{\Gamma_j}/|\xi|\) in Fourier space.

Fix \(0\le\varphi\in C_c^\infty(0,1)\) with integral one. For \(a>0\) small and times \(t_j>0\) to be specified, let
\[
 f(t)=a\sum_{j\ge1}\lambda_j\varphi(\lambda_j(t-t_j))w_j,\qquad
 s_j=t_j+\lambda_j^{-1},\qquad t_{j+1}\ge s_j+1 .
\]
Each \(\widehat w_j\) has bounded support and the time intervals \([t_j,s_j]\) are locally finite. Hence \(f\in C^\infty(\R\times\R^2)\). By \eqref{bad-frequencies},
\[
 \begin{aligned}
 \|\mathfrak m(D)f\|_{L^2_tH^k}^2
 &\le a^2\|\varphi\|_2^2\sum_j4^{-j},\\
 \|\Lambda_*^{-1}f\|_{L^2(t_j,s_j;H^k)}^2
 &=\alpha a^2\|\varphi\|_2^2
 \int_{\Gamma_j}\frac{\lambda_j}{d_*(\xi)}\langle\xi\rangle^{2k}|\widehat w_j(\xi)|^2\,d\xi .
 \end{aligned}
\]
Since \(\|w_j\|_{H^k}=1\), the integral over \(\Gamma_j\) lies in \([1/2,1]\). In particular,
\[
 \|\Lambda_1^{-1}f\|_{L^2_tH^k}^2
 \ge\|\Lambda_*^{-1}f\|_{L^2_tH^k}^2
 \ge \tfrac12\alpha a^2\|\varphi\|_2^2\sum_{j\ge1}1=\infty .
\]
For zero initial data, uniqueness gives \(b^\varepsilon\equiv0\). For \(t_1=1\), choose the subsequent gaps so large that
\begin{equation}\label{pulse-start}
 \sup_{\varepsilon_*\le\varepsilon\le1}\|u^\varepsilon(t_j)\|_{H^k}
 \le a^2R_j^{-k},\qquad
 \sup_{\varepsilon_*\le\varepsilon\le1,\,t\ge0}\|u^\varepsilon(t)\|_{H^k}\le C a .
\end{equation}
Suppose the first bound in \eqref{pulse-start} holds at \(t_j\). Then
\[
 \|u^\varepsilon(t_j)\|_{H^k}^2+
 \alpha^{-1}\|\Lambda_*^{-1} f\|_{L^2(t_j,s_j;H^k)}^2
 \le a^4 R_j^{-2k}+a^2\|\varphi\|_2^2\le\delta^2
\]
for small \(a\). Apply \eqref{global} with \(\Lambda_*\) to the force restricted to this pulse and extended by zero for \(t>s_j\). Uniqueness and \eqref{free-decay} give
\[
 \sup_{\varepsilon_*\le\varepsilon\le1}\|u^\varepsilon(t)\|_{H^k}
 \le C a e^{-\alpha(t-s_j)_+/2}\qquad(t_j\le t\le t_{j+1}).
\]
Choosing \(t_{j+1}\) so that \(C a e^{-\alpha(t_{j+1}-s_j)/2}\le a^2R_{j+1}^{-k}\) proves \eqref{pulse-start} by induction.

Let \(V_j^\varepsilon\) solve the damped Stokes equations on \([t_j,s_j]\) with zero initial value. Then
\[
 \widehat V_j^\varepsilon(s_j,\xi)=
 a\,\widehat w_j(\xi)\int_0^1 e^{-(1-y)d_\varepsilon(\xi)/\lambda_j}\varphi(y)\,dy .
\]
By \eqref{bad-frequencies}, \(\|V_j^{\varepsilon_*}(s_j)\|_{H^k}\ge e^{-2}a\). Since \(|\widehat V_j^\varepsilon(t,\xi)|\le a|\widehat w_j(\xi)|\) throughout the pulse, \eqref{packet-error} with \(\Gamma=\Gamma_j\) and \eqref{pulse-start} imply
\begin{equation}\label{pulse-projection}
 \|\Pi_{\Gamma_j} u^{\varepsilon_*}(s_j)\|_{H^k}
 \ge e^{-2}a-C a^2\ge e^{-2}a/2
\end{equation}
after a further decrease of \(a\). For any compact \(K\subset X^k\),
\(\sup_{(u,b)\in K}\|{\bf1}_{\Gamma_j}\langle\xi\rangle^k\widehat u\|_2\to0\) by orthogonality and a finite net. Thus \eqref{pulse-projection} rules out relative compactness of the positive orbit, proving \textup{(c)} \(\Rightarrow\) \textup{(a)} by contraposition.

Let \(E\subset[0,1]\) have infimum \(\varepsilon_*\). For each \(j\) choose \(\varepsilon_j\in E\) with \(4R_j^2(\varepsilon_j-\varepsilon_*)\le \lambda_j\). On \(\Gamma_j\) we have \(d_{\varepsilon_j}(\xi)\le3\lambda_j\). Replacing \(e^{-2}\) in \eqref{pulse-projection} by \(e^{-3}\) shows that no compact set attracts the orbits uniformly for \(\varepsilon\in E\). Thus \textup{(b)} restricted to \(E\) still implies \textup{(a)}.

For \(\mathfrak m(\xi)=(1+\eta\xi_1^2/\alpha)^{-\gamma/2}\), \(\gamma>1\), take \(\varepsilon_*=0\) and choose the sets in \eqref{bad-frequencies} inside \(|\xi_2|\le1\) with \(|\xi_1|\) large. Then \(d_\varepsilon(\xi)/\lambda_j\le2+1/\alpha\) on \(\Gamma_j\) for every \(\varepsilon\in[0,1]\). Estimate \eqref{pulse-projection} holds with \(e^{-2}\) replaced by \(e^{-2-1/\alpha}\), uniformly in viscosity. Choosing \(R_j\ge 2^j\) also yields, for \(k>1\),
\[
 \|\Lambda_1^{-1}f\|_{L^2_tH^1}^2\le
 C a^2\sum_j R_j^{-2(k-1)}\le C_k a^2.
\]

\subsection{Upper semicontinuity and the vanishing viscosity limit}\label{sec:viscosity}
For \eqref{log-viscosity} take \(w(r)=[\log(e+r)]^\beta\). For \eqref{fixed-viscosity} multiply this weight by the unbounded factor in \eqref{tail-weight} associated with the family of forces \(L_\beta\Lambda_1^{-1}f\). In either case \eqref{weight-ratio} holds. Apply \eqref{weighted-bound} with \(A=\Lambda^k w(\Lambda)\) to the solutions with zero data at \(-n\) in Section~\ref{sec:response}. By weak lower semicontinuity on bounded time intervals and exhaustion of \(\R\), for \(\nu\in\{0,\varepsilon\}\) we obtain
\begin{equation}\label{weighted-complete}
 \sup_t\|AU_f^\nu(t)\|_2^2+
 \int_\R\big(\|AU_f^\nu\|_2^2+\|\partial_1 AU_f^\nu\|_2^2\big)\,dt\le C .
\end{equation}
Let \(N=\varepsilon^{-1/2}\), \(W=U_f^\varepsilon-U_f^0\), and take \(P=I\) for \(1\le k<2\) and \(P=\Lambda^{k-2}w(\Lambda)\) for \(k\ge2\). Apply \eqref{relative-identity} and \eqref{stretch} for \(k<2\). For \(k\ge2\) use the test in \eqref{linearized-energy} with \(b=0\), retaining the pairing \(\varepsilon(P\partial_2^2U_f^0,PW)\). By \eqref{eq:aniso-linfty}, \eqref{linearized-products} and Young's inequality,
\[
 \begin{aligned}
 \tfrac d{dt}\|PW\|_2^2+\alpha\|PW\|_2^2
 &\le C\sum_{\nu\in\{0,\varepsilon\}}
      \big(\|AU_f^\nu\|_2^2+\|\partial_1 AU_f^\nu\|_2^2\big)\|PW\|_2^2\\
 &\quad+C\int_{\R^2}
      \frac{\varepsilon^2\xi_2^4}{\alpha+\varepsilon\xi_2^2}
      |\widehat{PU_f^0}(\xi)|^2\,d\xi .
 \end{aligned}
\]
For \(k<2\) use \eqref{weighted-symbol} in the last integral. For \(k\ge2\) it is at most \(\alpha^{-1}\varepsilon^2\|AU_f^0\|_2^2\). By \eqref{weighted-complete} the initial term in Gronwall's inequality vanishes as the initial time tends to \(-\infty\). Thus
\begin{equation}\label{two-derivative}
 \sup_t\|PW(t)\|_2\le C\|w(\Lambda)U_f^0\|_{L^2_tH^k}
 \begin{cases}
 N^{-k}/w(N),&1\le k<2,\\
 \varepsilon,&k\ge2 .
 \end{cases}
\end{equation}
For \(0\le\sigma\le k-2\), \eqref{identified} gives \(d_H^{X^\sigma}(\mathcal A_\varepsilon,\mathcal A_0)\le\sup_t\|W(t)\|_{H^\sigma}\le C\varepsilon\). For \(0\le k-\sigma<2\) split at \(\langle\xi\rangle=N\) as in Section~\ref{sec:finite}. Use \eqref{two-derivative} below \(N\), together with \eqref{low-factor} if \(k\ge2\), and \eqref{weighted-complete} above \(N\). Comparing states at equal times in \eqref{identified} gives
\[
 d_H^{X^\sigma}(\mathcal A_\varepsilon,\mathcal A_0)
 \le\sup_t\|W(t)\|_{H^\sigma}\le C N^{\sigma-k}/w(N) .
\]
Taking \(w(r)=[\log(e+r)]^\beta\) proves the upper bound in \eqref{log-viscosity}. With the additional factor from \eqref{tail-weight}, \(w(N)/[\log(e+N)]^\beta\to\infty\), proving \eqref{fixed-viscosity}.

\medskip\noindent\emph{Uniform convergence on the half-line.}
Assume \eqref{strip}. Write \(z^\nu(T)=z_g^\nu(\tau+T;\tau,z_{\rm in})\) and \(U^\nu(T)=U_g^\nu(\tau+T)\). By \eqref{local} with \(\beta=0\) the \(X^0\) error tends uniformly to zero for \(0\le T\le S\), and \eqref{complete-continuity} gives \(\sup_{\tau,g,T}\|U^\varepsilon(T)-U^0(T)\|_2\le C\sqrt\varepsilon\). Consequently
\[
 \limsup_{\varepsilon\downarrow0}\sup_{T\ge0,\tau,g,z_{\rm in}}
 \|z^\varepsilon(T)-z^0(T)\|_{X^0}
 \le 2\sup_{\substack{T\ge S,\ 0\le\nu\le1\\ \tau,g,z_{\rm in}}}
 \|z^\nu(T)-(U^\nu(T),0)\|_{X^0}
 \xrightarrow[S\to\infty]{}0
\]
by \eqref{tracking}. Interpolation with \eqref{global} proves \eqref{eq:all-time-limit} for \(\sigma<k\). Under \eqref{initial-tail}, for each \(h>0\),
\begin{equation}\label{positive-time-limit}
 \begin{aligned}
 \limsup_{\varepsilon\downarrow0}\sup_{T\ge h,\tau,g,z_{\rm in}}
      \|z^\varepsilon(T)-z^0(T)\|_{X^k}
 &\le 2\sup_{\substack{T\ge h,\ 0\le\nu\le1\\ \tau,g,z_{\rm in}}}
       \|(I-J_R)z^\nu(T)\|_{X^k}
 \xrightarrow[R\to\infty]{}0 .
 \end{aligned}
\end{equation}
Indeed \(\|J_R(z^\varepsilon-z^0)\|_{X^k}\le\langle R\rangle^k\|z^\varepsilon-z^0\|_{X^0}\) and \eqref{delayed-tail} applies with \(\beta=\varepsilon_*=0\).

\medskip\noindent\emph{The initial time interval.}
Assume \eqref{strip} and \eqref{cone-tail}. For \(B\ge2\) set
\[
 Q(\xi)=1-\chi\big(\langle\xi\rangle/(B\langle\xi_1\rangle)\big)
\]
with \(\chi\) as in the definition of \(Q_N\) preceding \eqref{dyadic-energy}. Since \(|\nabla Q(\xi)|\le C_B/\langle\xi\rangle\), the proof of the first estimate in \eqref{dyadic-energy} applies to \(\langle\xi\rangle^k Q(\xi)\), giving, for \(\nu=0,\varepsilon\),
\begin{equation}\label{cone-complement}
 \sup_{0\le t\le h}\|Q(D)z^\nu(t)\|_{X^k}^2
 \le \|Q(D)z_{\rm in}\|_{X^k}^2+C_B(h^{1/4}+\omega_f(h)),\qquad 0<h\le1 .
\end{equation}
One may first multiply the symbol by \(\chi(\langle\xi\rangle/R)\). The first derivative bound for the product is uniform in \(R\), and dominated convergence removes this cutoff.

For \(y=(I-Q(D))(z^\varepsilon-z^0)\), the force cancels and \(y(0)=0\). Thus
\[
 (\partial_t-\mathcal L_0)y
  =(I-Q(D))\big(\mathcal Q(z^\varepsilon,z^\varepsilon)
   -\mathcal Q(z^0,z^0)+(\varepsilon\partial_2^2u^\varepsilon,0)\big).
\]
On \(\operatorname{supp}(1-Q)\) we have \(\langle\xi\rangle\le2B\langle\xi_1\rangle\). Testing first on bounded Fourier disks at order \(k\), moving one derivative onto \(y\) and using
\[
 \|v\otimes w\|_{H^k}\le C_k\big(\|\widehat v\|_1\|w\|_{H^k}
                      +\|\widehat w\|_1\|v\|_{H^k}\big)
\]
we obtain, after absorption of the horizontal derivatives of \(y\) and passage to the limit,
\[
 \begin{aligned}
 \tfrac d{dt}\|y\|_{X^k}^2
 &\le C_B\Big(\|y\|_{X^k}^2+
      \sum_{\nu\in\{0,\varepsilon\}}\|\widehat z^\nu\|_1^2\|z^\nu\|_{X^k}^2\Big)\\
 &\quad+C_B\varepsilon^2
       \big(\|u^\varepsilon\|_{H^k}^2+\|\partial_1 u^\varepsilon\|_{H^k}^2\big).
 \end{aligned}
\]
Here \(\|(I-Q(D))\partial_2 u^\varepsilon\|_{H^k}\le2B(\|u^\varepsilon\|_{H^k}+\|\partial_1u^\varepsilon\|_{H^k})\), and the same bound holds for \(\|\nabla y\|_{X^k}\) in terms of \(y,\partial_1y\). By \eqref{eq:aniso-linfty} and \eqref{global}, \(\sup_{0\le t\le h}\|y(t)\|_{X^k}\le C_B(h^{1/4}+\varepsilon)\). Combining with \eqref{cone-complement} gives
\[
 \sup_{0\le t\le h}\|z^\varepsilon(t)-z^0(t)\|_{X^k}
 \le 2\|Q(D)z_{\rm in}\|_{X^k}+C_B(h^{1/8}+\omega_f(h)^{1/2}+\varepsilon).
\]
Since \(H_k(r)=o(r)\), \eqref{cone-tail} implies \eqref{initial-tail}. Use \eqref{positive-time-limit} for \(T\ge h\) and take the supremum over \(\tau,g,z_{\rm in}\) in the last estimate. Letting \(\varepsilon\downarrow0\), \(h\downarrow0\), then \(B\to\infty\) proves \eqref{eq:all-time-limit} at \(\sigma=k\).

\medskip\noindent\emph{Failure of uniform convergence at order \(k\).}
Take \(f=b_{\rm in}=0\) and denote by \(v^\nu\) the velocity with initial value \(aF_{N,l}\) from \eqref{two-squares}, with \(a>0\) fixed and small. For \(l=0\), \(t=1\) and \(\varepsilon=N^{-2}\), \eqref{unforced-gap} gives an \(H^k\) error of at least \(ca-Ca^2>0\), although \eqref{free-decay} gives uniform exponential decay. This family violates \eqref{initial-tail} since \(|\xi_1|\le1\) on the two squares.

For \(l=N^{3/4}\), \(|\xi_1|\asymp N^{3/4}\) on the squares and \(H_k(\langle\xi\rangle)\le C_k N^{1/2}\) by \eqref{horizontal-scale}. Thus \eqref{initial-tail} holds, and \eqref{strip} is automatic. With \(t=N^{-3/2}\) and \(\varepsilon=N^{-1/2}\) we have \(t(|l|+1)^2\le4\) and \(t\varepsilon N^2=1\). Hence \eqref{unforced-gap} yields
\[
 \liminf_{N\to\infty}\|v^{N^{-1/2}}(N^{-3/2})-v^0(N^{-3/2})\|_{H^k}
 \ge ca-Ca^2>0
\]
for sufficiently small fixed \(a\). This proves the failure of \eqref{eq:all-time-limit} at \(\sigma=k\) asserted in Theorem~\ref{attraction}\textup{(v)}.

\medskip\noindent\emph{Lower bounds for the Hausdorff distance.}
Extend the forces of Section~\ref{sec:sharp3} by zero to negative times. By \eqref{complete-continuity} and uniqueness, \(U_f^\nu(t)=0\) for \(t\le0\) and \(U_f^\nu(t)=u_f^\nu(t)\) for \(t\ge0\).

For \(k-\sigma\ge2\), choose the force in \eqref{fixed-smooth-force} with \(s_0=1\) and \(a\) so small that \(\|L_\beta\Lambda_1^{-1} f\|_{L^2(\R;H^k)}\le\rho\). The functional \((u,b)\mapsto(u,v)\) has norm at most one on \(X^\sigma\) and maximum \(a\) on \(\mathcal A_0\) by \eqref{identified}. Hence \eqref{smooth-gap} gives
\[
 d_H^{X^\sigma}(\mathcal A_\varepsilon,\mathcal A_0)
 \ge a-\sup_{t\in\R}(U_f^\varepsilon(t),v)\ge ca\varepsilon .
\]
This proves the second lower bound in \eqref{log-viscosity}.

For any admissible force and \(0\le\sigma\le k\), the functional \((u,b)\mapsto\|\Pi_Nu\|_{H^k}\) on \(X^\sigma\) has Lipschitz constant at most \(C_{k,\sigma}N^{k-\sigma}\). Comparing its maxima on \(\mathcal A_0\) and \(\mathcal A_{N^{-2}}\) gives
\begin{equation}\label{projected-gap}
 \begin{aligned}
 C_{k,\sigma}N^{k-\sigma}d_H^{X^\sigma}(\mathcal A_0,\mathcal A_{N^{-2}})
 &\ge \sup_t\|\Pi_N U_f^0(t)\|_{H^k}
        -\sup_t\|\Pi_N U_f^{N^{-2}}(t)\|_{H^k} .
 \end{aligned}
\end{equation}
For \(k-\sigma<2\) set \(N=\varepsilon^{-1/2}\) and
\(f(t)=\lambda_N{\bf1}_{[0,1]}(t)F_N\), with \(\lambda_N=a[\log(e+N)]^{-\beta}\). Then \(\|L_\beta f\|_{L^2_tH^k}\le C_{k,\beta}a\). By \eqref{stokes-maxima} with \(h=1\) and \eqref{packet-error}, the right-hand side of \eqref{projected-gap} is at least \(c\lambda_N-C\lambda_N^2\). Taking \(a\) small proves the first lower bound in \eqref{log-viscosity}.

\medskip\noindent\emph{A common sequence for the lower bounds.}
Take the single force in \eqref{pulse-data} with the frequencies in \eqref{pulse-frequencies} and the times chosen in \eqref{pulse-initial}. To apply \eqref{projected-gap} at \(N=N_j\), we estimate the projected velocities outside \([t_j,t_{j+1}]\). Retain only pulses of indices \(i<j\) in \(\widetilde f\). By \eqref{global} at order \(k+1\) for \(u_{\widetilde f}^\nu\) and \eqref{past-stability} at \(d=t_j\) for the omitted short pulses,
\[
 \begin{aligned}
 \sup_{t\le t_j}\|\Pi_{N_j}U_f^\nu(t)\|_{H^k}
 &\le C N_j^{-1}\sum_{i<j} a_iN_i+C N_j^k\sum_{i\ge j}\sqrt{s_i}\,a_iN_i^{-k}\\
 &\le C(a_j^2+\sqrt{s_j}\,a_j)=o(a_j) .
 \end{aligned}
\]
Applying \eqref{global} from time \(t_{j+1}\) with \eqref{restart-smallness} and \eqref{pulse-initial} gives
\[
 \sup_{t\ge t_{j+1}}\|U_f^\nu(t)\|_{H^k}
 \le C\Big(a_{j+1}^2+\sum_{i>j}a_i\Big)=o(a_j).
\]
The Stokes velocities \(V_j^0,V_j^{\varepsilon_j}\) in \eqref{unit-pulses} attain their maximal \(H^k\) norms at \(t_j+1\), both at least \(ca_j\). By \eqref{stokes-maxima} and \eqref{unit-pulses}, the difference of the two suprema in \eqref{projected-gap} is at least \(ca_j-Ca_j^2\). Thus \eqref{pulse-frequencies} yields
\[
 \frac{[\log(e+\varepsilon_j^{-1})]^\beta d_H^{X^\sigma}(\mathcal A_0,\mathcal A_{\varepsilon_j})}
 {m(\varepsilon_j)\varepsilon_j^{(k-\sigma)/2}}
 \ge c_{k,\sigma}a\,2^{4j^2}\longrightarrow\infty .
\]
Together with \eqref{short-pulses} this gives \eqref{simultaneous}. For \(1\le k<2\), the proof of \eqref{slow-means} in Section~\ref{sec:sharp3} uses the same force and the same sequence \(\varepsilon_j=N_j^{-2}\). This completes the proof of Theorem~\ref{attraction}.

\section{Proof of Theorem~\ref{rates} and Corollary~\ref{cor:critical}}\label{sec:proof-three}
\subsection{Decay estimates for the magnetic potential}\label{sec:magnetic-upper}
Assume \eqref{datasmall}, \eqref{potentialdata} and \eqref{weighted-data}. For \(1/p+1/p'=1\), the Hausdorff--Young inequality on \(|\xi|\le1\) and the identity \(|\xi||\widehat\psi_{\rm in}|=|\widehat b_{\rm in}|\) give
\begin{equation}\label{initial-potential}
 \|\psi_{\rm in}\|_2^2
 \le |\{|\xi|\le1\}|^{1-2/p'}\|\widehat\psi_{\rm in}\|_{p'}^2
       +\int_{|\xi|>1}|\xi|^2|\widehat\psi_{\rm in}|^2\,d\xi
 \le C_p\|\psi_{\rm in}\|_p^2+\|b_{\rm in}\|_2^2 .
\end{equation}
Fix \(g\in\mathcal H(f)\), \(\tau\in\R\) and \(z_{\rm in}\in\mathcal B\). For \((u,b)=z_g^\varepsilon(t;\tau,z_{\rm in})\) define
\[
 \psi(t)=\psi_{\rm in}+\int_\tau^t
            (-u_1b_2+u_2b_1+\kappa\partial_1 b_2)(s)\,ds .
\]
The integrand belongs to \(L^2_{\rm loc}L^2\) by \eqref{global} and \eqref{eq:aniso-linfty}. Incompressibility gives the distributional identities
\[
 \nabla^\perp(u_2b_1-u_1b_2)=(b\cdot\nabla)u-(u\cdot\nabla)b,\qquad
 \nabla^\perp\partial_1b_2=\partial_1^2 b.
\]
It follows from \eqref{sys} that \(\nabla^\perp\psi(t)-b(t)=\nabla^\perp\psi_{\rm in}-b_{\rm in}=0\). Thus
\begin{equation}\label{fluxbalance}
 \begin{aligned}
 &\partial_t\psi+u\cdot\nabla\psi=\kappa\partial_1^2\psi,\\
 &\frac{d}{dt}\|\psi\|_2^2+2\kappa\|\partial_1\psi\|_2^2=0,\qquad
 \|\psi(t)\|_p\le\|\psi_{\rm in}\|_p .
 \end{aligned}
\end{equation}
Indeed \(\nabla^\perp\psi=b\) gives \(\psi\in L^\infty_{\rm loc}H^2\), so \eqref{scalar-contraction} applies with \(v=\psi\), \(F=0\). Taking \(p=2\) gives the energy identity. For \(1\le p<2\), \(0\le\Phi_d(s)\le |s|^p\), and hence
\[
 \|\psi(t)\|_p^p\le\liminf_{d\downarrow0}\int\Phi_d(\psi(t))
 \le \lim_{d\downarrow0}\int\Phi_d(\psi_{\rm in})=\|\psi_{\rm in}\|_p^p .
\]

To estimate \(\|\psi(t)\|_2\), put
\[
 a=\frac{\theta}{2k+2+\theta},\qquad
 \frac1r=\frac12+(k+1)a=\frac{1-a}{p}+\frac a2 .
\]
Then \(1<r<2\), even when \(p=1\). We first estimate the distribution in \(x_1\) of the vertical \(L^2\) norm of \(\psi\).

\medskip\noindent\emph{The initial potential.}
For a fixed datum set
\[
 F(t,x_1)=\|\psi(t,x_1,\cdot)\|_{L^2_{x_2}},\qquad F_0=F(\tau,\cdot).
\]
Denote decreasing rearrangement in \(x_1\) by a superscript \(*\). We first prove
\begin{equation}\label{mixed-rearrangement}
 \sum_{j\ge0}\big[2^{j/r}(1+j)^{\beta a}F_0^*(2^j)\big]^r\le C .
\end{equation}
Indeed put
\[
 P(x_1)=\|\psi_{\rm in}(x_1,\cdot)\|_{L^p_{x_2}},\qquad
 Q(x_1)=\|\langle D_2\rangle^{k+1}[\log(e+\langle D_2\rangle)]^\beta
                       \psi_{\rm in}(x_1,\cdot)\|_{L^2_{x_2}},
\]
where \(\langle D_2\rangle=(1-\partial_2^2)^{1/2}\). By \eqref{potentialdata}, \eqref{weighted-data} and \eqref{initial-potential},
\[
 \|P\|_p+\|Q\|_2\le C\big(\|\psi_{\rm in}\|_p+\|\psi_{\rm in}\|_2+
                                 \|L_\beta b_{\rm in}\|_{H^k}\big)\le C .
\]
Splitting the vertical Fourier transform at \(N\ge1\) gives, by Hausdorff--Young,
\[
 F_0\le C\big(N^{\theta/2}P+N^{-k-1}[\log(e+N)]^{-\beta}Q\big).
\]
Outside a set of measure at most \(2^{j+1}\), \(P\le P^*(2^j)\) and \(Q\le Q^*(2^j)\). If \(P^*(2^j)>0\), choose
\[
 N=\max\left\{2^{aj/2},\,
       \left[\frac{Q^*(2^j)}{(1+j)^\beta P^*(2^j)}\right]^{2/(2k+2+\theta)}\right\}.
\]
Since \(\log(e+N)\ge c(1+j)\), the vertical frequency estimate yields
\[
 F_0^*(2^{j+1})\le C\left(2^{aj\theta/4}P^*(2^j)+
       (1+j)^{-\beta a}P^*(2^j)^{1-a}Q^*(2^j)^a\right).
\]
If \(P^*(2^j)=0\), then \(F_0^*(2^{j+1})=0\). Since \(1/p-1/r=a\theta/2\),
\[
 \begin{aligned}
 2^{j/r}(1+j)^{\beta a} F_0^*(2^{j+1})
 &\le C(1+j)^{\beta a}2^{-aj\theta/4}\,2^{j/p}P^*(2^j)\\
 &\quad+C\big(2^{j/p}P^*(2^j)\big)^{1-a}
        \big(2^{j/2}Q^*(2^j)\big)^a,\\
 \sum_{j\ge0}2^j\big(P^*(2^j)^p+Q^*(2^j)^2\big)
 &\le 2(\|P\|_p^p+\|Q\|_2^2).
 \end{aligned}
\]
H\"older's inequality for sequences and \(F_0^*(1)\le\|F_0\|_2\) prove \eqref{mixed-rearrangement}.

\medskip\noindent\emph{Propagation of the horizontal distribution.}
For \(\lambda>0\) the convex function \(G_\lambda(v)=(v^2+\lambda^2)^{1/2}-\lambda\) satisfies
\begin{equation}\label{mixed-truncation}
 \int_\R G_\lambda(F(t))\,dx_1
 \le \int_\R G_\lambda(F_0)\,dx_1+C\|\psi_{\rm in}\|_2,\qquad t\ge\tau .
\end{equation}
The constant is independent of \(\lambda,t,\tau,g,\varepsilon\). Write
\(J(t,x_1)=\int_\R u_1\psi^2\,dx_2\) for the horizontal flux. Multiplying the first equation in \eqref{fluxbalance} by \(2\psi\) and integrating in \(x_2\) yield
\[
 \partial_t F^2+\partial_1J=\kappa\partial_1^2F^2-
                           2\kappa\|\partial_1\psi(t,x_1,\cdot)\|_{L^2_{x_2}}^2 .
\]
Multiply by \(1/(2\sqrt{F^2+\lambda^2})\) and integrate in \(x_1\). Since
\(|\partial_1 F|\le\|\partial_1\psi(t,x_1,\cdot)\|_{L^2_{x_2}}\) and
\(|J|\le\|u_1(t,x_1,\cdot)\|_{L^\infty_{x_2}}F^2\), we have
\[
 \begin{aligned}
 \frac d{dt}\int G_\lambda(F)\,dx_1
 &= -\frac12\int\frac{JF\partial_1 F}{(F^2+\lambda^2)^{3/2}}\,dx_1\\
 &\quad-\kappa\int\frac{(F^2+\lambda^2)\|\partial_1\psi(t,x_1,\cdot)\|_{L^2_{x_2}}^2
                     -F^2|\partial_1F|^2}{(F^2+\lambda^2)^{3/2}}\,dx_1\\
 &\le C\|u(t)\|_{H^1}\|\partial_1\psi(t)\|_2 .
 \end{aligned}
\]
The chain rule applies since \(\partial_t\psi\in L^2_{\rm loc}L^2\) and \(\psi\in L^\infty_{\rm loc}H^2\). The boundary terms vanish by \(G_\lambda(F)\le F^2/\lambda\), \(\|\partial_1F^2\|_1\le2\|\psi\|_2\|\partial_1\psi\|_2\) and \(\|J\|_1\le\|u\|_\infty\|\psi\|_2^2\). Integration in time, \eqref{global} and \eqref{fluxbalance} yield \eqref{mixed-truncation}.

For \(L\ge1\) set
\begin{equation}\label{potential-K}
 K(L)=L^{-1/2}\left(1+\int_0^L F_0^*(v)\,dv\right)
              +\left(\int_L^\infty F_0^*(v)^2\,dv\right)^{1/2}.
\end{equation}
Choose \(\lambda=L^{-1/2}K(L)\) in \eqref{mixed-truncation}. Since \(G_\lambda(v)\asymp\min(v,v^2/\lambda)\) for \(v\ge0\), splitting the rearrangement integral at \(L\) gives
\[
 \begin{aligned}
 \int_{F>\lambda}F\,dx_1+\lambda^{-1}\int_{F\le\lambda}F^2\,dx_1
 &\le C\left(1+\int_0^L F_0^*+\lambda^{-1}\int_L^\infty (F_0^*)^2\right)\\
 &\le C L^{1/2}K(L).
 \end{aligned}
\]
On \(\{F>\lambda\}\) use the horizontal Fourier transform from \(L^1_{x_1}L^2_{x_2}\) to \(L^\infty_{\xi_1}L^2_{x_2}\), and on the complement use Plancherel. For any fixed \(M\ge1\),
\begin{equation}\label{mixed-strip}
 \left(\int_{|\xi_1|\le M/L}|\widehat\psi(t,\xi)|^2\,d\xi\right)^{1/2}
 \le (2M/L)^{1/2}\int_{F>\lambda}F\,dx_1+
                   \left(\int_{F\le\lambda}F^2\,dx_1\right)^{1/2}
 \le C_M K(L).
\end{equation}

\medskip\noindent\emph{Decay of the potential.}
Let \(w_j=2^{(k+1)aj}(1+j)^{\beta a}\), \(j\ge0\). Then
\begin{equation}\label{mixed-K}
 \sum_{j\ge0}\big[w_j K(2^j)\big]^r\le C.
\end{equation}
Indeed, by \eqref{potential-K}, summation over the intervals \([2^l,2^{l+1}]\) gives
\[
 \begin{aligned}
 w_j K(2^j)
 &\le C(1+j)^{\beta a}2^{-j(1-1/r)}
 +C\sum_{0\le l<j}(1+j-l)^{\beta a}2^{-(j-l)(1-1/r)}
                   2^{l/r}(1+l)^{\beta a}F_0^*(2^l)\\
 &\quad+C\sum_{l\ge j}2^{-(l-j)(1/r-1/2)}
                   2^{l/r}(1+l)^{\beta a}F_0^*(2^l) .
 \end{aligned}
\]
Here \(\int_0^1 F_0^*\le\|\psi_{\rm in}\|_2\). Both kernels are summable since \(1<r<2\), so \eqref{mixed-K} follows from \eqref{mixed-rearrangement}.

Apply the Fourier splitting method of Schonbek~\cite{Schonbek} in the horizontal variable. By \eqref{fluxbalance} and \eqref{mixed-strip} with \(L=2^j\),
\[
 \frac d{dt}\|\psi\|_2^2+2\kappa M^2 4^{-j}\|\psi\|_2^2
       \le C_M 4^{-j} K(2^j)^2.
\]
Integrating from \(\tau+4^{j-1}\) to \(\tau+4^j\) and taking the supremum over the viscosity, initial time and force, we obtain
\begin{equation}\label{potential-recursion}
 v_j=\sup_{\varepsilon,\tau,g}\|\psi(\tau+4^j)\|_2
 \le e^{-3\kappa M^2/4}v_{j-1}+C_M K(2^j),\qquad j\ge1 .
\end{equation}
Choose \(M\) so that \(2^{(k+1)a+\beta a}e^{-3\kappa M^2/4}\le1/2\). Then \(w_jv_j\le\tfrac12 w_{j-1}v_{j-1}+C_Mw_jK(2^j)\). Since \(v_0\le\|\psi_{\rm in}\|_2\), iteration and \eqref{mixed-K} imply
\begin{equation}\label{potential-sum}
 \sum_{j\ge0}(w_j v_j)^r\le C .
\end{equation}

For \(s=1+t-\tau\) put
\begin{equation}\label{split-radius}
 R(s)=\max\Big\{1,\ s^{a/2}[\log(e+s)]^{-\frac{2\beta}{2k+2+\theta}}\Big\}.
\end{equation}
If \(t-\tau\in I_j\), then \(R(s)^{k+1}[\log(e+s)]^\beta\asymp w_j\). Thus \eqref{fluxbalance} and \eqref{potential-sum} give
\begin{equation}\label{fluxdecay}
 \|\psi(t)\|_2\le v_j\le C w_j^{-1}
 \asymp R(s)^{-(k+1)}[\log(e+s)]^{-\beta}.
\end{equation}
The last bound holds for \(0\le t-\tau<4\) by \eqref{initial-potential}.

\subsection{Upper bounds and summability}\label{sec:fixed-rates}
Let \(y=(u-U_g^\varepsilon,b)\). For \(K\ge1\) and \(0\le\sigma\le k\), the relation \(b=\nabla^\perp\psi\) and Plancherel's identity give
\begin{equation}\label{field-split}
 \|b(t)\|_2\le K\|\psi(t)\|_2+K^{-\sigma}\|(I-J_K)y(t)\|_{X^\sigma}.
\end{equation}
Combining \eqref{field-split} with \eqref{tracking-L2} and the monotonicity of \(\|\psi(t)\|_2\) in \eqref{fluxbalance} gives
\begin{equation}\label{tracking-split}
 \begin{aligned}
 \|y(\tau+T)\|_{X^\sigma}
 &\le \langle K\rangle^\sigma\|y(\tau+T)\|_{X^0}
      +\|(I-J_K)y(\tau+T)\|_{X^\sigma}\\
 &\le CK^\sigma\big(e^{-\alpha T/2}+K\|\psi(\tau+T/2)\|_2\big)\\
 &\quad+C\sup_{T/2\le v\le T}\|(I-J_K)y(\tau+v)\|_{X^\sigma}.
 \end{aligned}
\end{equation}
For the last term we use
\begin{equation}\label{tracking-frequency}
 \|(I-J_K)y(t)\|_{X^\sigma}
 \le K^{\sigma-k}[\log(e+K)]^{-\beta}\|(I-J_K)L_\beta y(t)\|_{X^k}.
\end{equation}
For \(s=1+T\), \eqref{split-radius} gives
\[
 R(s)^{\sigma-k}[\log(e+R(s))]^{-\beta}\asymp\mathcal R_{\sigma,\beta}(T),
 \qquad R(1+T/2)\asymp R(s).
\]
Taking \(K=R(s)\) in \eqref{tracking-split}--\eqref{tracking-frequency} and using \eqref{fluxdecay}, \eqref{weighted-bound} and \eqref{weighted-complete} proves \eqref{sharpupper}.

If \(L_\beta\mathcal B\) satisfies \eqref{initial-tail}, the weighted estimate \eqref{delayed-tail} with \(h=1\) and \eqref{weighted-complete} with the extra weight \eqref{tail-weight} for \(L_\beta\Lambda_1^{-1}f\) give
\[
 \lim_{K\to\infty}\sup_{T\ge1,\,\varepsilon,\tau,g,z_{\rm in}}
 \|(I-J_K)L_\beta y(\tau+T)\|_{X^k}=0 .
\]
Take \(K=\lambda R(1+T)\) in \eqref{tracking-split}--\eqref{tracking-frequency}, with \(0<\lambda<1\) fixed and \(T\) sufficiently large. By \eqref{fluxdecay},
\[
 \limsup_{T\to\infty}\sup_{z_{\rm in}\in\mathcal B}\mathcal E_\sigma(T;z_{\rm in})
 \le C\lambda^{\sigma+1}.
\]
Letting \(\lambda\downarrow0\) proves the uniform little-\(o\) estimate in Theorem~\ref{rates}\textup{(iii)}, which applies in particular to every singleton.

\medskip\noindent\emph{Simultaneous bounds at all Sobolev orders.}
Write \(\Delta_0=J_2\), \(\Delta_n=J_{2^{n+1}}-J_{2^n}\) for \(n\ge1\). For the tracking error \(y=(u-U_g^\varepsilon,b)\) define \(e_n\ge0\) by the supremum below. We have
\begin{equation}\label{annular-estimate}
 \begin{aligned}
 e_n^2&:=\sup_{\varepsilon,\tau,g,\,t\ge\tau}\|\Delta_nL_\beta y(t)\|_{X^k}^2\\
 &\le C\sum_{m\ge0}2^{-2|n-m|}
 \big(\|\Delta_m L_\beta z_{\rm in}\|_{X^k}^2+
      \|\Delta_m L_\beta\Lambda_1^{-1} f\|_{L^2(\R;H^k)}^2\big).
 \end{aligned}
\end{equation}
Summation in \(n\) gives
\begin{equation}\label{annular-sum}
 \sum_{n\ge0} e_n^2
 \le C\big(\|L_\beta z_{\rm in}\|_{X^k}^2+
                     \|L_\beta\Lambda_1^{-1} f\|_{L^2(\R;H^k)}^2\big).
\end{equation}
To prove \eqref{annular-estimate}, multiply \(A_{2^n}(\xi)\) in \eqref{annular-symbol} by \([\log(e+\langle\xi\rangle)]^\beta\). The radial profile in \(\langle\xi\rangle\) is increasing and its logarithmic derivative is bounded by \((k+1+\beta)/\langle\xi\rangle\). Hence \eqref{weighted-bound} holds uniformly in \(n\) for this multiplier, also for the approximations of \(U_g^\varepsilon\) with zero initial velocity at time \(-l\) in Section~\ref{sec:response}. On the Fourier support of \(\Delta_m\),
\[
 \frac{A_{2^n}(\xi)}{\langle\xi\rangle^k}
  =\frac{2^n\langle\xi\rangle}{4^n+\langle\xi\rangle^2}\asymp 2^{-|n-m|}.
\]
In particular, the ratio on the left is bounded below by a positive constant on the support of \(\Delta_n\). The force term on each band is bounded uniformly in \(g\) by integration over \(\R\), since \(g\) is a time translate of \(f\) or zero. Passing to the limit \(l\to\infty\) and using Plancherel's identity proves \eqref{annular-estimate}.

For \(j\ge1\) set
\begin{equation}\label{potential-weights}
 \mathfrak b_j=\sum_{i\ge1}2^{-|i-j|/4}
                   \big[(w_i v_{i-1})^r+2^{-i}\big],\qquad
 x_j=aj-\frac{2\beta}{2k+2+\theta}\log_2(1+j)-a\log_2 \mathfrak b_j .
\end{equation}
By \eqref{potential-sum}, \(\sum_j \mathfrak b_j\le C\). Also \(\mathfrak b_j\ge 2^{-1-(j-1)/4}\) and
\(|\log_2(\mathfrak b_{j+1}/\mathfrak b_j)|\le1/4\). Thus for a uniform \(j_0\) and all \(j\ge j_0\),
\begin{equation}\label{scale-spacing}
 x_j\asymp j,\qquad a/2\le x_{j+1}-x_j\le 2a,\qquad x_j\ge1.
\end{equation}
For \(T\in I_j\), \eqref{fluxbalance} gives \(\|\psi(\tau+T/2)\|_2\le v_{j-1}\). Taking \(K=2^{x_j}\) in \eqref{tracking-split}, we obtain for \(j\ge j_0\) and \(0\le\sigma\le k\),
\begin{equation}\label{two-scales}
 \begin{aligned}
 \|y(\tau+T)\|_{X^\sigma}^2
 &\le C 2^{2\sigma x_j}\big(e^{-\alpha T}+2^{2x_j}v_{j-1}^2\big)
     + C\sup_{t\ge\tau}\|(I-J_{2^{x_j}})y(t)\|_{X^\sigma}^2\\
 &\le C\,2^{2(\sigma+1)x_j}w_j^{-2}\mathfrak b_j^{2/r}
   +C\sum_{n+1>x_j}2^{-2(k-\sigma)n}(1+n)^{-2\beta} e_n^2 .
 \end{aligned}
\end{equation}
By \eqref{potential-weights}, \(v_{j-1}\le w_j^{-1}\mathfrak b_j^{1/r}\). The lower bound \(\mathfrak b_j\ge 2^{-1-(j-1)/4}\) absorbs the exponential term in \eqref{two-scales}. Substituting \(x_j\) from \eqref{potential-weights} gives
\[
 \begin{aligned}
 2^{(\sigma+1)x_j}w_j^{-1}\mathfrak b_j^{1/r}
     &\asymp\mathcal R_{\sigma,\beta}(4^j)\mathfrak b_j^{1/q_\sigma},\\
 2^{-(k-\sigma)x_j}(1+j)^{-\beta}
     &\asymp\mathcal R_{\sigma,\beta}(4^j)\mathfrak b_j^{1/q_\sigma-1/2}.
 \end{aligned}
\]
Group the indices in \eqref{two-scales} according to \(x_i<n+1\le x_{i+1}\), \(i\ge j\), and set
\[
 H_i=\mathfrak b_i+\sum_{x_i<n+1\le x_{i+1}}e_n^2\quad(i\ge j_0),
 \qquad H_i=1\quad(1\le i<j_0).
\]
Since \(2/q_\sigma\ge1\), the contribution of each group is bounded by
\(C\mathcal R_{\sigma,\beta}(4^i)^2 H_i^{2/q_\sigma}\).
By \eqref{annular-sum} and \eqref{potential-sum}, \(\sum_i H_i\le C\). Taking \(h_i=H_i/\sum_l H_l\) gives \eqref{common-upper} for \(j\ge j_0\). For \(1\le j<j_0\) use \eqref{sharpupper} and the term \(i=j\) in \eqref{common-upper}.

\subsection{Matching lower bounds at zero force}\label{sec:sharpness}
To prove \eqref{common-lower} simultaneously for \(0\le\sigma\le k\), set \(f=0\), \(u_{\rm in}=0\) and \(\tau=0\). Fix \(h_i\ge0\) with \(\sum_i h_i\le1\). With \(a=\theta/(2k+2+\theta)\) and \(1/r=1/2+(k+1)a\), choose the exponent in the definition of \(\widetilde h_i\) in Theorem~\ref{rates}\textup{(iv)} so that
\[
 0<\lambda<\min\{a/4,r-1,1-r/2\}.
\]
Then \(\sum_i \widetilde h_i\le C_\lambda\), \(\widetilde h_i\ge h_i\),
\(\widetilde h_i\ge 2^{-1-\lambda(i-1)}\), and \(|\log_2(\widetilde h_{i+1}/\widetilde h_i)|\le\lambda\).
For a small constant \(\delta_0>0\) let
\begin{equation}\label{packet-parameters}
 L_i=2^{i+1},\qquad
 N_i=2^{ai}(1+i)^{-2\beta/(2k+2+\theta)}\widetilde h_i^{-a},\qquad
 d_i=\delta_0(1+i)^{-\beta}\widetilde h_i^{1/2}.
\end{equation}
The ratio bound for \(\widetilde h_{i+1}/\widetilde h_i\) gives \eqref{scale-spacing} with \(x_i=\log_2N_i\) for \(i\ge i_0\), where \(i_0\) is independent of \(h\).

\medskip\noindent\emph{The initial field.}
Choose nonzero real functions \(G,H\in C_c^\infty(\R)\), with \(H\) odd and supported in \(2^{-a/2}<|x_2|<1\). Define
\begin{equation}\label{vertical-layers}
 \begin{aligned}
 \psi_i(x)&=d_i L_i^{-1/2}N_i^{-k-1/2}
                G(x_1/L_i)H^{(2\lceil k\rceil)}(N_ix_2),\\
 \psi_{\rm in}&=\sum_{i\ge i_0}\psi_i,\qquad
 b_{\rm in}=\sum_{i\ge i_0}\nabla^\perp\psi_i .
 \end{aligned}
\end{equation}
The supports in the vertical variable are disjoint since \(N_{i+1}/N_i\ge2^{a/2}\). By dilation in both variables and \eqref{packet-parameters},
\begin{equation}\label{packet-size}
 \begin{aligned}
 \|\psi_i\|_p&\asymp d_i L_i^{\theta/2}N_i^{-k-1-\theta/2}\asymp\delta_0 \widetilde h_i^{1/p},\\
 \|\psi_i\|_2&\asymp d_i N_i^{-k-1}
   \asymp\delta_0\,2^{-(k+1)ai}(1+i)^{-\beta a} \widetilde h_i^{1/r},\\
 d_i N_i^{\sigma-k}&\asymp\delta_0\mathcal R_{\sigma,\beta}(4^i)\widetilde h_i^{1/q_\sigma}.
 \end{aligned}
\end{equation}
In particular \(\|\psi_{\rm in}\|_p^p\le C\delta_0^p\).
For \(x_i=\log_2N_i\) and the projections in \eqref{annular-estimate},
\begin{equation}\label{packet-bands}
 \|\Delta_n L_\beta\nabla^\perp\psi_i\|_{H^k}
 \le C\delta_0 \widetilde h_i^{1/2}\,2^{-|n-x_i|/2}.
\end{equation}
Indeed, \(\|\nabla^\perp\psi_i\|_{H^s}\le C d_i N_i^{s-k}\) for \(s=0,k+1\) by dilation and interpolation. On the \(n\)-th annulus the smaller of these bounds, after weighting, gives
\[
 C d_i(1+n)^\beta\min\{2^{k(n-x_i)},2^{x_i-n}\}
 \le C\delta_0\widetilde h_i^{1/2}\,2^{-|n-x_i|/2}.
\]
By \eqref{scale-spacing}, the matrix \((2^{-|n-x_i|/2})_{n,i}\) has bounded row and column sums. Schur's test gives, for each finite \(S\subset\{i\ge i_0\}\),
\[
 \left\|L_\beta\sum_{i\in S}\nabla^\perp\psi_i\right\|_{H^k}^2
 \le C\delta_0^2\sum_{i\in S} \widetilde h_i.
\]
Thus the series for \(L_\beta b_{\rm in}\) converges in \(H^k\), and \eqref{vertical-layers} gives \(b_{\rm in}=\nabla^\perp\psi_{\rm in}\) in distributions. Choose \(\delta_0\) sufficiently small for \eqref{datasmall}, uniformly in \(h\).

\medskip\noindent\emph{Persistence of each layer.}
For \(0\le t\le T\le L_i^2\) set \(W_i(t)=e^{\kappa(T-t)\partial_1^2}\psi_i\). Since horizontal diffusion preserves vertical supports, Plancherel's identity in \(x_1\) gives
\begin{equation}\label{heat-pairing}
 (\psi_{\rm in},W_i(0))=(\psi_i,W_i(0))
 \ge \frac{(G,e^{\kappa\partial_1^2}G)}{\|G\|_2^2}\,\|\psi_i\|_2^2 .
\end{equation}
The coefficient on the right is positive. Testing \eqref{fluxbalance} against \(W_i\) gives
\[
 (\psi(T),\psi_i)-(\psi_{\rm in},W_i(0))
                 =\int_0^T(\psi,u\cdot\nabla W_i)\,dt .
\]
To estimate the vertical transport, let \(S=\operatorname{diag}(1,-1)\).
Oddness in \eqref{vertical-layers} gives \(S b_{\rm in}(Sx)=b_{\rm in}(x)\).
By invariance of \eqref{sys} under \((u,b,\pi)(x)\mapsto(Su(Sx),Sb(Sx),\pi(Sx))\)
and uniqueness in Theorem~\ref{positive}, \(u_2(t,x_1,0)=0\) in the trace sense. Hence
\[
 V(t,x)=\int_0^{x_2}u_1(t,x_1,y)\,dy,\qquad u_2=-\partial_1 V.
\]
On \(\Omega_i=\{|x_2|\le N_i^{-1}\}\), the one-dimensional Sobolev and Poincar\'e inequalities give
\[
 \|w\|_{L^2(\Omega_i)}\le C N_i^{-1/2}\|w\|_{L^2_{x_1}H^1_{x_2}},\qquad
 N_i\|V\|_{L^2(\Omega_i)}\le C\|u_1\|_{L^2(\Omega_i)}.
\]
By \eqref{global}, \eqref{fluxbalance} and \(\partial_2\psi=-b_1\),
\[
 \|u\|_{L^2_tL^2(\Omega_i)}
 +\|\psi\|_{L^\infty_tL^2(\Omega_i)}
 +\|\partial_1\psi\|_{L^2_tL^2(\Omega_i)}
 \le C N_i^{-1/2}.
\]
For \(l,s\in\{0,1\}\), \(L^\infty\) contractivity gives
\(\|\partial_1^l\partial_2^s W_i\|_\infty\le C L_i^{-1/2-l}N_i^{1/2+s}\|\psi_i\|_2\).
Integrating by parts in \(x_1\) gives
\[
 (\psi,u\cdot\nabla W_i)
 =(\psi,u_1\partial_1W_i)+(\partial_1\psi,V\partial_2W_i)+(\psi,V\partial_1\partial_2W_i).
\]
Since \(\operatorname{supp} W_i\subset\Omega_i\), Cauchy--Schwarz gives, for \(T\le L_i^2\),
\begin{equation}\label{layer-transport}
 \left|\int_0^T(\psi,u\cdot\nabla W_i)\,dt\right|
 \le C (L_iN_i)^{-1/2}(1+T^{1/2}/L_i)\|\psi_i\|_2 .
\end{equation}
Since \(N_i\ge1\) and \(\lambda<r-1\), \eqref{packet-size} implies
\[
 (L_iN_i)^{1/2}\|\psi_i\|_2
 \ge c\delta_0\,2^{[1-(1+\lambda)/r]i}(1+i)^{-\beta a}\longrightarrow\infty
\]
uniformly in \(h\). Thus \eqref{heat-pairing} and \eqref{layer-transport} give, for some \(i_1\ge i_0\) independent of \(h\),
\begin{equation}\label{layer-correlation}
 (\psi(T),\psi_i)\ge c\|\psi_i\|_2^2
 \qquad(i\ge i_1,\ 0\le T\le L_i^2,\ 0\le\varepsilon\le1).
\end{equation}

\medskip\noindent\emph{Summation at all orders.}
For \(m=\lceil k\rceil\) set
\[
 \Phi_i=d_i L_i^{-1/2}N_i^{-k-3/2}G(x_1/L_i)H^{(2m-1)}(N_ix_2),\qquad
 \phi_i=N_i^{1+\sigma}\Phi_i/\|\psi_i\|_2 .
\]
Then \(\partial_2\Phi_i=\psi_i\) and, uniformly in \(0\le\sigma\le k\),
\begin{equation}\label{dual-sum}
 \sum_{i\ge i_0}|(v,\phi_i)|^2\le C\|v\|_{H^\sigma}^2 .
\end{equation}
Indeed, for \(l=0,m\), the \(l\)-fold vertical primitive of \(N_i\Phi_i/\|\psi_i\|_2\) has \(L^2\) norm \(C_lN_i^{-l}\) and is supported in \(2^{-a/2}<N_i|x_2|<1\), since \(2m-1\ge m\). Integration by parts on these disjoint strips gives
\[
 \sum_{i\ge i_0} N_i^{2l}\left|\left(v,\frac{N_i\Phi_i}{\|\psi_i\|_2}\right)\right|^2
 \le C\|\partial_2^l v\|_2^2,\qquad l=0,m .
\]
Interpolation between \(H^0,H^m\) and the two weighted \(\ell^2\) spaces gives \eqref{dual-sum}. The proof also applies to vertical translates with disjoint strips.
For \(T\in I_j\) and \(i\ge j\ge i_1\), \(T\le L_i^2\). By \(b_1=-\partial_2\psi\) and \eqref{layer-correlation},
\[
 (b_1(T),\phi_i)=N_i^{1+\sigma}\frac{(\psi(T),\psi_i)}{\|\psi_i\|_2}
       \ge c N_i^{1+\sigma}\|\psi_i\|_2.
\]
Hence \eqref{dual-sum} and \eqref{packet-size} give the lower bound in \eqref{common-lower},
\[
 \|b^\varepsilon(T)\|_{H^\sigma}^2
 \ge c\sum_{i\ge j}d_i^2N_i^{2(\sigma-k)}
 \ge c\delta_0^2\sum_{i\ge j}\mathcal R_{\sigma,\beta}(4^i)^2 \widetilde h_i^{2/q_\sigma}.
\]

\medskip\noindent\emph{Upper bound for the superposition of layers.}
We include the perturbations needed in Section~\ref{sec:prescribed}. Allow vertical translations preserving disjointness of the strips, a fixed addition \(\psi_c\in C_c^\infty(\R^2)\) to the potential, and initial velocity \(v\) and force \(f\) satisfying \eqref{datasmall} and \eqref{weighted-data} with the resulting magnetic field. In \eqref{packet-parameters} we may replace \(\widetilde h_i\) by \(H_i\ge\widetilde h_i\) with \(\sum_i H_i\le C\) and \(|\log_2(H_{i+1}/H_i)|\le\lambda\) for \(i\ge i_0\). Then \eqref{scale-spacing}, \eqref{packet-size} and \eqref{packet-bands} hold with \(H_i\) in place of \(\widetilde h_i\).

Write \(w_j=2^{(k+1)aj}(1+j)^{\beta a}\). We claim that the quantities in \eqref{potential-K} and \eqref{potential-recursion} satisfy
\begin{equation}\label{realization-potential}
 w_j K(2^j)+w_j v_{j-1}\le C H_j^{1/r}\qquad(j\ge1).
\end{equation}
If \(F_0\le U+V\) with \(U,V\ge0\), then \(F_0^*(2s)\le U^*(s)+V^*(s)\), \(U^*(s)\le\|U\|_1/s\) and Cauchy--Schwarz give
\[
 K(L)\le C L^{-1/2}(1+\|U\|_1)+C\|V\|_2.
\]
Take \(U\) to be the sum of the vertical \(L^2\) norms of \(\psi_c\) and the layers \(i<j\), and \(V\) the corresponding sum over \(i\ge j\). Since the horizontal support of \(\psi_i\) has length at most \(C2^i\), \eqref{packet-size} gives
\[
 \begin{aligned}
 w_j K(2^j)&\le C w_j\left(2^{-j/2}+\sum_{i<j}2^{(i-j)/2}\|\psi_i\|_2
                                    +\sum_{i\ge j}\|\psi_i\|_2\right)\\
 &\le C H_j^{1/r}
 \left[\sum_{l\ge0}(1+l)^{\beta a}2^{-l(1-1/r-\lambda/r)}
                  +\sum_{l\ge0}2^{-l(1/r-1/2-\lambda/r)}\right].
 \end{aligned}
\]
Both series converge by the choice of \(\lambda\). For \(j>i_0\), \eqref{potential-recursion} with \(M\) as in \eqref{potential-sum} yields
\[
 \frac{w_jv_j}{H_j^{1/r}}\le
 2^{\lambda/r-1}\frac{w_{j-1}v_{j-1}}{H_{j-1}^{1/r}}+C.
\]
Iteration proves \eqref{realization-potential} since \(2^{\lambda/r-1}<1\) and \(w_j/w_{j-1}\) is bounded.

For the contribution of \(v,f\), write
\[
 P_m=\|\Delta_m L_\beta v\|_{H^k}^2+
        \|\Delta_m L_\beta\Lambda_1^{-1}f\|_{L^2(\R;H^k)}^2 .
\]
Since \(\sum_m2^{2m}\|\Delta_mL_\beta\nabla^\perp\psi_c\|_{H^k}^2<\infty\), \eqref{annular-estimate} and \eqref{packet-bands} give
\[
 e_n\le C\left(\sum_{m\ge0}2^{-2|n-m|}P_m\right)^{1/2}
          +C_{\psi_c}2^{-n}
          +C\sum_{l\ge i_0}2^{-|n-x_l|/2}H_l^{1/2}.
\]
For \(x_i<n+1\le x_{i+1}\), \eqref{scale-spacing} bounds the last sum by
\(C H_i^{1/2}\sum_{l\ge i_0}2^{-(a/4-\lambda/2)|l-i|}\).
Since \(H_i\ge 2^{-1-\lambda(i-1)}\), \(2^{-2n}\le C H_i\). Thus
\begin{equation}\label{band-realization}
 \sum_{x_i<n+1\le x_{i+1}}e_n^2
 \le C H_i+C\sum_{m\ge0}2^{-2|x_i-m|}P_m .
\end{equation}
For \(v=f=0\), \(\psi_c=0\) and \(H_i=\widetilde h_i\), take \(2^{x_j}=N_j\) in \eqref{two-scales}. Since \(U_0^\varepsilon=0\), \eqref{realization-potential} and \eqref{band-realization} yield, for \(T\in I_j\),
\[
 \begin{aligned}
 \|z^\varepsilon(T)\|_{X^\sigma}^2
 &\le C N_j^{2(\sigma+1)}w_j^{-2}\widetilde h_j^{2/r}
     +C\sum_{i\ge j}N_i^{-2(k-\sigma)}(1+i)^{-2\beta}\widetilde h_i\\
 &\le C\sum_{i\ge j}\mathcal R_{\sigma,\beta}(4^i)^2\widetilde h_i^{2/q_\sigma}.
 \end{aligned}
\]
The last inequality follows from \eqref{packet-parameters} and \eqref{packet-size}, proving \eqref{common-lower}. If \(h_i>0\) and \(h_{i+1}/h_i\to1\), then
\(h_l/h_i\le C_h2^{\lambda|i-l|/2}\) and \(2^{-l}\le C_h h_l\). Summing the geometric series in the definition of \(\widetilde h_i\) gives \(\widetilde h_i\asymp_h h_i\).

\medskip\noindent\emph{Optimality for families and for a single field.}
Retain only the term \(i=j\) in \eqref{vertical-layers} and take \(\widetilde h_j=1\) in \eqref{packet-parameters}. The resulting fields are smooth and compactly supported. By \eqref{packet-size}, \eqref{layer-correlation} and \eqref{dual-sum}, for all large \(j\) and every \(T\in I_j\),
\[
 \inf_\varepsilon\|b^\varepsilon(T)\|_{H^\sigma}
 \ge c d_j N_j^{\sigma-k}\ge c'\mathcal R_{\sigma,\beta}(T).
\]
Taking the supremum over the initial fields yields \eqref{sharplower}. If \(\beta=0\), fix \(\varepsilon\) and evaluate the solution with the \(j\)-th initial field at \(T=4^j\). By \eqref{sharpupper} the \(X^0\) norms tend to zero, while the \(X^k\) norms stay bounded away from zero. Attraction by a compact set in \(X^k\) would give a subsequence converging to zero in \(X^k\).

For \eqref{single-slow}, choose strictly increasing \(j_l\) with \(m(4^{j_l})\le 2^{-2l}\). Set \(h_{j_l}=2^{-l}\) and all other entries equal to zero. Then \eqref{common-lower} gives
\[
 \inf_{0\le\varepsilon\le1}\frac{\|b^\varepsilon(4^{j_l})\|_{H^\sigma}}
      {m(4^{j_l})\mathcal R_{\sigma,\beta}(4^{j_l})}
 \ge c\,2^{(2-1/q_\sigma)l}\longrightarrow\infty
\]
uniformly in \(0\le\sigma\le k\).

\medskip\noindent\emph{Persistent lower bounds.}
Fix \(0<d<k\). For \(i\ge j\), \(T\in I_j\) and \(0\le\sigma\le k-d\), both \eqref{rate-profile} and \eqref{horizontal-profile} give
\(\mathcal R_{\sigma,\beta}(4^i)/\mathcal R_{\sigma,\beta}(T)\le C2^{-ad(i-j)}\)
with \(a=\theta/(2k+2+\theta)\) and \(a=(1/r-1/2)/(k+1)\), respectively. Since \(1\le q_\sigma\le2\), subadditivity in \eqref{common-upper} yields
\begin{equation}\label{persistent-uniform}
 \sum_{j\ge1}\sup_{\substack{T\in I_j\\0\le\sigma\le k-d}}
         \mathcal E_\sigma(T;z_{\rm in})^{q_\sigma}
 \le C\sum_{j\ge1}\sum_{i\ge j}2^{-ad(i-j)}h_i\le C_d .
\end{equation}
This proves necessity of \eqref{persistent-sub} for every \(\sigma<k\). Conversely, normalize \(h_j\propto(\sup_{T\in I_j}m(T))^{q_\sigma}\) to have sum one. Since \(\widetilde h_j\ge h_j\), the term \(i=j\) in \eqref{common-lower} gives \eqref{persistent-lower}.

At order \(k\), \(q_k=2\). For \(\beta>0\), \eqref{common-upper} gives
\begin{equation}\label{top-summability}
 \begin{aligned}
 \sum_{l\ge1}\sup_{4^{2^l}\le T\le4^{2^{l+1}}}\mathcal E_k(T;z_{\rm in})^2
 &\le C\sum_{l\ge1}2^{2\beta l}\sum_{i\ge2^l}(1+i)^{-2\beta}h_i\\
 &\le C_\beta\sum_i h_i .
 \end{aligned}
\end{equation}
Conversely, under \eqref{persistent-top} with \(\beta>0\), choose \(h_{2^{l+1}}\) proportional to \(\sup_{4^{2^l}\le T\le 4^{2^{l+1}}}m(T)^2\), set the remaining entries to zero and normalize the sum to one. On \([4^{2^l},4^{2^{l+1}}]\), \(\mathcal R_{k,\beta}(4^{2^{l+1}})\asymp\mathcal R_{k,\beta}(T)\), so the term \(i=2^{l+1}\) in \eqref{common-lower} gives \eqref{persistent-lower}.
Finally, for \(\beta=0\), \eqref{common-upper} gives
\(\sup_{T\in I_j}\mathcal E_k(T;z_{\rm in})^2\le C\sum_{i\ge j}h_i\to0\).
If \(m(T)\to0\), put \(M_j=\sup_{T\ge4^j}m(T)\) and
\(h_j=(M_j^2-M_{j+1}^2)/M_1^2\). Then
\(\sum_{i\ge j}h_i=M_j^2/M_1^2\), proving the last case of \eqref{persistent-top} by \eqref{common-lower}.

\subsection{Horizontal integrability and the endpoint case}\label{sec:mixed}
Assume \eqref{horizontal-potential} and put \(a=(1/r-1/2)/(k+1)\). With \(1/r+1/r'=1\), Hausdorff--Young in \(x_1\), Plancherel in \(x_2\) and Minkowski's inequality give
\[
 \|\widehat\psi_{\rm in}\|_{L^{r'}_{\xi_1}L^2_{\xi_2}}
 \le C\|\psi_{\rm in}\|_{L^r_{x_1}L^2_{x_2}},\qquad
 \|\psi_{\rm in}\|_2
 \le C\|\psi_{\rm in}\|_{L^r_{x_1}L^2_{x_2}}+\|b_{\rm in}\|_2 .
\]
For the second bound split at \(|\xi_1|=1\) and use \(\partial_1\psi_{\rm in}=b_{2,{\rm in}}\) on \(|\xi_1|>1\). Thus the potential equation and energy identity in \eqref{fluxbalance} hold. The proofs of \eqref{mixed-truncation} and \eqref{mixed-strip} in Section~\ref{sec:magnetic-upper} use only these two identities and \eqref{global}.

\medskip\noindent\emph{Upper estimates.}
Let \(w_j=2^{(1/r-1/2)j}\). For \(1<r<2\), \(\sum_{j\ge0}2^j F_0^*(2^j)^r\le2\|F_0\|_r^r\). Applying \eqref{mixed-K} without the polynomial factor and iterating \eqref{potential-recursion} gives \eqref{potential-sum} with this \(w_j\). For \(r=1\), \eqref{potential-K} and \(F_0^*(v)\le\|F_0\|_1/v\) give \(K(L)\le CL^{-1/2}(1+\|F_0\|_1)\), hence \(\sup_j2^{j/2}v_j\le C\). In both cases \eqref{fluxbalance} implies
\[
 \|\psi(\tau+T)\|_2\le C(1+T)^{-(1/r-1/2)/2}.
\]
Take \(R=(1+T)^{a/2}[\log(e+T)]^{-\beta/(k+1)}\) for large \(T\). Then
\[
 R^{k+1}[\log(e+R)]^\beta\,\|\psi(\tau+T/2)\|_2\le C,\qquad
 R^{\sigma-k}[\log(e+R)]^{-\beta}\asymp\mathcal R_{\sigma,\beta}(T).
\]
Thus \eqref{tracking-split}--\eqref{tracking-frequency} give \eqref{sharpupper} for \(K=R\). For \(K=\lambda R\), the same estimates and \eqref{delayed-tail} give the uniform little-\(o\) bound of Theorem~\ref{rates}\textup{(iii)} under \eqref{initial-tail} for \(L_\beta\mathcal B\), by letting \(T\to\infty\) and then \(\lambda\downarrow0\) as in Section~\ref{sec:fixed-rates}.

For \(1<r<2\), define \(\mathfrak b_j\) by \eqref{potential-weights} with \(w_j=2^{(1/r-1/2)j}\), and put
\[
 x_j=aj-\frac{\beta}{k+1}\log_2(1+j)-a\log_2 \mathfrak b_j .
\]
As in \eqref{potential-weights}, \eqref{scale-spacing} holds and
\[
 2^{(\sigma+1)x_j}w_j^{-1}\mathfrak b_j^{1/r}
 \asymp 2^{-(k-\sigma)x_j}(1+j)^{-\beta}\mathfrak b_j^{1/2}
 \asymp\mathcal R_{\sigma,\beta}(4^j)\mathfrak b_j^{1/q_\sigma}.
\]
Grouping the annuli in \eqref{two-scales} by \(x_i<n+1\le x_{i+1}\) and using \eqref{annular-sum} proves \eqref{common-upper} for \(1<r<2\).

\medskip\noindent\emph{Initial layers for the mixed norm.}
Use \eqref{vertical-layers}, now with
\begin{equation}\label{horizontal-layers}
 L_i=2^{i+1},\qquad
 N_i=2^{ai}(1+i)^{-\beta/(k+1)}\widetilde h_i^{-a},\qquad
 d_i=\delta_0(1+i)^{-\beta}\widetilde h_i^{1/2}.
\end{equation}
For \(1<r<2\) take \(0<\lambda<\min\{a/4,r-1,1-r/2\}\). At \(r=1\) take \(0<\lambda<a/16\). Direct substitution gives
\[
 \|\psi_i\|_2\asymp\delta_0\,2^{-(1/r-1/2)i}\widetilde h_i^{1/r},
 \qquad d_i N_i^{\sigma-k}\asymp
         \delta_0\,\mathcal R_{\sigma,\beta}(4^i)\widetilde h_i^{1/q_\sigma}.
\]
The frequency spacing \eqref{scale-spacing} and the bound \eqref{packet-bands} remain valid.
By disjointness in \(x_2\), subadditivity of \(s^{r/2}\) and H\"older's inequality on the horizontal supports,
\begin{equation}\label{layer-mixed}
 \|\psi_{\rm in}\|_{L^r_{x_1}L^2_{x_2}}^r
 \le\sum_{i\ge i_0}\|\psi_i\|_{L^r_{x_1}L^2_{x_2}}^r
 \le C\sum_{i\ge i_0}2^{(1-r/2)i}\|\psi_i\|_2^r
 \le C\delta_0^r\sum_{i\ge i_0}\widetilde h_i.
\end{equation}
For every \(1\le r<2\),
\[
 (L_iN_i)^{1/2}\|\psi_i\|_2
 \ge c\delta_0\,2^{[1-(1+\lambda)/r+a/2]i}(1+i)^{-\beta/(2k+2)}
 \longrightarrow\infty .
\]
The exponent is positive also at \(r=1\), since then \(\lambda<a/16\). By \eqref{heat-pairing} and \eqref{layer-transport} we obtain \eqref{layer-correlation}, so \eqref{dual-sum} gives the lower bound in \eqref{common-lower}. Keeping only \(i=j\) with \(\widetilde h_j=1\) proves \eqref{sharplower}.

For \(1<r<2\), the proof of \eqref{realization-potential} applies with \(w_j=2^{(1/r-1/2)j}\) and no polynomial weight. Substitution in \eqref{two-scales} with \eqref{horizontal-layers} and \eqref{band-realization} proves the upper bound in \eqref{common-lower}. Since \(1\le q_\sigma\le2\) and \(\mathcal R_{k,\beta}(4^j)\asymp(1+j)^{-\beta}\), the proofs of \eqref{single-slow}, \eqref{persistent-sub} and \eqref{persistent-top} in Section~\ref{sec:sharpness} apply once the two bounds \eqref{common-upper} and \eqref{common-lower} hold. At \(r=1\), the proof of the upper bounds requires an additional estimate for the low horizontal frequencies.

\medskip\noindent\emph{The endpoint \(r=1\).}
Let \(r=1\) and \(a=1/(2k+2)\) in \eqref{horizontal-profile}. The bound
\(\sup_j2^{j/2}v_j\le C\) from \eqref{potential-recursion} does not imply \(\sum_j2^{j/2}v_j<\infty\). To prove \eqref{common-upper} we estimate the potential after localization in the vertical Fourier variable.

\medskip\noindent\emph{Vertical localization.}
Fix \(\nu=1/4\). For \(N\ge1\), let \(M_N\) have symbol
\[
 \chi_N^v(q)=\left(\frac{\langle q\rangle}{(N^2+\langle q\rangle^2)^{1/2}}\right)^\nu,
 \qquad q=\xi_2,\qquad v=M_N\psi .
\]
At fixed \(t,x_1\), let \(\mathcal B_N\) be the bilinear multiplier in \(x_2\) with symbol
\(\tfrac qp\big(\chi_N^v(p+q)-\chi_N^v(q)\big)\)
on input frequencies \(p,q\), extended by continuity at \(p=0\). With the Fourier normalization of the pointwise product, \(ip\widehat u_2(p)=-\partial_1\widehat u_1(p)\) gives
\[
 [M_N,u_2]\partial_2\psi
 =-\partial_1\mathcal B_N(u_1,\psi)+\mathcal B_N(u_1,\partial_1\psi).
\]
Hence \eqref{fluxbalance} yields
\begin{equation}\label{vertical-filter}
 \partial_t v+u\cdot\nabla v-\kappa\partial_1^2 v
   =\partial_1\mathcal B_N(u_1,\psi)
       -\mathcal B_N(u_1,\partial_1\psi)-[M_N,u_1]\partial_1\psi .
\end{equation}
\begin{lemma}[Vertical commutator estimate]\label{lem:vertical}
For \(u_1\in H^1(\R_{x_2})\) and \(w\in L^2(\R_{x_2})\), uniformly in \(N\ge1\),
\begin{equation}\label{vertical-commutator}
 \|\mathcal B_N(u_1,w)\|_{L^2_{x_2}}+\|[M_N,u_1]w\|_{L^2_{x_2}}
 \le C\|u_1\|_{H^1_{x_2}}\|M_N w\|_{L^2_{x_2}} .
\end{equation}
\end{lemma}
\begin{proof}
For \(|p|\le\langle q\rangle/2\), the mean value theorem gives
\(|\chi_N^v(p+q)-\chi_N^v(q)|\le C|p|\chi_N^v(q)/\langle q\rangle\).
Otherwise \(\chi_N^v(p+q)/\chi_N^v(q)\le C(1+|p|/\langle q\rangle)^\nu\). Hence
\[
 (1+|q/p|)|\chi_N^v(p+q)-\chi_N^v(q)|\le C\langle p\rangle^\nu\chi_N^v(q).
\]
Young's inequality and \(\|\langle p\rangle^\nu\widehat u_1(p)\|_1\le C\|u_1\|_{H^1_{x_2}}\) give \eqref{vertical-commutator}.
\end{proof}
One obtains \eqref{vertical-filter} for the solutions of Theorem~\ref{positive} by smooth approximation and Lemma~\ref{lem:vertical}.

Write \(F_N(t,x_1)=\|v(t,x_1,\cdot)\|_{L^2_{x_2}}\). Test \eqref{vertical-filter} with \(v/(F_N^2+\rho^2)^{1/2}\), \(\rho>0\).
The test function has \(L^2_{x_2}\) norm at most one, and
\[
 \left\|\partial_1\left(\frac{v}{\sqrt{F_N^2+\rho^2}}\right)\right\|_{L^2_{x_2}}
 \le \frac{2\|\partial_1v\|_{L^2_{x_2}}}{\sqrt{F_N^2+\rho^2}}.
\]
Integrating by parts in \(x_1\) and applying \eqref{vertical-commutator}, we bound the term containing \(\partial_1\mathcal B_N(u_1,\psi)\) by \(C\|u\|_{H^1}\|\partial_1v\|_2\). The same bound follows directly from \eqref{vertical-commutator} for \(\mathcal B_N(u_1,\partial_1\psi)\) and \([M_N,u_1]\partial_1\psi\). Estimating transport and diffusion as in \eqref{mixed-truncation} gives
\begin{equation}\label{filter-L1}
 \begin{aligned}
 \int G_\rho(F_N(t))\,dx_1
 &\le\int G_\rho(F_N(\tau))\,dx_1+
       C\int_\tau^t\|u\|_{H^1}\|\partial_1v\|_2\,ds\\
 &\le\int G_\rho(F_N(\tau))\,dx_1+C N^{-\nu}.
 \end{aligned}
\end{equation}
Indeed \(\chi_N^v(q)\le N^{-\nu}\langle q\rangle^\nu\), and by \eqref{global} and \eqref{fluxbalance},
\[
 \int_\tau^\infty\|\partial_1v\|_2^2\,dt
 \le N^{-2\nu}\int_\tau^\infty
            (\|\partial_1\psi\|_2^2+\|\partial_1b_1\|_2^2)\,dt\le C N^{-2\nu}.
\]
Testing \eqref{vertical-filter} against \(v\) and applying \eqref{vertical-commutator}, we bound the source terms by
\[
 C\|u\|_{H^1}\|F_N\|_\infty\|\partial_1v\|_2
 \le \frac{\kappa}2\|\partial_1v\|_2^2+C\|u\|_{H^1}^4\|v\|_2^2 .
\]
Here \(\|F_N\|_\infty^2\le 2\|v\|_2\|\partial_1v\|_2\) by the one-dimensional Sobolev inequality. Consequently, by \eqref{global},
\begin{equation}\label{filter-energy}
 \frac d{dt}\|v\|_2^2+\kappa\|\partial_1v\|_2^2\le C\|u\|_{H^1}^4\|v\|_2^2,\qquad
 \int_\tau^\infty\|u\|_{H^1}^4\,dt\le C .
\end{equation}

\medskip\noindent\emph{Choice of the vertical frequency.}
We choose a summable sequence \(H_j>0\) and frequencies \(N_j=2^{x_j}\) satisfying \eqref{scale-spacing} and
\begin{equation}\label{endpoint-choice}
 \begin{aligned}
 x_j&=aj-\frac\beta{k+1}\log_2(1+j)-a\log_2 H_j,\\
 N_j^{-\nu}+\int G_{2^{-j}H_j}(F_{N_j}(\tau))\,dx_1
 &\le C H_j,\qquad
 \sum_{x_j<n+1\le x_{j+1}} e_n^2\le C H_j .
 \end{aligned}
\end{equation}
Recall the annular bounds \(e_n\) from \eqref{annular-sum}. For \(l\ge0\), choose nested sets of measure \(2^l\) on which \(F_0\) takes its largest values, subdividing level sets if necessary. Let \(E_0\) be the first set and \(E_l\), \(l\ge1\), the successive differences. These sets cover \(\{F_0>0\}\) up to a null set. For \(f_l=\int_{E_l}F_0\),
\[
 \sum_l f_l=\|F_0\|_1,\qquad
 \operatorname*{ess\,sup}_{E_l}F_0\le 2^{2-l}f_{l-1}\quad(l\ge1).
\]
Let \(\Delta_n^v\) denote the dyadic projections in the vertical variable alone. Define
\[
 c_n=2^{(k+1)n}(1+n)^\beta\|\Delta_n^v\psi_{\rm in}\|_2,
 \qquad\sum_{n\ge0} c_n^2\le C
\]
where the sum is bounded by \eqref{weighted-data}, the \(L^2\) bound for \(\psi_{\rm in}\) and \(\partial_2\psi_{\rm in}=-b_{1,{\rm in}}\).
Fix \(s=\nu/(2k+2)\) and \(0<\mu<s/8\). Define
\[
 \mathcal W_j(x)=\sum_{l\ge0}2^{-\mu|j-l|}(f_l+2^{-l})
          +\sum_{n\ge0}2^{-2\mu|x-n|}(c_n^2+e_n^2).
\]
We record the spacing estimate also for Section~\ref{sec:prescribed}. Whenever \(0<a\le1/4\), \(\gamma_0\ge0\) and
\[
 |\log_2\mathcal W_j(x)-\log_2\mathcal W_i(y)|
 \le\mu |j-i|+2\mu|x-y|,\qquad 0<\mu\le1/8 ,
\]
the map \(x\mapsto x+a\log_2\mathcal W_j(x)\) is strictly increasing onto \(\R\). The roots of
\(x_j+a\log_2\mathcal W_j(x_j)=aj-\gamma_0\log_2(1+j)\) therefore satisfy, for large \(j\),
\begin{equation}\label{implicit-spacing}
 \frac a2\le
 \frac{a(1-\mu)-\gamma_0\log_2(1+1/(j+1))}{1+2a\mu}
 \le x_{j+1}-x_j\le\frac{a(1+\mu)}{1-2a\mu}\le 2a .
\end{equation}
Indeed, subtract the two equations and use the logarithmic bound. For the above \(\mathcal W_j\) the bound follows termwise. Take \(\gamma_0=\beta/(k+1)\) and \(H_j=\mathcal W_j(x_j)\). Then \eqref{scale-spacing} holds and \(\sum_j H_j\le C\) by geometric summation. The last inequality in \eqref{endpoint-choice} follows from the terms with \(e_n^2\). Also \(H_j\ge 2^{-\mu j}\) and \(x_j\ge aj-O(\log(1+j))\), so \(N_j^{-\nu}\le C H_j\) since \(\mu<a\nu\).

To estimate the integral in \eqref{endpoint-choice}, first use \(F_{N_j}(\tau)\le F_0\) on \(\bigcup_{l>j}E_l\). Then
\[
 \int_{\bigcup_{l>j}E_l} F_{N_j}(\tau)^2\,dx_1
 \le \sum_{l>j}2^{2-l} f_{l-1} f_l\le C2^{-j}H_j^2 ,
\]
since \(f_l\le 2^{\mu|j-l|}H_j\). For \(l\le j\), Plancherel and Cauchy--Schwarz give
\[
 \int_{E_l}\|\Delta_n^v\psi_{\rm in}(x_1,\cdot)\|_{L^2_{x_2}}\,dx_1
 \le\min\big\{f_l,\ 2^{l/2-(k+1)n}(1+n)^{-\beta} c_n\big\}.
\]
By \(c_n\le 2^{\mu|x_j-n|}H_j^{1/2}\) and
\(2^{-(k+1)x_j}=2^{-j/2}(1+j)^\beta H_j^{1/2}\), the second entry is at most
\[
 C H_j\,2^{-(j-l)/2}
 (1+|x_j-n|)^\beta\,2^{(k+1)(x_j-n)+\mu|x_j-n|}.
\]
Interpolate the two bounds for the integral over \(E_l\) with exponents \(1-s\) and \(s\). On the support of \(\Delta_n^v\), \(\chi_{N_j}^v\le C\min\{1,2^{-\nu(x_j-n)}\}\). Since \(s(k+1)=\nu/2\) and \(\mu<s/8\),
\[
 \int_{E_l}\|M_{N_j}\Delta_n^v\psi_{\rm in}(x_1,\cdot)\|_{L^2_{x_2}}\,dx_1
 \le C H_j\,2^{-s(j-l)/4}(1+|x_j-n|)^{\beta s}2^{-\nu|x_j-n|/4}.
\]
Summing over \(l\le j\) and \(n\ge0\) yields the \(L^1_{x_1}\) bound \(CH_j\) for \(F_{N_j}(\tau)\) on \(\bigcup_{l\le j}E_l\). On \(\bigcup_{l>j}E_l\) use \(G_\rho(v)\le v^2/\rho\) and the \(L^2_{x_1}\) bound with \(\rho=2^{-j}H_j\). This proves \eqref{endpoint-choice}.

\medskip\noindent\emph{Decay of the filtered potential.}
For \(v=M_{N_j}\psi\) and \(\rho=2^{-j}H_j\), \eqref{filter-L1} and \eqref{endpoint-choice} imply
\[
 \int_{F_{N_j}>\rho}F_{N_j}\,dx_1\le C H_j,\qquad
 \int_{F_{N_j}\le\rho}F_{N_j}^2\,dx_1\le C2^{-j}H_j^2.
\]
Applying Plancherel on \(\{F_{N_j}\le\rho\}\) and the \(L^1_{x_1}L^2_{x_2}\) Fourier bound on \(\{F_{N_j}>\rho\}\), as in \eqref{mixed-strip}, we obtain for \(R>0\)
\[
 \int_{|\xi_1|\le R}|\widehat v(t,\xi)|^2\,d\xi
       \le C(R+2^{-j})H_j^2 .
\]
Choose \(\kappa R^2=2/(1+t-\tau)\) and use
\(\|\partial_1v\|_2^2\ge R^2(\|v\|_2^2-C(R+2^{-j})H_j^2)\) in \eqref{filter-energy}. Multiplication by \((1+t-\tau)^2\) and Gronwall's inequality give, for \(S=1+t-\tau\),
\[
 \|v(t)\|_2^2\le C S^{-2}\left[1+H_j^2\int_1^S(s^{1/2}+2^{-j}s)\,ds\right]
 \le C\big[S^{-2}+(S^{-1/2}+2^{-j})H_j^2\big].
\]
For \(|\xi_2|\le N_j\), \(|\xi_2|\le C N_j \chi_{N_j}^v(\xi_2)\).
Hence \(\|J_{N_j} b_1(t)\|_2\le C N_j\|v(t)\|_2\) since \(b_1=-\partial_2\psi\), while \(\int_\tau^\infty\|b_2(t)\|_2^2\,dt\le C\) by \(b_2=\partial_1\psi\) and \eqref{fluxbalance}. For \(T\in I_j\) and \(T/2\le t\le T\), average \eqref{frozen} over initial times in \([\tau+T/4,\tau+T/2]\) and split \(b_1\) at frequency \(N_j\) to obtain
\[
 \begin{aligned}
 \|b(\tau+t)\|_2^2
 &\le \frac CT\int_{T/4}^{T/2}\|b(\tau+\zeta)\|_2^2\,d\zeta\\
 &\le C\left[T^{-1}+N_j^2(4^{-2j}+2^{-j}H_j^2)
          +\sum_{n+1>x_j}2^{-2kn}(1+n)^{-2\beta}e_n^2\right].
 \end{aligned}
\]
By \eqref{endpoint-choice} and \eqref{scale-spacing}, \(H_j\ge cN_j^{-\nu}\ge c'2^{-2a\nu j}\). Since \(2a\nu<1/2\) and \(T\ge4^j\), we have \(T^{-1}+N_j^2 4^{-2j}\le C N_j^2 2^{-j}H_j^2\).
Estimate \eqref{tracking-L2} and the dyadic decomposition in \eqref{two-scales}, with \(y=(u-U_g^\varepsilon,b)\), give
\begin{equation}\label{filtered-tracking}
 \begin{aligned}
 \|y(\tau+T)\|_{X^\sigma}^2
 &\le C N_j^{2(\sigma+1)}2^{-j}H_j^2
       +C\sum_{i\ge j}N_i^{-2(k-\sigma)}(1+i)^{-2\beta}H_i\\
 &\le C\sum_{i\ge j}\mathcal R_{\sigma,\beta}(4^i)^2 H_i^{2/q_\sigma}
 \end{aligned}
\end{equation}
by \eqref{endpoint-choice}. Enlarging finitely many \(H_i\) and dividing by \(\sum_i H_i\) gives \eqref{common-upper}.

\medskip\noindent\emph{Matching upper bound at \(r=1\).}
For the layers \eqref{horizontal-layers} take \(H_j=\widetilde h_j\) and \(0<\lambda<a\nu/4\). The annular bound in \eqref{endpoint-choice} follows from \eqref{band-realization}. Also \(N_j^{-\nu}\le C\widetilde h_j\) since \(\lambda<a\nu\). By dilation and \(\chi_{N_j}^v(q)\le N_j^{-\nu}\langle q\rangle^\nu\),
\begin{equation}\label{filtered-layers}
 \begin{aligned}
 \sum_{i_0\le i\le j}\|M_{N_j}\psi_i\|_{L^1_{x_1}L^2_{x_2}}
 &\le C\sum_{i_0\le i\le j}(N_i/N_j)^\nu 2^{i/2}\|\psi_i\|_2\\
 &\le C\widetilde h_j\sum_{i_0\le i\le j}2^{-(a\nu/2-\lambda)(j-i)}
  \le C\widetilde h_j,\\
  \sum_{i>j}\|M_{N_j}\psi_i\|_2&\le C\sum_{i>j}2^{-i/2}\widetilde h_i
                  \le C2^{-j/2}\widetilde h_j.
 \end{aligned}
\end{equation}
By convexity, \(G_\rho(u+v)\le [G_\rho(2u)+G_\rho(2v)]/2\le u+2v^2/\rho\) for \(u,v\ge0\).
With \(\rho=2^{-j}\widetilde h_j\), \eqref{filtered-layers} gives the integral bound in \eqref{endpoint-choice}. Thus \eqref{filtered-tracking} proves the upper bound in \eqref{common-lower}. Together with the lower bound from \eqref{layer-correlation} and \eqref{dual-sum}, the summation arguments in Section~\ref{sec:sharpness} prove the remaining assertions of Theorem~\ref{rates}\textup{(vi)}.

\subsection{Prescribed initial velocity and force}\label{sec:prescribed}
We prove Theorem~\ref{rates}\textup{(vii)}. Fix \(v,f\) satisfying \eqref{weighted-data} and \eqref{room}, and \(\psi_*\in\mathcal O\). The operator \(L_\beta\nabla^\perp\) acts continuously on tempered distributions. Its graph in \(Y\times H^k\) is therefore closed, so \(\mathcal P_Y\) is a Banach space. By \eqref{room}, \(\mathcal O\) is open and contains zero.

We use the density property
\begin{equation}\label{smooth-density}
 \overline{C_c^\infty(\R^2)}^{\,\mathcal P_Y}=\mathcal P_Y.
\end{equation}
Indeed, \(\psi\in\mathcal P_Y\) belongs to \(L^2\) by Sections~\ref{sec:magnetic-upper} and~\ref{sec:mixed}. For a smooth compactly supported approximate identity, \(\psi_\delta=\varphi_\delta*\psi\) tends to \(\psi\) in \(\mathcal P_Y\) by translation continuity in \(Y\) and \(H^k\), since convolution commutes with \(L_\beta\nabla^\perp\). For any integer \(m>k+1\), \(\psi_\delta\in H^m\). Taking \(\chi_R(x)=\chi(x/R)\) with \(\chi\in C_c^\infty\) equal to one near the origin, we have
\[
 \|(1-\chi_R)\psi_\delta\|_{\mathcal P_Y}
 \le\|(1-\chi_R)\psi_\delta\|_Y+C_m\|(1-\chi_R)\psi_\delta\|_{H^m}
 \longrightarrow0
\]
by dominated convergence and the product rule. Choose \(\psi_c\in C_c^\infty\cap\mathcal O\) with \(\|\psi_c-\psi_*\|_{\mathcal P_Y}<\varrho/2\).

\medskip\noindent\emph{Choice of the layers.}
In the case \eqref{potentialdata} set \(a=\theta/(2k+2+\theta)\) and \(\gamma_0=2\beta/(2k+2+\theta)\). Under \eqref{horizontal-potential} use \(a=(1/r-1/2)/(k+1)\) and \(\gamma_0=\beta/(k+1)\). In both cases,
\[
 \frac1r=\frac12+(k+1)a,\qquad
 \frac1{q_\sigma}=\frac12+(k-\sigma)a,\qquad
 \mathcal R_{\sigma,\beta}(4^i)\asymp
     2^{-a(k-\sigma)i}(1+i)^{-\beta+\gamma_0(k-\sigma)}.
\]
Let \(H_i\ge\widetilde h_i\), \(\sum_i H_i\le C\) and \(|\log_2(H_{i+1}/H_i)|\le\lambda\) for all sufficiently large \(i\), with the threshold independent of \(h\). Take \(0<\lambda<\min\{a/4,r-1,1-r/2\}\) for \(r>1\) and \(0<\lambda<a/16\) for \(r=1\). For the lower bound alone one may take \(H_i=\widetilde h_i\). For \eqref{forced-realization} we choose \(H_i\) below to satisfy \eqref{data-envelope}. Use \eqref{vertical-layers} with
\begin{equation}\label{forced-scales}
 L_i=2^{i+1},\quad x_i=ai-\gamma_0\log_2(1+i)-a\log_2 H_i,\quad
 N_i=2^{x_i},\quad d_i=\delta_0(1+i)^{-\beta} H_i^{1/2}.
\end{equation}
The bounds on \(H_i\) imply \eqref{scale-spacing} for \(i\ge i_0\), with \(i_0\) uniform in \(h\). For the vertical translations \(\mathcal T_y w(x)=w(x_1,x_2-y)\) set
\[
 \psi_{\rm in}=\psi_c+\sum_{i\ge i_0}\mathcal T_{y_i}\psi_i,
 \qquad y_i>2,\quad |y_i-y_l|>3\quad(i\ne l).
\]
The translated strips are disjoint, and vertical translations commute with the Fourier multipliers. Thus \eqref{packet-bands} and \eqref{dual-sum} hold for the translated layers. Combining \eqref{packet-bands} with \eqref{packet-size} for \(Y=L^p\) or \eqref{layer-mixed} for \(Y=L^r_{x_1}L^2_{x_2}\) yields
\[
 \|\psi_{\rm in}-\psi_c\|_{\mathcal P_Y}\le C\delta_0 .
\]
Choose \(\delta_0\) so that this norm is less than \(\varrho/2\), \(\psi_{\rm in}\in\mathcal O\), and each single layer with zero initial velocity and force satisfies \eqref{datasmall}, uniformly in \(h\) and the centers.

\medskip\noindent\emph{Separation in the vertical variable.}
Let \(B_i^\varepsilon\) be the magnetic component of the solution with initial state \((0,\nabla^\perp\psi_i)\) and zero force. By \eqref{layer-correlation}, including the case \(r=1\) in Section~\ref{sec:mixed}, for some \(c>0\) and all large \(i\),
\[
 ((B_i^\varepsilon)_1(t),\Phi_i)\ge 2c\|\psi_i\|_2^2
 \qquad(0\le t\le L_i^2,\ 0\le\varepsilon\le1),
 \qquad \partial_2\Phi_i=\psi_i .
\]
For each such \(i\), there exists \(R_i>3\) such that whenever \(y_i\ge R_i\) and
\(\inf_{l\ne i}|y_i-y_l|\ge R_i\), the full forced solution satisfies
\begin{equation}\label{separated-pairing}
 \inf_{\varepsilon,\tau,g,\,0\le t\le L_i^2}
  \big((b_g^\varepsilon)_1(\tau+t),\mathcal T_{y_i}\Phi_i\big)
 \ge c\|\psi_i\|_2^2 .
\end{equation}
Otherwise, fix \(i\) and let \(y_{i,n}\) and \(\inf_{l\ne i}|y_{i,n}-y_{l,n}|\) tend to infinity along a sequence violating \eqref{separated-pairing}. Set \(Z_n(t)=\mathcal T_{-y_{i,n}}z_{g_n}^{\varepsilon_n}(\tau_n+t)\). On each ball \(B_R\), the remaining layers eventually vanish and the translated \(L^2\) data \((v,\nabla^\perp\psi_c)\) tend to zero. Hence \(Z_n(0)\to(0,\nabla^\perp\psi_i)\) locally in \(L^2\). Since \(g_n\) is a time translate of \(f\) or zero, \eqref{force-norm} gives
\[
 \int_0^{L_i^2}\!\int_{B_R}
   |\mathcal T_{-y_{i,n}}g_n(\tau_n+t)|^2\,dx\,dt
 \le \int_\R\!\int_{|x_2|\ge y_{i,n}-R}|f|^2\,dx\,dt\longrightarrow0 .
\]
By \eqref{global}, \eqref{time-derivative} and \eqref{local-compactness}, after extraction,
\[
 \varepsilon_n\to\varepsilon_\infty,\qquad
 Z_n\to Z\quad\text{in }C([0,L_i^2];L^2(B_R)\times L^2(B_R))\quad\text{for every }R .
\]
The quadratic terms converge locally in \(L^1\), so \(Z\) solves \eqref{sys} with zero force and viscosity \(\varepsilon_\infty\). Weak lower semicontinuity in \eqref{global} gives the dissipation bounds, including the vertical term if \(\varepsilon_\infty>0\). The bounds in \(L^\infty_tX^k\) and on \(\partial_tZ\) in \(L^2_t X^{-1}\) imply \(Z\in C_w([0,L_i^2];X^k)\cap C([0,L_i^2];X^0)\). By uniqueness in Theorem~\ref{positive}, its magnetic component is \(B_i^{\varepsilon_\infty}\). Since \(\Phi_i\) has compact support, the pairings converge uniformly on \([0,L_i^2]\) to \(((B_i^{\varepsilon_\infty})_1(t),\Phi_i)\ge2c\|\psi_i\|_2^2\), a contradiction.

Increasing \(i_0\) if necessary, choose \(y_i\ge R_i\) successively with \(y_i-y_l\ge R_i+R_l\) for \(i_0\le l<i\). Thus \eqref{separated-pairing} holds for every \(i\ge i_0\). For \(T\in I_j\) and \(i\ge j\) we have \(T\le L_i^2\). Applying \eqref{dual-sum} to \(\mathcal T_{y_i}\phi_i\), \(i\ge j\), and using \eqref{forced-scales}, we obtain
\begin{equation}\label{forced-lower}
 \inf_{\varepsilon,\tau,g}\|b_g^\varepsilon(\tau+T)\|_{H^\sigma}^2
 \ge c\sum_{i\ge j}N_i^{2+2\sigma}\|\psi_i\|_2^2
 \ge c'\delta_0^2\sum_{i\ge j}\mathcal R_{\sigma,\beta}(4^i)^2 H_i^{2/q_\sigma}.
\end{equation}
The centers may depend on the layers, whereas the constants and the first admissible \(j\) in \eqref{forced-lower} depend only on the uniform bounds on the layer parameters.

Set \(H_i=\widetilde h_i\) in \eqref{forced-lower}. For \(0\le\sigma<k\) use the sequence constructed from \eqref{persistent-sub}, and for \(\sigma=k\) use the sequences for the two cases of \eqref{persistent-top} in Section~\ref{sec:sharpness}. This proves sufficiency in \eqref{forced-inf}. Necessity follows from \eqref{common-upper} and \eqref{distance-sandwich}. With \(\psi_c=0\), choose only the layer \(i=j\) and set \(H_j=1\). By \eqref{separated-pairing} the resulting family satisfies \eqref{sharplower} with the infimum taken over the parameters of \eqref{forced-inf}. For \(\beta=0\) take \(g=0\in\mathcal H(f)\) and \(T=4^j\). The \(X^0\) norms tend to zero by \eqref{sharpupper}, while the \(X^k\) norms stay bounded away from zero, which excludes compact attraction in \(X^k\).

\medskip\noindent\emph{The contribution of the prescribed velocity and force.}
With \(P_n\) as in the proof of \eqref{band-realization}, \(\sum_n P_n<\infty\) by \eqref{weighted-data}. Put \(P(x)=\sum_{n\ge0}2^{-\lambda|x-n|}P_n\). We choose \((\rho_i^{\rm bg})\) independently of \(h\) so that
\begin{equation}\label{data-envelope}
 \sum_{n\ge0}2^{-2|x_i-n|}P_n\le C H_i\quad\text{for large }i,\qquad H_i=\widetilde h_i+\rho_i^{\rm bg} .
\end{equation}
If \(P=0\), take \(\rho_i^{\rm bg}=0\). Otherwise define
\[
 \rho_i^{\rm bg}=P(X_i),\qquad X_i=ai-\gamma_0\log_2(1+i)-a\log_2\rho_i^{\rm bg} .
\]
Since \(|\log_2 P(x)-\log_2 P(y)|\le\lambda|x-y|\), \eqref{implicit-spacing} with \(\mathcal W_i=P\) and \(\mu=\lambda/2\) gives unique \(X_i\) with \(a/2\le X_{i+1}-X_i\le2a\) for large \(i\). Thus \(\sum_i\rho_i^{\rm bg}\le C\sum_n P_n\) by geometric summation and \(|\log_2(\rho_{i+1}^{\rm bg}/\rho_i^{\rm bg})|\le2a\lambda\le\lambda\) for large \(i\).
The sequence \(H_i=\widetilde h_i+\rho_i^{\rm bg}\) satisfies the bounds required for \eqref{forced-scales}. Since \(X_i-x_i=a\log_2(H_i/\rho_i^{\rm bg})\), we have
\[
 P(x_i)\le (H_i/\rho_i^{\rm bg})^{a\lambda}\rho_i^{\rm bg}\le H_i .
\]
This proves \eqref{data-envelope} since \(\lambda<2\).
Under \eqref{smoother-background}, impose also \(0<\lambda<\tfrac a2\min\{s,1\}\) and set \(H_i=\widetilde h_i\). Since \(x_i\ge ai/2\) for all sufficiently large \(i\) and \(2\lambda/a<s\),
\[
 \sum_{n\ge0}2^{-2|x_i-n|}P_n
  \le 2^{-4\lambda x_i/a}\sum_{n\ge0}2^{4\lambda n/a}P_n
  \le C2^{-2\lambda i}\le C\widetilde h_i .
\]
By \eqref{smoother-background}, \(\sum_{n\ge0}2^{4\lambda n/a}P_n<\infty\), proving \eqref{data-envelope} with \(\rho_i^{\rm bg}=0\).

By \eqref{band-realization} and \eqref{data-envelope},
\begin{equation}\label{prescribed-band}
 \sum_{x_j<n+1\le x_{j+1}}e_n^2\le C H_j .
\end{equation}
For \(r>1\), use \eqref{realization-potential} with \(w_j=2^{(k+1)aj}(1+j)^{\beta-(k+1)\gamma_0}\). Substitution of \eqref{prescribed-band} and \eqref{forced-scales} in \eqref{two-scales} gives
\begin{equation}\label{upper-perturbed}
 \|z_g^\varepsilon(\tau+T)-(U_g^\varepsilon(\tau+T),0)\|_{X^\sigma}^2
 \le C\sum_{i\ge j}\mathcal R_{\sigma,\beta}(4^i)^2 H_i^{2/q_\sigma}.
\end{equation}
For \(r=1\), \(M_N\) commutes with \(\mathcal T_y\), so \eqref{filtered-layers} holds with \(H_i\) replacing \(\widetilde h_i\) for the translated layers. Include the smooth potential in the first sum using
\[
 \|M_{N_j}\psi_c\|_{L^1_{x_1}L^2_{x_2}}
 \le C_{\psi_c}N_j^{-\nu}\le C H_j
\]
since \(\lambda<a\nu/4\). The convexity estimate following \eqref{filtered-layers} and \eqref{prescribed-band} now give \eqref{endpoint-choice}. Thus \eqref{filtered-tracking} proves \eqref{upper-perturbed} also at \(r=1\). Together with \eqref{forced-lower} this proves \eqref{forced-realization}.

\medskip\noindent\emph{Generic decay along subsequences.}
Fix \(m_j\to0\) as in \eqref{generic-slow} and \(s,\zeta\) as in \eqref{fast-background}. For \(\psi\in\mathcal O\), denote by \(A_j(\psi)\) the infimum in \eqref{generic-slow}, including the factor \(m_j^{-1}\), and by \(B_j(\psi)\) the supremum in \eqref{generic-fast}. Both are continuous. Indeed, if \(\psi_n\to\psi\) in \(\mathcal P_Y\), \eqref{gron} gives uniform convergence of the solutions in \(X^0\) for \(0\le T\le4^{j+1}\) and all \(\varepsilon,\tau,g\). The initial states and their limit form a compact set in \(X^k\), so \eqref{tail-weight} and \eqref{weighted-bound} give uniformly vanishing \(X^k\) tails for the solutions. Applying \eqref{lift-continuity} to the differences gives convergence in \(X^k\), and both denominators are bounded below on \(I_j\times[0,k]\) for fixed \(j\).

Choose \(j_l\uparrow\infty\) with \(m_{j_l}\le2^{-2l}\). Taking \(h_{j_l}=2^{-l}\) and all other entries zero in \eqref{forced-lower}, we find in each neighborhood in \(\mathcal O\) a potential satisfying
\[
 A_{j_l}(\psi_{\rm in})\ge c\,2^{2l}\inf_{0\le\sigma\le k}2^{-l/q_\sigma}
 \ge c\,2^l
\]
for all large \(l\). On the other hand, if \(\psi\in C_c^\infty\cap\mathcal O\), Theorem~\ref{rates}\textup{(iii), (vi)} applies at order \(k+s\) with \(r=1\) and weight \(\zeta\), since \(\delta\) in Theorem~\ref{positive} is independent of the order. The logarithm of the denominator in \eqref{generic-fast} is affine in \(\sigma\). Thus interpolation, with \(\mathcal E_\sigma\) evaluated for these parameters and \(z_{\rm in}=(v,\nabla^\perp\psi)\), gives
\[
 B_j(\psi)\le\sup_{T\in I_j}
 \max\{\mathcal E_0(T;z_{\rm in}),\mathcal E_{k+s}(T;z_{\rm in})\}
 \longrightarrow0 .
\]
For \(Y=L^1_{x_1}L^2_{x_2}\), \(s=0\) and \(\zeta=\beta\), the same estimate holds for every \(\psi\in\mathcal O\).
By \eqref{smooth-density} and the Baire category theorem,
\[
 \bigcap_{M,N\ge1}
 \left[\left(\bigcup_{j\ge N}\{A_j>M\}\right)
 \cap\left(\bigcup_{j\ge N}\{B_j<1/M\}\right)\right]
\]
is a dense \(G_\delta\) in \(\mathcal O\). This proves \eqref{generic-slow} and \eqref{generic-fast}. This completes the proof of Theorem~\ref{rates}.

\medskip\noindent\emph{Comparison of individual decay rates.}
Given \(\psi_*\in\mathcal O\), one can choose \(\psi_{\rm in}\) arbitrarily close to \(\psi_*\) in \(\mathcal O\) so that
\begin{equation}\label{strict-dominance}
 \lim_{T\to\infty}\sup_{0\le\sigma\le k}
  \frac{\mathcal R_{\sigma,\beta}(T)\mathcal E_\sigma(T;(v,\nabla^\perp\psi_*))}
       {\inf_{\varepsilon,\tau,g}\|b_g^\varepsilon(\tau+T;\tau,(v,\nabla^\perp\psi_{\rm in}))\|_{H^\sigma}}=0 .
\end{equation}
For \(h\) in \eqref{common-upper} associated with \(\psi_*\), choose \(n_l\uparrow\infty\) with \(\sum_{i\ge n_l}h_i\le2^{-l}\). Then \(\gamma_i=1+\sum_{l\ge1}{\bf1}_{i\ge n_l}\uparrow\infty\) and \(\sum_i\gamma_i h_i\le2\). Applying \eqref{forced-realization} to \((\gamma_i h_i/2)_i\) bounds the quotient in \eqref{strict-dominance} on \(I_j\) by \(C\gamma_j^{-1/2}\), since \(2/q_\sigma\ge1\). With \eqref{common-lower} the comparison field has zero initial velocity and force, even for equality in \eqref{datasmall} for the original datum.

For \(\gamma>0\) take \(h_i\propto[(1+i)(\log(e+i))^{1+\gamma}]^{-1}\) with \(\sum_i h_i=1\). The solution in \eqref{common-lower} satisfies, for fixed \(\sigma\) and uniformly in \(\varepsilon\),
\begin{equation}\label{exact-example}
 \frac{\|b^\varepsilon(T)\|_{H^\sigma}}{\mathcal R_{\sigma,\beta}(T)}
 \asymp
 \begin{cases}
 (\log T)^{-1/q_\sigma}(\log\log T)^{-(1+\gamma)/q_\sigma},&\sigma<k,\\
 (\log\log T)^{-(1+\gamma)/2},&\sigma=k,\ \beta>0,\\
 (\log\log T)^{-\gamma/2},&\sigma=k,\ \beta=0 .
 \end{cases}
\end{equation}
Since \(h_{i+1}/h_i\to1\), we may use \(h_i\) in \eqref{common-lower}. For \(\sigma<k\) the summands decay geometrically by \eqref{rate-profile} or \eqref{horizontal-profile}. At \(\sigma=k\),
\[
 \sum_{i\ge j}\frac{(1+i)^{-1-2\beta}}{[\log(e+i)]^{1+\gamma}}
 \asymp
 \begin{cases}
 j^{-2\beta}(\log j)^{-1-\gamma},&\beta>0,\\
 (\log j)^{-\gamma},&\beta=0 .
 \end{cases}
\]
Taking square roots and using \(\mathcal R_{k,\beta}(T)\asymp j^{-\beta}\) on \(I_j\) proves \eqref{exact-example}.

\subsection{Proof of Corollary~\ref{cor:critical}}
Fix \(\psi_{\rm in}\in\mathcal O\) and \(0<d<k\). Set \(z_{\rm in}=(v,\nabla^\perp\psi_{\rm in})\). For \(\beta>0\), grouping the indices \(2^\ell\le j<2^{\ell+1}\) and using \eqref{top-summability} and \eqref{sharpupper}, we obtain
\[
 \sum_{j\ge1}\frac1j\sup_{T\in I_j}\mathcal E_k(T;z_{\rm in})^2
 \le C\sum_{\ell\ge0}\sup_{4^{2^\ell}\le T\le4^{2^{\ell+1}}}
              \mathcal E_k(T;z_{\rm in})^2<\infty .
\]
Below order \(k\) we have \(c_{\sigma,j}^{-q_\sigma}=j\), while \(c_{k,j}^{-2}=1+\log j\) when \(\beta>0\). Hence \eqref{persistent-uniform} and the weighted sum at order \(k\) for \(\beta>0\) give, for all \(\beta\ge0\),
\[
 \sum_{j\ge1}\frac{1}{j(1+\log j)}
 \sup_{\substack{T\in I_j\\\sigma\in\Sigma_d}}
 \left(\frac{\mathcal E_\sigma(T;z_{\rm in})}{c_{\sigma,j}}\right)^{q_\sigma}
 <\infty .
\]
Since \(\sum_{j\ge1}[j(1+\log j)]^{-1}=\infty\) and \(1\le q_\sigma\le2\), this implies \eqref{critical-fast}.
Finally take \(m_j=(1+\log j)^{-1/2}\) in \eqref{generic-slow}. For every \(d\) and \(\sigma\in\Sigma_d\), \(c_{\sigma,j}\le m_j\) since \(q_\sigma\le2\) and \(1+\log j\le j\). Hence \eqref{generic-slow} implies \eqref{critical-slow} on one dense \(G_\delta\) set for all \(0<d<k\).

\section*{Acknowledgments}
{\raggedright This work was sponsored by the Natural Science Foundation of Chongqing, China
(CSTB2026NSCQ-GPX1057) and the Talent Program of Chongqing Normal University
(BWQB2023008).\par}

\section*{Data availability}
No datasets were generated or analysed during the current study.

\Needspace{15\baselineskip}


\begin{thebibliography}{99}
\bibitem{AS} R.~Agapito and M.~Schonbek, Non-uniform decay of MHD equations with and without magnetic diffusion, \emph{Comm. Partial Differential Equations} \textbf{32} (2007), 1791--1812.
\bibitem{BS} C.~Bjorland and M.~E.~Schonbek, Poincar\'e's inequality and diffusive evolution equations, \emph{Adv. Differential Equations} \textbf{14} (2009), 241--260.
\bibitem{Br} L.~Brandolese, Characterization of solutions to dissipative systems with sharp algebraic decay, \emph{SIAM J. Math. Anal.} \textbf{48} (2016), 1616--1633.
\bibitem{BPP} L.~Brandolese, M.~Pageard and C.~F.~Perusato, Non-algebraic decay for solutions to the Navier--Stokes equations, \emph{Indiana Univ. Math. J.}, to appear, \href{https://arxiv.org/abs/2512.21312v2}{arXiv:2512.21312v2}.
\bibitem{BPZ} L.~Brandolese, C.~F.~Perusato and P.~R.~Zingano, On the topological size of the class of Leray solutions with algebraic decay, \emph{Bull. Lond. Math. Soc.} \textbf{56} (2024), 59--71.
\bibitem{CRW} C.~Cao, D.~Regmi and J.~Wu, The 2D MHD equations with horizontal dissipation and horizontal magnetic diffusion, \emph{J. Differential Equations} \textbf{254} (2013), 2661--2681.
\bibitem{CW} C.~Cao and J.~Wu, Global regularity for the 2D MHD equations with mixed partial dissipation and magnetic diffusion, \emph{Adv. Math.} \textbf{226} (2011), 1803--1822.
\bibitem{CV} V.~V.~Chepyzhov and M.~I.~Vishik, Non-autonomous 2D Navier--Stokes system with a simple global attractor and some averaging problems, \emph{ESAIM Control Optim. Calc. Var.} \textbf{8} (2002), 467--487.
\bibitem{IPZ} A.~Ilyin, K.~Patni and S.~Zelik, Upper bounds for the attractor dimension of damped Navier--Stokes equations in \(\R^2\), \emph{Discrete Contin. Dyn. Syst.} \textbf{36} (2016), 2085--2102.
\bibitem{LY} Q.~Li and Z.~Ye, Global regularity for the 2D MHD equations with horizontal dissipation and horizontal magnetic diffusion, preprint (2026), \href{https://arxiv.org/abs/2612.02870v2}{arXiv:2612.02870v2}.
\bibitem{Li} Y.~Li, Large time behavior of the solutions to 3D incompressible MHD system with horizontal dissipation or horizontal magnetic diffusion, \emph{Calc. Var. Partial Differential Equations} \textbf{63} (2024), Paper No.~43.
\bibitem{LWZ} H.~Lin, J.~Wu and Y.~Zhu, Stability and large-time behavior on 3D incompressible MHD equations with partial dissipation near a background magnetic field, \emph{Arch. Ration. Mech. Anal.} \textbf{249} (2025), Paper No.~26.
\bibitem{MRW} I.~Moise, R.~Rosa and X.~Wang, Attractors for noncompact nonautonomous systems via energy equations, \emph{Discrete Contin. Dyn. Syst.} \textbf{10} (2004), 473--496.
\bibitem{NS} C.~J.~Niche and M.~E.~Schonbek, Decay characterization of solutions to dissipative equations, \emph{J. Lond. Math. Soc.} (2) \textbf{91} (2015), 573--595.
\bibitem{PZ} M.~Paicu and N.~Zhu, Global regularity for the 2D MHD and tropical climate model with horizontal dissipation, \emph{J. Nonlinear Sci.} \textbf{31} (2021), Paper No.~99.
\bibitem{Rosa} R.~Rosa, The global attractor for the 2D Navier--Stokes flow on some unbounded domains, \emph{Nonlinear Anal.} \textbf{32} (1998), 71--85.
\bibitem{Schonbek} M.~E.~Schonbek, \(L^2\) decay for weak solutions of the Navier--Stokes equations, \emph{Arch. Ration. Mech. Anal.} \textbf{88} (1985), 209--222.
\bibitem{Wiegner} M.~Wiegner, Decay results for weak solutions of the Navier--Stokes equations on \(\R^n\), \emph{J. Lond. Math. Soc.} (2) \textbf{35} (1987), 303--313.
\bibitem{WWX} J.~Wu, Y.~Wu and X.~Xu, Global small solution to the 2D MHD system with a velocity damping term, \emph{SIAM J. Math. Anal.} \textbf{47} (2015), 2630--2656.
\bibitem{WYZZ} J.~Wu, M.~Yan, N.~Zhu and Y.~Zhu, Stability of 2D MHD with only horizontal dissipation near a background magnetic field on \(\R^2\), preprint (2026), \href{https://arxiv.org/abs/2610.28308}{arXiv:2610.28308}.
\bibitem{Zelik} S.~Zelik, Strong uniform attractors for non-autonomous dissipative PDEs with non translation-compact external forces, \emph{Discrete Contin. Dyn. Syst. Ser. B} \textbf{20} (2015), 781--810.
\bibitem{ZGY} M.~Zhang, L.~Gao and W.~Yang, Stability and exponential decay for the 2D incompressible MHD system with fractional horizontal dissipation, \emph{Commun. Anal. Mech.} \textbf{18} (2026), 419--443.
\end{thebibliography}
\end{document}